\documentclass[12pt]{amsart}
\usepackage[T1]{fontenc}
\usepackage{lmodern}
\usepackage{esint}
\usepackage[left=25mm,right=25mm,top=20mm,bottom=25mm]{geometry}
\usepackage{amsaddr} 
\usepackage[hidelinks]{hyperref}
\hypersetup{
 pdftitle={Boundedness in 2D fully parabolic Keller--Segel--Fluid system with signal-dependent sensitivity},
 pdfauthor={Jaewook Ahn and Sukjung Hwang},
 pdfsubject={2020 Mathematics Subject Classification: 35Q30, 35Q92, 92C17},
 pdfkeywords={Keller-Segel-Navier-Stokes system, signal-dependent sensitivity, uniform boundedness}
}
\allowdisplaybreaks[2]
\numberwithin{equation}{section}
\newtheorem{theorem}{Theorem}[section]
\newtheorem{lemma}[theorem]{Lemma}
\newtheorem{proposition}[theorem]{Proposition}
\theoremstyle{remark}
\newtheorem{remark}[theorem]{Remark}
\newcommand{\R}{\mathbb R}
\newcommand{\Om}{\Omega}
\newcommand{\dd}{\,\mathrm d}
\newcommand{\PP}{\mathcal P}

\title[Boundedness in 2D fully parabolic Keller--Segel--Fluid system]{Boundedness in 2D fully parabolic Keller--Segel--Fluid\\ system with signal-dependent sensitivity}
\author[J. Ahn]{Jaewook Ahn}
\address{Department of Mathematics, Dongguk University, Seoul 04620, Republic of Korea}
\email{jaewookahn@dgu.ac.kr}
\author[S. Hwang]{Sukjung Hwang}
\address{Department of Mathematics Education, Chungbuk National University, Cheongju 28644, Republic of Korea}
\email{sukjungh@cbnu.ac.kr}

\makeatletter
\@namedef{subjclassname@2020}{\textup{2020} Mathematics Subject Classification}
\makeatother

\begin{document}
\begin{abstract}
For the Keller--Segel system, it has been conjectured that blow-up cannot occur in two space dimensions when the sensitivity of the cells weakens at high signal concentrations, as it does for the logarithmic sensitivity. Fujie and Senba proved this for the elliptic signal equation. For the parabolic--parabolic system, the corresponding statement had been obtained only when the sensitivity coefficient is small or when one of the two equations evolves on a much faster time scale than the other, and it had remained open in general, even for the logarithmic sensitivity.

The present paper resolves this case. We show that in smoothly bounded planar domains the fully parabolic system possesses a unique global classical solution for all suitably regular initial data of arbitrary size, and that this solution is bounded uniformly in time, provided only that the sensitivity is a smooth positive function that tends to zero as the signal concentration tends to infinity. The same conclusion holds when an incompressible Navier--Stokes fluid transports both the cells and the signal and the cells drive the fluid through buoyancy.
\end{abstract}
\maketitle

\section{Introduction}\label{sec:main}

In the Keller--Segel description of chemotaxis, cells of density $n$ migrate up the gradient of a chemical signal $c$ that they secrete themselves.
With time constants $\varepsilon_1>0$ and $\varepsilon_2\ge0$ as in \cite{SenbaFujieEquadiff}, a general form of the model is
\[
 \varepsilon_1 n_t=\Delta n-\nabla\cdot\left(n\nabla\chi(c)\right),
 \quad
 \varepsilon_2 c_t=\Delta c-c+n,
\]
where the derivative $\chi'(c)$ of a given function $\chi$ is the chemotactic sensitivity.
The system is called parabolic--elliptic if $\varepsilon_2=0$ and fully parabolic if $\varepsilon_2>0$.
We are interested in sensitivities which become weak where the signal is strong, that is, $\chi'(c)\to0$ as $c\to\infty$.
The best-known example is the logarithmic law $\chi(c)=\chi_0\ln c$ with $\chi_0>0$, which expresses the Weber--Fechner principle of stimulus perception.
For sensitivities of this kind in two space dimensions, Senba and Fujie~\cite{SenbaFujieEquadiff} conjectured that every solution is global in time and bounded, for all $\varepsilon_1,\varepsilon_2>0$.
In this paper we prove the conjecture, and we show that its conclusion persists under a coupling to the incompressible Navier--Stokes equations (Theorem~\ref{thm:main}).
We first describe the background.

To see the role of the decay assumption, consider the classical choice
\[
\chi(c)=\chi_0c,
\]
 which goes back to \cite{KellerSegel1970} and for which $\chi'\equiv\chi_0$.
In this case aggregation may produce singularities in finite time.
In bounded planar domains the decisive quantity is the total mass $\int_\Om n_0\dd x$. Indeed, below an explicit value all solutions are global and bounded~\cite{NagaiSenbaYoshida1997}, while above a critical value blow-up is possible~\cite{HerreroVelazquez1997,HorstmannWang2001,JagerLuckhaus1992,Nagai1995,Nagai2001,SenbaSuzuki2001}.
In dimensions three and higher, blow-up can occur even for arbitrarily small mass~\cite{HerreroMedinaVelazquez1997,Nagai2000,Winkler2013}.

Let $\varepsilon_2=0$ and
\[
\chi(c)=\chi_0\ln c
\]
 in a bounded domain in $\R^N$.
 By~\cite{NagaiSenba1998}, radial solutions are always global and bounded if $N=2$, but if $N\ge3$ and $\chi_0>\frac{2N}{N-2}$, then some of them blow up in finite time.
Without radial symmetry, global solvability is known for small $\chi_0$~\cite{Biler1999}, and global classical solutions which are uniformly bounded exist if $\chi_0<\frac2N$~\cite{FujieWinklerYokota2015}.
For $N=2$, Fujie and Senba~\cite{FujieSenba} removed both the size restriction and the logarithmic form, namely,  if $\chi$ is suitably regular, $\chi'>0$ on $(0,\infty)$ and $\chi'(c)\to0$ as $c\to\infty$, then in every smoothly bounded planar domain all solutions are global and bounded.
In dimensions three and four, global weak solutions of the logarithmic system eventually become smooth and stabilize at an exponential rate~\cite{AhnKangLee2019}.

If $\varepsilon_2>0$, far less has been proved.  
Take first $\varepsilon_1=\varepsilon_2=1$ and $\chi(c)=\chi_0\ln c$.
Classical solutions are then global if $\chi_0<\sqrt{2/N}$, $N\ge2$~\cite{Winkler2011}, and they are bounded~\cite{Fujie2015}.
The value $\sqrt{2/N}$ has been exceeded in convex planar domains, where some $\chi_0>1$ are admissible~\cite{Lankeit2016}, and for $N\ge3$~\cite{Le2025}.
For larger $\chi_0$, global solutions have been constructed in several generalized senses, for the parabolic--elliptic and for the fully parabolic logarithmic system~\cite{Black2020,LankeitWinkler,StinnerWinkler2011}.
For general $\chi$ with $\chi'>0$ and $\chi'(c)\to0$ as $c\to\infty$, boundedness in the plane has been obtained when the two time scales are well separated. For radial data on a disk if $\varepsilon_1=1$ and $\varepsilon_2$ is sufficiently small~\cite{FujieSenbaRadial}, and on smooth convex domains if $\varepsilon_2=1$ and $\varepsilon_1$ is sufficiently small~\cite{FujieSenbaSuff}.
Boundedness is also known if $\chi'$ decays algebraically at a sufficient rate, for instance $\chi'(c)\le\chi_0(1+\lambda c)^{-\gamma}$ with $\gamma>1$~\cite{MizukamiYokota2017,Winkler2010MN}.

Aggregation can also be limited through the cell density instead of the signal.
For a fully parabolic system with flux $nS(n)\nabla c$, the exponent $1-\frac2N$ is critical. If
$
S(n)\le C(1+n)^{-\vartheta}$
 with $\vartheta>1-\frac2N$, then every solution is global and bounded, whereas $S(n)\ge Cn^{-\vartheta}$ for large $n$ with $\vartheta<1-\frac2N$ admits unbounded solutions in balls~\cite{HorstmannWinkler2005,Winkler2010VF}.
For $N=2$, each algebraic saturation therefore prevents blow-up.
Models of anisotropic or rotational cell motion lead to matrix-valued sensitivities~\cite{BellomoEtAl2015,XueOthmer2009}, for which the energy identities of the scalar case are no longer available~\cite{Winkler2015}.

In many situations cells and signal are carried by a liquid on which the cells act through buoyancy. This leads to Keller--Segel--(Navier--)Stokes systems, whose versions with elliptic signal equation are limits of the fully parabolic ones for fast signal diffusion~\cite{LiXiangZhou,WangWinklerXiang2019}.
For constant sensitivity and Navier--Stokes flow in bounded planar domains, solutions of small mass are global and bounded~\cite{Winkler2020}, and possible blow-up has been characterized~\cite{WangWinkler2024}.
A prescribed tangential flow does not change the critical mass $4\pi$ of the parabolic--elliptic system in such domains. Below it classical solutions are global, and for each larger mass some solutions blow up in finite time if $\partial\Om$ contains a line segment~\cite{Winkler2020Acta}.
In such systems, quadratic degradation of the cells is another means of excluding blow-up~\cite{TaoWinkler2016,ZhengKe2025}.
In $\R^2$, on $\mathbb{T}^{2}$ and in infinite channels, the flow itself can prevent blow-up. This holds for sufficiently strong mixing or shear~\cite{BedrossianHe2017,He2023,KiselevXu2016,ZengZhangZi2021} and for buoyancy acting through Darcy's law~\cite{HuKiselevYao2025}, and a Patlak--Keller--Segel--Navier--Stokes system with dissipative free energy has global classical solutions below mass $8\pi$~\cite{GongHe2021}.
Finite-time blow-up nevertheless occurs for the buoyancy-driven Navier--Stokes-coupled system in $\R^3$~\cite{LiZhou2025} and for planar systems coupled to a bipolar source and sink flow~\cite{SekiShibataSugiyama2026}.

For matrix-valued sensitivities $S$ in fluid-coupled systems, small data yield global bounded classical solutions of a three-dimensional chemotaxis--Navier--Stokes system~\cite{CaoLankeit}, while for large data one usually assumes the saturation
$
|S(x,n,c)|\le C_S(1+n)^{-\vartheta}$.
For the fully parabolic Stokes-coupled system this gives global existence and boundedness if $\vartheta>0$ when $N=2$ and if $\vartheta>\frac12$ when $N=3$~\cite{WangXiang2015,WangXiang2016}, and the second condition was weakened to $\vartheta>\frac13$ in~\cite{Winkler2018}.
With Navier--Stokes flow and $N=2$, every $\vartheta>0$ is sufficient, in convex domains~\cite{WangWinklerXiang2018} and in arbitrary smoothly bounded ones~\cite{LiZheng2022}, and in the scalar case it is enough that $S(n)\to0$ as $n\to\infty$~\cite{WinklerYokota2023}.
For $N=3$, global weak solutions exist~\cite{KeZheng2019,LiuWang2017JDE}.
We refer to \cite{Le2026,LiXiangZhou,Zheng2021} for counterparts with an advected elliptic signal equation.

More directly relevant to the present paper are fluid-coupled systems in which the sensitivity decays in the signal variable only.
When the signal equation is parabolic, global bounded classical solutions were found for scalar sensitivities modelled on $\chi_0(1+\lambda c)^{-2}$, with Navier--Stokes flow if $N=2$ and Stokes flow if $N=3$~\cite{LiuWang2017JMAA}.
For the logarithmic sensitivity and the same pairing of fluid model and dimension, global classical solutions exist if $\chi_0<\sqrt{2/N}$~\cite{BLM}. For $N=2$, the range was enlarged to $\chi_0<\chi_*$ with some $\chi_*>1$ in~\cite{Liu2023}, where generalized solutions were moreover constructed for all $\chi_0>0$ (see also~\cite{BlackLankeitMizukami2019}).
For an advected elliptic signal equation in the plane, we obtained global existence and boundedness in~\cite{AhnHwang} for the Navier--Stokes-coupled system and matrix-valued sensitivities bounded by $\chi_0(1+\lambda c)^{-\gamma}$, where $\chi_0>0$, $\lambda>0$ and $\gamma>\frac12$.

To the best of our knowledge, global bounded classical solutions of fully parabolic systems with signal-dependent sensitivity have thus been obtained only under one of three restrictions. A small coefficient $\chi_0$, a sufficiently fast algebraic decay of $\chi'$, or a strong separation of the two time scales.
Saturation in the density variable does not help either, because $\chi'(c)$ need not be small where $n$ is large.
Even for the logarithmic sensitivity without fluid, it seems to have remained open whether a large coefficient $\chi_0$ or large initial data can cause blow-up in two dimensions.
We show that they cannot.
Our only requirement on the sensitivity is that it tends to zero as $c\to\infty$. No rate, no monotonicity and no smallness are needed, and the fluid may obey the full Navier--Stokes equations with buoyant forcing by the cells.

To be precise, let $\Om\subset\R^2$ be a bounded domain with smooth boundary. We consider
\begin{equation}\label{sys}
\begin{cases}
 n_t+u\cdot\nabla n=\Delta n-\nabla\cdot\left(\frac{n}{f(c)}\nabla c\right),\\
 c_t+u\cdot\nabla c=\Delta c-c+n,\\
 u_t+(u\cdot\nabla)u=\Delta u-\nabla P+n\nabla\Phi,\quad \nabla\cdot u=0,
\end{cases}
\end{equation}
in $\Om\times(0,T_{\max})$, with boundary conditions
\begin{equation}\label{eq:boundary}
 \partial_\nu n=\partial_\nu c=0,\quad u=0,
 \quad\text{on }\partial\Om,\quad 0<t<T_{\max},
\end{equation}
and initial conditions
\begin{equation}\label{eq:initial}
 n(\cdot,0)=n_0,\quad c(\cdot,0)=c_0,\quad u(\cdot,0)=u_0.
\end{equation}
Here $n,c,u,P$ denote the cell density, signal concentration, fluid velocity and pressure, respectively. The vector $\nu$ is the outward unit normal to $\partial\Om$, and $\Phi$ is a given potential. The scalar sensitivity is $1/f(c)$. In the notation above, $\chi'(c)=1/f(c)$, and the logarithmic sensitivity $\chi(c)=\chi_0\ln c$ corresponds to $f(c)=bc$ with $b=1/\chi_0$.

Let $\PP$ be the Helmholtz projection and $A=-\PP\Delta$ the Dirichlet Stokes operator in $L^2_\sigma(\Om)$, where
\begin{gather*}
 L^2_\sigma(\Om)
 =\overline{\{v\in C_0^\infty(\Om;\R^2):\nabla\cdot v=0\}}^{\,L^2(\Om;\R^2)},\\
 D(A)=W^{2,2}(\Om;\R^2)\cap W_0^{1,2}(\Om;\R^2)\cap L^2_\sigma(\Om).
\end{gather*}
We write $A^\alpha$ for its fractional powers. We assume that
\begin{equation}\label{data}
\begin{cases}
 n_0\in C^0(\overline\Om),\quad n_0\ge0,\quad n_0\not\equiv0,\\
 c_0\in W^{1,\infty}(\Om),\quad \inf_{\overline\Om}c_0>0,\\
 u_0\in D(A^\alpha),\quad\text{for some }\frac12<\alpha<1,
\end{cases}
\end{equation}
and that
\begin{equation}\label{f1}
 f\in C^2_{\rm loc}((0,\infty)),\quad f(\xi)>0,\quad \xi>0,
\end{equation}
with
\begin{equation}\label{f2}
 \lim_{\xi\to\infty}f(\xi)=\infty.
\end{equation}
We impose no monotonicity assumption on $f$ and no condition on its behavior at zero. The lower bound for $c$ proved below (Lemma~\ref{lem:basic}) allows sensitivities that are singular at zero.

The following theorem is the main result of this paper.
\begin{theorem}\label{thm:main}
Let $\Om\subset\R^2$ be a bounded domain with smooth boundary, let $\Phi\in C^2(\overline\Om)$, and assume \eqref{data}, \eqref{f1} and \eqref{f2}. Then the problem \eqref{sys}--\eqref{eq:initial} admits a unique global classical solution $(n,c,u,P)$ such that
\begin{gather*}
 n,c\in C^0\left(\overline\Om\times[0,\infty)\right)
 \cap C^{2,1}\left(\overline\Om\times(0,\infty)\right),\\
 u\in C^0\left(\overline\Om\times[0,\infty);\R^2\right)
 \cap C^{2,1}\left(\overline\Om\times(0,\infty);\R^2\right),\\
 P\in C^{1,0}\left(\overline\Om\times(0,\infty)\right),
\end{gather*}
and $n\ge0$, $c>0$ in $\overline\Om\times[0,\infty)$. Uniqueness holds up to addition of spatially constant functions to $P$.
Moreover, the solution satisfies the uniform-in-time estimate
\begin{equation}\label{bounded}
 \sup_{t>0}\left\{\|n(\cdot,t)\|_{L^\infty(\Om)}
 + \|c(\cdot,t)\|_{W^{1,\infty}(\Om)}
 + \|u(\cdot,t)\|_{L^\infty(\Om)} \right\}\le C,
\end{equation}
for a constant $C=C(\Om,\alpha,\Phi,f,n_0,c_0,u_0)>0$ independent of time.
\end{theorem}

\begin{remark}
The assumptions include
\[
 f(\xi)=b\xi^\gamma,\qquad f(\xi)=b(1+\xi)^\gamma,\qquad
 f(\xi)=b\log(e+\xi),\qquad b,\gamma>0.
\]
\end{remark}

\begin{remark}
If $u_0\equiv0$ and $\nabla \Phi\equiv0$, uniqueness gives $u\equiv0$, and Theorem~\ref{thm:main} applies to
\[
 n_t=\Delta n-\nabla\cdot\left(\frac{n}{f(c)}\nabla c\right),\quad
 c_t=\Delta c-c+n.
\]
For the coupled problem, Lemma~\ref{lem:basic} gives a positive constant $\delta$ such that $c\ge\delta$ for all $t>0$. The proof also gives
$
  \sup_{t>0}\|A^\alpha u(\cdot,t)\|_{L^2(\Om)}\le C$
for a constant $C=C(\Om,\alpha,\Phi,f,n_0,c_0,u_0)>0$ independent of time.
\end{remark}

Table~\ref{table:literature} compares Theorem~\ref{thm:main} with earlier results on global classical solutions of two-dimensional fully parabolic systems with signal-dependent sensitivity.

\begin{table}[ht]

\centering\small
\renewcommand{\arraystretch}{1.25}
\caption{Global classical solutions in 2D fully parabolic chemotaxis(-fluid) systems with signal-dependent sensitivity $\chi'(c)$.}
\label{table:literature}
\begin{tabular}{@{}p{0.29\textwidth}p{0.36\textwidth}p{0.29\textwidth}@{}}
\hline
Reference & Setting & Sensitivity $\chi'(c)$\\
\hline
Winkler \cite{Winkler2011}, Fujie \cite{Fujie2015}
 & No fluid; $\varepsilon_1=\varepsilon_2=1$
 & $\chi_0/c$ with $\chi_0<1$\\
Lankeit \cite{Lankeit2016}
 & No fluid; $\varepsilon_1=\varepsilon_2=1$; convex domain
 & $\chi_0/c$ with some $\chi_0>1$\\
Fujie--Senba \cite{FujieSenbaRadial}
 & No fluid; disk, radial data; $\varepsilon_2$ small
 & $\chi'>0$, $\chi'(c)\to0$\\
Fujie--Senba \cite{FujieSenbaSuff}
 & No fluid; convex domain; $\varepsilon_1$ small
 & $\chi'>0$, $\chi'(c)\to0$\\
Black--Lankeit--Mizukami \cite{BLM}
 & Navier--Stokes; $\varepsilon_1=\varepsilon_2=1$
 & $\chi_0/c$ with $\chi_0<1$\\
Liu \cite{Liu2023}
 & Navier--Stokes; $\varepsilon_1=\varepsilon_2=1$
 & $\chi_0/c$ with $\chi_0<\chi_*$, $\chi_*>1$\\
Theorem~\ref{thm:main}
 & Navier--Stokes; $\varepsilon_1=\varepsilon_2=1$
 & $1/f(c)$ with $f(c)\to\infty$\\
\hline
\end{tabular}
\end{table}

{\bf Strategy of the proof.}
Once $n$ is bounded, the solution is global, and $c$ and $u$ are bounded as well (Lemma~\ref{lem:ext}). It therefore suffices to bound $n$, which we do in two steps.

First, we derive time-uniform bounds that use no bound for $n$. An $L^1$--$L^\infty$ estimate for drift-diffusion equations that is uniform in the drift gives, by duality, a positive lower bound for $c$ and exponential decay of its level sets (Lemmas~\ref{lem:drift}, \ref{lem:basic} and~\ref{lem:level}). Since $f(c)\to\infty$, a Trudinger--Moser type inequality then bounds the space-time integrals of $|\nabla\ln(1+n)|^2$ and $|\nabla c|^2/f^2(c)$, and hence the energy of $u$ (Lemmas~\ref{lem:entropy}--\ref{lem:energy}).

Second, suppose that $n$ first reaches a large level $j$ at $(x_j,t_j)$. Since $c$ need not be large there, the decay of $1/f(c)$ cannot be used pointwise. Instead, on a time interval of length of order $j^{-1}$ before $t_j$, we split $c=H+Z$, where $H$ is smoothed from the earlier signal and $Z$ is produced by $n$ during the interval. This controls the chemotactic drift in an averaged sense (Lemmas~\ref{lem:old}, \ref{lem:split} and~\ref{lem:pot}--\ref{lem:conc}). At $t_j$, the ball of radius $j^{-1/2}$ around $x_j$ carries a mass $m_\star>0$ independent of $j$ (Lemma~\ref{lem:bump}). A backward duality argument shows that the mass grows by more than the factor $1+M^{-1/4}$ from each ball of a suitable concentric sequence to the next (Proposition~\ref{lem:dual}). Let $m_0=\int_\Om n_0\dd x$ denote the total mass. If $(1+M^{-1/4})^Im_\star>m_0$ and $j$ is large enough for $I$ such steps, the outermost ball would contain more than $m_0$, which is impossible.
\vspace{3mm}

The remaining sections are arranged as follows.
In Section~\ref{sec:prelim}, we establish local existence and collect the drift-independent duality estimates, the semigroup estimates and the functional inequalities used later.
In Section~\ref{sec:energy}, we first derive the estimates that do not depend on any bound for $n$. We then estimate $c$ and $u$ as long as $n$ stays below a level $j$, reduce Theorem~\ref{thm:main} to a uniform bound for $n$, and split $c$ on short time intervals.
In Section~\ref{sec:scale}, we analyze the solution on time intervals of length of order $j^{-1}$ before the density first reaches the level $j$. We then prove the mass increase on concentric balls and iterate this estimate to complete the proof of Theorem~\ref{thm:main}.

\section{Preliminaries}\label{sec:prelim}

Throughout the paper, the domain, parameters and initial data satisfy the assumptions of Theorem~\ref{thm:main}. We set
\begin{equation*}
 m_0:=\int_\Om n_0\dd x>0.
\end{equation*}

We refer to $\Om,\alpha,\Phi,f,n_0,c_0,u_0$ as the data, and to $\alpha,\Phi,u_0$ as the fluid data. The constant $C>0$ may vary between estimates. When it determines another parameter, we fix it before choosing that parameter.

This section collects the tools for Sections~\ref{sec:energy} and~\ref{sec:scale}. These are local existence and the continuation criterion (Lemma~\ref{lem:local}), estimates for drift-diffusion equations that are uniform in the drift and their consequences for $c$ (Lemmas~\ref{lem:drift} and~\ref{lem:basic}), estimates for the Neumann heat and Stokes semigroups (Lemmas~\ref{lem:semigroup} and~\ref{lem:stokes}), two inequalities of Trudinger--Moser type (Lemmas~\ref{lem:functional} and~\ref{lem:AT}), and geometric properties of $\Om$ (Lemma~\ref{lem:geom}).

We first recall local existence and the continuation criterion.

\begin{lemma}\label{lem:local}
Let $q>2$. Then there exist $T_{\max}\in(0,\infty]$ and a unique classical solution
$(n,c,u,P)$ of \eqref{sys} in $\Om\times(0,T_{\max})$, with
\begin{gather*}
 n,c\in C^0\left(\overline\Om\times[0,T_{\max})\right)\cap
 C^{2,1}\left(\overline\Om\times(0,T_{\max})\right),\\
 u\in C^0\left(\overline\Om\times[0,T_{\max});\R^2\right)\cap
 C^{2,1}\left(\overline\Om\times(0,T_{\max});\R^2\right),\\
 P\in C^{1,0} (\overline\Om\times(0,T_{\max}) ),
\end{gather*}
 where uniqueness holds up to addition of spatially constant functions   to $P$. We have $n\ge0$ and $c>0$ in
$\overline\Om\times[0,T_{\max})$. Moreover, 
\begin{equation}\label{eq:mass}
 \int_\Om n(x,t)\dd x=m_0
 \quad\text{and}\quad
 \int_\Om c(x,t)\dd x\le\max\left\{\int_\Om c_0\dd x,m_0\right\},\qquad t<T_{\max}.
\end{equation}
If $T_{\max}<\infty$, then
\begin{equation}\label{eq:ext0}
 \limsup_{t\nearrow T_{\max}}\left\{\|n(\cdot,t)\|_{L^\infty(\Om)}
 +\|c(\cdot,t)\|_{W^{1,q}(\Om)}
 +\|A^\alpha u(\cdot,t)\|_{L^2(\Om)}\right\}=\infty,
\end{equation}
and for each $T'\in(0,T_{\max})$ we have
\[
 \sup_{0<t\le T'}\left\{\|c(\cdot,t)\|_{W^{1,\infty}(\Om)}
 +\|A^\alpha u(\cdot,t)\|_{L^2(\Om)}\right\}<\infty.
\]
\end{lemma}

\begin{proof}
For $f(\xi)=b\xi$, local existence and uniqueness follow from \cite[Lemma~2.1]{BLM}.
For general $f$ satisfying \eqref{f1}, we use the local construction from \cite[Lemma~2.1]{BLM} (see also the proof of \cite[Lemma~2.1]{Winkler2012}).
Indeed, the comparison principle gives $c(\cdot,t)\ge e^{-t}\inf_{\overline\Om}c_0>0$, so on each compact time interval $1/f$ is evaluated only on a compact subset of $(0,\infty)$, where it is of class $C^2$. We omit the further details here for brevity.
\end{proof}

Several estimates for $c$ have to be proved without any information on $u$. Indeed, the energy bounds for $u$ in Lemma~\ref{lem:energy} are derived from Lemma~\ref{lem:logdiss}, which in turn uses the estimates for $c$ in Lemmas~\ref{lem:basic} and~\ref{lem:level}. We obtain these estimates by duality, testing the signal equation with solutions of the backward problem $-z_s-u\cdot\nabla z=\Delta z$. The next lemma provides the required estimates for such drift-diffusion problems. We state it for the forward problem, to which the backward problem reduces by reversing time. Its constants do not depend on the drift, which is only assumed to be divergence free and to vanish on $\partial\Om$.
\begin{lemma}\label{lem:drift}
Let $t_-<t_+$, and let $U\in C^1(\overline\Om\times[t_-,t_+];\R^2)$ be such
that $\nabla\cdot U=0$ in $\Om\times[t_-,t_+]$ and $U=0$ on
$\partial\Om\times[t_-,t_+]$.
\begin{itemize}
\item[(i)]
For each $\psi\in C_0^\infty(\Om)$ there exists a classical solution
$w\in C^{2,1}(\overline\Om\times[t_-,t_+])$ of
\begin{equation}\label{eq:drift-eq}
\begin{cases}
 w_t+U\cdot\nabla w=\Delta w,
 &\text{in }\Om\times(t_-,t_+],\\
 \partial_\nu w=0,
 &\text{on }\partial\Om\times(t_-,t_+],
\end{cases}
\end{equation}
with $w(\cdot,t_-)=\psi$.
\item[(ii)]
Every solution
$w\in C^0(\overline\Om\times[t_-,t_+])\cap C^{2,1}(\overline\Om\times(t_-,t_+])$ of
\eqref{eq:drift-eq} satisfies
\[\min_{\overline\Om}w(\cdot,t_-)\le w\le\max_{\overline\Om}w(\cdot,t_-) \quad\text{ in }
\overline\Om\times[t_-,t_+].
\]
For $t_-\le t\le t_+$, it also satisfies
\begin{equation}\label{eq:drift-L1}
 \int_\Om w(x,t)\dd x=\int_\Om w(x,t_-)\dd x
 \quad\text{and}\quad
 \|w(\cdot,t)\|_{L^1(\Om)}\le\|w(\cdot,t_-)\|_{L^1(\Om)}.
\end{equation}
For every $t\in(t_-,t_+]$ with $t-t_-\le1$, we have
\begin{equation}\label{eq:drift-decay}
 \|w(\cdot,t)\|_{L^\infty(\Om)}\le\frac{k}{t-t_-}\|w(\cdot,t_-)\|_{L^1(\Om)}.
\end{equation}
For every $t\in(t_-,t_+]$ with $t-t_-\ge2$, we also have
\begin{equation}\label{eq:drift-mix}
 \left\|w(\cdot,t)-\fint_\Om w(x,t_-)\dd x\right\|_{L^\infty(\Om)}
 \le k e^{-(t-t_-)/k}\|w(\cdot,t_-)\|_{L^1(\Om)}.
\end{equation}

Both estimates hold with the same $k=k(\Om)\ge1$, independent of $U$, $w$ and the time interval.
\end{itemize}
\end{lemma}

\begin{proof}
(i)\quad
Classical Schauder theory \cite[Theorem~IV.5.3]{LSU} applies because $\psi\in C_0^\infty(\Om)$ satisfies $\partial_\nu\psi=0$.

(ii)\quad
The maximum principle gives the two-sided bound. For $\phi\in C^2(\R)$, 
\begin{equation}\label{eq:drift-test}
 \frac{\dd}{\dd t}\int_\Om\phi(w)\dd x
 =-\int_\Om\phi''(w)|\nabla w|^2\dd x,
 \quad t_-<t\le t_+.
\end{equation}
Apply this identity to $\phi(s)=s$ and to $\phi(s)=\sqrt{s^2+\varepsilon^2}$ for $\varepsilon>0$.
Using continuity at $t=t_-$ and letting $\varepsilon\rightarrow 0$ in the second case gives \eqref{eq:drift-L1}.

Next we show \eqref{eq:drift-decay}.  If $\|w(\cdot,t_-)\|_{L^1(\Om)}=0$, then $w\equiv0$ by \eqref{eq:drift-L1}. If $\|w(\cdot,t_-)\|_{L^1(\Om)}>0$, then the Gagliardo--Nirenberg inequality provides $C_{\rm GN}=C_{\rm GN}(\Om)\ge1$ such that
\[
 \|\varphi\|_{L^2(\Om)}^4
 \le C_{\rm GN}\left(\|\nabla\varphi\|_{L^2(\Om)}^2\|\varphi\|_{L^1(\Om)}^2
 +\|\varphi\|_{L^1(\Om)}^4\right),
 \quad\varphi\in W^{1,2}(\Om).
\]
Since $\|w(\cdot,t)\|_{L^1(\Om)}\le \|w(\cdot,t_-)\|_{L^1(\Om)}$ by \eqref{eq:drift-L1}, this gives
\[
 \|w\|_{L^2(\Om)}^4\le C_{\rm GN}\left(\|w(\cdot,t_-)\|_{L^1(\Om)}^2\|\nabla w\|_{L^2(\Om)}^2+\|w(\cdot,t_-)\|_{L^1(\Om)}^4\right).
\]
Together with \eqref{eq:drift-test} for $\phi(s)=s^2$, this yields
\[
 \frac{\dd}{\dd t}\|w(\cdot,t)\|_{L^2(\Om)}^2
 \le-\frac2{C_{\rm GN}\|w(\cdot,t_-)\|_{L^1(\Om)}^2}\|w(\cdot,t)\|_{L^2(\Om)}^4+2\|w(\cdot,t_-)\|_{L^1(\Om)}^2,
 \quad t_-<t\le t_+.
\]
The function $C_{\rm GN}\|w(\cdot,t_-)\|_{L^1(\Om)}^2(1+(t-t_-)^{-1})$ is a supersolution of this
inequality, because $C_{\rm GN}\ge1$, and it is unbounded as $t\searrow t_-$.
Comparison therefore gives
\[
 \|w(\cdot,t)\|_{L^2(\Om)}^2\le C_{\rm GN}\|w(\cdot,t_-)\|_{L^1(\Om)}^2\left(1+(t-t_-)^{-1}\right),
 \quad t_-<t\le t_+.
\]
Since $1+(t-t_-)^{-1}\le2(t-t_-)^{-1}$ for $t-t_-\le1$, we obtain
\begin{equation}\label{eq:drift-L2}
 \|w(\cdot,t)\|_{L^2(\Om)}
 \le C(t-t_-)^{-\frac12}\|w(\cdot,t_-)\|_{L^1(\Om)},
 \quad 0<t-t_-\le1.
\end{equation}
We claim that, whenever $t_-\le t'<t\le t_+$ and $t-t'\le1$,
\begin{equation}\label{eq:drift-Linfty}
 \|w(\cdot,t)\|_{L^\infty(\Om)}
 \le C(t-t')^{-\frac12}\|w(\cdot,t')\|_{L^2(\Om)}.
\end{equation}
To show \eqref{eq:drift-Linfty}, for $\psi\in C_0^\infty(\Om)$  we  consider the backward problem
\[
 \begin{cases}
 -z_s-U\cdot\nabla z=\Delta z,&\text{in }\Om\times(t',t),\\
 \partial_\nu z=0,&\text{on }\partial\Om\times(t',t),\\
 z(\cdot,t)=\psi,&\text{in }\Om.
 \end{cases}
\]
In the time variable $r=t-s$, the drift is $-U(\cdot,t-r)$.
It is divergence free and vanishes on $\partial\Om$, so part (i) gives a solution.
Integration by parts gives
\[
\begin{aligned}
 \frac{\dd}{\dd s}\int_\Om wz\dd x
 &=\int_\Om(\Delta w-U\cdot\nabla w)z\dd x
 -\int_\Om w(\Delta z+U\cdot\nabla z)\dd x\\
 &=-\int_\Om U\cdot\nabla(wz)\dd x=0,
 \quad t'<s<t.
\end{aligned}
\]
Applying \eqref{eq:drift-L2} to $z(\cdot,t-r)$ for $0\le r\le t-t'$ gives
\[
\begin{aligned}
 \left|\int_\Om w(\cdot,t)\psi\dd x\right|
 &=\left|\int_\Om w(\cdot,t')z(\cdot,t')\dd x\right|\\
 &\le C(t-t')^{-\frac12} \|w(\cdot,t')\|_{L^2(\Om)} \|\psi\|_{L^1(\Om)},
\end{aligned}
\]
and \eqref{eq:drift-Linfty} follows, as $\psi$ was arbitrary.
Fix a constant $C\ge1$ in \eqref{eq:drift-L2} and \eqref{eq:drift-Linfty}. It depends only on $\Om$.
Applying \eqref{eq:drift-Linfty} at $t'=(t_-+t)/2$ and then \eqref{eq:drift-L2} gives \eqref{eq:drift-decay} with coefficient $2C^2$.

It remains to show \eqref{eq:drift-mix}. Choose the Poincar\'e constant $\lambda_P=\lambda_P(\Om)>0$ such that, for every $\varphi\in W^{1,2}(\Om)$,
\[
 \lambda_P\Bigr{\|}\varphi-\fint_\Om\varphi(y)\dd y\Bigr{\|}_{L^2(\Om)}^2
 \le\|\nabla\varphi\|_{L^2(\Om)}^2.
\]
The function $\widehat w=w-\fint_\Om w(x,t_-)\dd x$ solves \eqref{eq:drift-eq} and has zero mean. Hence \eqref{eq:drift-test} gives
\[
 \frac{\dd}{\dd t}\|\widehat w\|_{L^2(\Om)}^2
 \le-2\lambda_P\|\widehat w\|_{L^2(\Om)}^2.
\]
For $t-t_-\ge2$, this decay, \eqref{eq:drift-Linfty} and \eqref{eq:drift-L2} give
\[
\begin{aligned}
 \|\widehat w(\cdot,t)\|_{L^\infty(\Om)}
 &\le C\|\widehat w(\cdot,t-1)\|_{L^2(\Om)}
 \le Ce^{-\lambda_P(t-t_--2)}\|\widehat w(\cdot,t_-+1)\|_{L^2(\Om)}\\
 &\le Ce^{-\lambda_P(t-t_--2)}\|w(\cdot,t_-+1)\|_{L^2(\Om)}
 \le C^2e^{2\lambda_P}e^{-\lambda_P(t-t_-)}\|w(\cdot,t_-)\|_{L^1(\Om)}.
\end{aligned}
\]
Fix $k=\max\{2C^2,C^2e^{2\lambda_P},\frac{1}{\lambda_P}\}$. Then $k$ bounds both coefficients, and $\frac{1}{k}\le\lambda_P$ gives \eqref{eq:drift-mix}. 
\end{proof}

The constant $k$ is independent of $U$ because the drift, being divergence free and zero on $\partial\Om$, drops out of the identity \eqref{eq:drift-test} and of the duality argument in the proof.
We now take the fluid velocity as the drift. Part~(i) of the next lemma represents $c$ in terms of $n$ and an earlier value of $c$, by testing with solutions of the backward problem. This representation is used repeatedly in Sections~\ref{sec:energy} and~\ref{sec:scale}. Part~(ii) shows that $c$ is bounded away from zero, uniformly in time. This is why no condition on the behavior of $f$ at zero is needed.
\begin{lemma}\label{lem:basic}
Let $(n,c,u,P)$ be the classical solution from Lemma~\ref{lem:local}.
\begin{itemize}
\item[(i)]
Let $0<t_-<t<T_{\max}$ and $0\le\psi\in C_0^\infty(\Om)$. There exists 
$0\le z\in C^{2,1}(\overline\Om\times[t_-,t])$ solving
\begin{equation}\label{eq:dual-eq}
\begin{cases}
 -z_s-u\cdot\nabla z=\Delta z,
 &\text{in }\Om\times[t_-,t),\\
 \partial_\nu z=0,
 &\text{on }\partial\Om\times[t_-,t),\\
 z(\cdot,t)=\psi,&\text{in }\Om.
\end{cases}
\end{equation}
For every $s_1\in[t_-,t]$, we have
\begin{equation}\label{eq:dual}
 e^{-(t-s_1)}\int_\Om c(\cdot,s_1)z(\cdot,s_1)\dd x
 =e^{-(t-t_-)}\int_\Om c(\cdot,t_-)z(\cdot,t_-)\dd x
 +\int_{t_-}^{s_1}e^{-(t-s)}\int_\Om nz\dd x\dd s.
\end{equation}
For $t_-\le s<t$ and $x\in\Om$, we have
\begin{equation}\label{eq:dual-z}
\begin{gathered}
 \|z(\cdot,s)\|_{L^1(\Om)}=\|\psi\|_{L^1(\Om)},\\
 \|z(\cdot,s)\|_{L^\infty(\Om)}\le\frac{k}{t-s}\|\psi\|_{L^1(\Om)},
 \quad t-s\le1,\\
 z(x,s)\ge\left\{\frac1{|\Om|}-k e^{-(t-s)/k}\right\}\|\psi\|_{L^1(\Om)},
 \quad t-s\ge2.
\end{gathered}
\end{equation}

Here, $k=k(\Om)$ is the constant given in Lemma~\ref{lem:drift}.
\item[(ii)]
For every $x\in\overline\Om$,  
\begin{equation}\label{eq:lower}
 c(x,t)\ge\delta,
 \quad 0\le t<T_{\max}.
\end{equation}

The constant $\delta\in(0,1]$ depends only on $\Om$, $m_0$ and $\inf_{\overline\Om}c_0$.
\end{itemize}
\end{lemma}

\begin{proof}
(i)\quad
Since $t_->0$, the time-reversed drift is $C^1$, divergence free and zero on $\partial\Om$. Lemma~\ref{lem:drift} therefore gives   $z\ge 0$ and all three bounds in \eqref{eq:dual-z}. Integration by parts in \eqref{sys} and \eqref{eq:dual-eq} gives
\[
\begin{aligned}
 \frac{\dd}{\dd s}\int_\Om cz\dd x
 &=\int_\Om(\Delta c-u\cdot\nabla c-c+n)z\dd x
 -\int_\Om c(\Delta z+u\cdot\nabla z)\dd x\\
 &=-\int_\Om cz\dd x+\int_\Om nz\dd x,
 \qquad t_-<s<t.
\end{aligned}
\]
Multiplication by $e^{-(t-s)}$ and integration from $t_-$ to $s_1$ give \eqref{eq:dual}.

(ii)\quad
The comparison principle gives $c(x,t)\ge e^{-t}\inf_{\overline\Om}c_0$. Fix $C\ge2$, depending only on $\Om$, such that
\[
 \frac1{|\Om|}-k e^{-s/k}\ge\frac1{2|\Om|},
 \qquad s\ge C.
\]
Fix $t\in(C+1,T_{\max})$ and any nonnegative $\psi\in C_0^\infty(\Om)$ with $\int_\Om\psi\dd x=1$.
Take $t_-=t-C-1$ and let $z$ be the solution from part (i).
Since $c,n,z\ge0$, \eqref{eq:dual} with $s_1=t$, together with \eqref{eq:dual-z} and \eqref{eq:mass}, gives
\[
 \int_\Om c(\cdot,t)\psi\dd x
 \ge\int_{t_-}^{t_-+1}e^{-(t-s)}\int_\Om n(x,s)z(x,s)\dd x\dd s
 \ge \frac{m_0 e^{-(C+1)}}{2|\Om|}.
\]
Since $\psi$ is arbitrary and $c$ is continuous, the same lower bound holds pointwise.
Combining it with the comparison bound for $0\le t\le C+1$ gives \eqref{eq:lower} with
\[
 \delta=e^{-(C+1)}\min\left\{1,\inf_{\overline\Om}c_0,\frac{m_0}{2|\Om|}\right\}.
\]
\end{proof}
The remaining preliminaries are standard. In Lemmas~\ref{lem:grad}, \ref{lem:old}, \ref{lem:split} and~\ref{lem:bump}, we estimate $\nabla c$ and $n$ on short time intervals through their variation-of-constants formulas. For this we need the following estimates for the Neumann heat semigroup $(e^{t\Delta})_{t\ge0}$ on $\Om$. They follow from \cite[Lemma~1.3]{Winkler2010}.
\begin{lemma}\label{lem:semigroup}
Let $0<s\le1$, $1\le p\le\infty$, $\varphi\in C^0(\overline\Om)$ and $v\in C^0(\overline\Om;\R^2)$. Then
\begin{gather}
 \|\nabla e^{s\Delta}\varphi\|_{L^\infty(\Om)}
 +\|e^{s\Delta}\nabla\cdot v\|_{L^\infty(\Om)}
 \le Cs^{-\frac12-\frac1p}\left\{\|\varphi\|_{L^p(\Om)}+\|v\|_{L^p(\Om)}\right\},
 \label{eq:sg1}\\
 \|\nabla e^{s\Delta}\nabla\cdot v\|_{L^\infty(\Om)}
 \le Cs^{-1-\frac1p}\|v\|_{L^p(\Om)}.
 \label{eq:sg2}
\end{gather}
Here, $C=C(\Om)\ge1$ is independent of $p$ and $s$.
\end{lemma}
\begin{proof}
Since $s\le1$, \eqref{eq:sg1} follows from \cite[Lemma~1.3~(ii),~(iv)]{Winkler2010}.
For $p=1$, the bound for $e^{s\Delta}\nabla\cdot v$ follows from
\cite[Lemma~1.3~(ii)]{Winkler2010} by duality.
Writing $\nabla e^{s\Delta}\nabla\cdot v=\nabla e^{\frac s2\Delta}\bigl(e^{\frac s2\Delta}\nabla\cdot v\bigr)$
and applying \eqref{eq:sg1} with $p=\infty$ and then with $p$ gives \eqref{eq:sg2}.
\end{proof}

For the fluid equation, we use the following Stokes semigroup and interpolation estimates. They enter the bounds for $u$ in Lemmas~\ref{lem:fluid} and~\ref{lem:ext}.

\begin{lemma}\label{lem:stokes}
For all
$v\in L^2(\Om;\R^2)$ and $s>0$, the Stokes semigroup satisfies
\begin{gather}
 \|e^{-s A}\PP v\|_{L^2(\Om)}
 +s^\frac14\|e^{-s A}\PP v\|_{L^4(\Om)}
 \le Cs^{-\frac12}\|v\|_{L^1(\Om)},
 \label{eq:st1}\\
 \|\nabla e^{-s A}\PP v\|_{L^2(\Om)}
 \le C\min\left\{s^{-\frac12}\|v\|_{L^2(\Om)},\,
 s^{-1}\|v\|_{L^1(\Om)}\right\},
 \label{eq:st2}\\
 \|\nabla e^{-s A}\PP v\|_{L^4(\Om)}
 \le C\min\left\{s^{-\frac34}\|v\|_{L^2(\Om)},\,
 s^{-\frac54}\|v\|_{L^1(\Om)}\right\},
 \label{eq:st3}\\
 \|A^\alpha e^{-s A}\PP v\|_{L^2(\Om)}
 \le C\min\left\{s^{-\alpha}\|v\|_{L^2(\Om)},\,
 s^{-\frac{1+\alpha}2}\|v\|_{L^{\frac2{2-\alpha}}(\Om)}\right\}.
 \label{eq:st4}
\end{gather}
For every $v\in W_0^{1,2}(\Om;\R^2)$, we also have
\begin{equation}\label{eq:lady}
 \|v\|_{L^4(\Om)}^4\le C\|v\|_{L^2(\Om)}^2\|\nabla v\|_{L^2(\Om)}^2
 \quad\text{and}\quad
 \|v\|_{L^{\frac2{1-\alpha}}(\Om)}\le C\|\nabla v\|_{L^2(\Om)}.
\end{equation}
For every $v\in D(A)$, we also have
\begin{equation}\label{eq:GN-stokes}
 \|A^\frac12 v\|_{L^2(\Om)}=\|\nabla v\|_{L^2(\Om)}
 \quad\text{and}\quad
 \|\nabla v\|_{L^4(\Om)}
 \le C\|\nabla v\|_{L^2(\Om)}^\frac12\|A v\|_{L^2(\Om)}^\frac12.
\end{equation}
Here, $C=C(\Om,\alpha)\ge1$.
\end{lemma}
\begin{proof}
By \cite{GigaStokes} and \cite[Lemmas~2.2 and~2.3]{CaoLankeit}, there is $C>0$ such that
\[
\|A^\alpha e^{-sA}\psi\|_{L^2(\Om)}\le Cs^{-\alpha}\|\psi\|_{L^2(\Om)}
\]
for all $\psi\in L^2_\sigma(\Om) $ and $s>0$,
\begin{equation}\label{eq:st-pq}
 \|e^{-sA}\PP v\|_{L^{p_2}(\Om)}
 +s^\frac12\|\nabla e^{-sA}\PP v\|_{L^{p_2}(\Om)}
 \le Cs^{-(\frac1{p_1}-\frac1{p_2})}\|v\|_{L^{p_1}(\Om)}
\end{equation}
for all $v\in L^2(\Om;\R^2)$, $s>0$ and $(p_1,p_2)\in\{(\frac43,4),(2,2),(2,4),(\frac2{2-\alpha},2)\}$.
For $p\in\{\frac43,2\}$, \eqref{eq:st-pq} with $p_2=4$ and the Gagliardo--Nirenberg inequality
$\|\phi\|_{L^\infty(\Om)}\le C\|\nabla\phi\|_{L^4(\Om)}^{1/2}\|\phi\|_{L^4(\Om)}^{1/2}$ for $\phi=e^{-sA}\PP\psi\in D(A)$ give
$\|e^{-sA}\PP\psi\|_{L^\infty(\Om)}\le Cs^{-\frac1p}\|\psi\|_{L^p(\Om)}$.
Since $\PP e^{-sA}\PP$ is self-adjoint in $L^2(\Om;\R^2)$, duality yields \eqref{eq:st1}.
The first entries of the minima in \eqref{eq:st2}--\eqref{eq:st4} follow from \eqref{eq:st-pq} with $p_1=2$ and from the bound for $A^\alpha e^{-sA}$.
For the second entries, we write $e^{-sA}\PP v=e^{-\frac s2A}\bigl(e^{-\frac s2A}\PP v\bigr)$, apply the first entries to the outer factor, and estimate the inner factor in $L^2(\Om)$ by \eqref{eq:st1} or by \eqref{eq:st-pq} with $(p_1,p_2)=(\frac2{2-\alpha},2)$.
Finally, \eqref{eq:lady} consists of the Ladyzhenskaya and Sobolev inequalities, and \eqref{eq:GN-stokes} follows from integration by parts, the Gagliardo--Nirenberg inequality and $\|v\|_{W^{2,2}(\Om)}\le C\|A v\|_{L^2(\Om)}$.
\end{proof}

The next two inequalities are of Trudinger--Moser type. The first is a consequence of \cite[Lemma~2.2]{Winkler2020} (see also \cite[Lemma~2.3]{AhnHwang}). It bounds $\int_\Om\theta|g|\dd x$ by the entropy of $\theta$, the Dirichlet integral of $g$ and $(\int_\Om|g|\dd x)^2$. We use it in Lemma~\ref{lem:entropy} with $\theta=n$ and $g=\ln(1+n)$, and in Lemma~\ref{lem:energy} with $g=|u|$ to estimate the buoyancy term.
\begin{lemma}\label{lem:functional}
There exists $C=C(\Om,m_0)>0$ such that whenever $\theta\in C^0(\overline\Om)$ is nonnegative with $\int_\Om\theta\dd x=m_0$ and $g\in W^{1,2}(\Om)$, for each $a>0$ we have
\begin{equation}\label{eq:TM}
 \int_\Om\theta|g|\dd x
 \le\frac1a\int_\Om\theta\ln\frac{|\Om|\theta}{m_0}\dd x
 +Cam_0\int_\Om|\nabla g|^2\dd x
 +Cam_0\left(\int_\Om|g|\dd x\right)^2
 +\frac{Cm_0}a.
\end{equation}
\end{lemma}

The second inequality is needed in Section~\ref{sec:scale}. There we use an entropy inequality for $\ln(1+\tau\,n)$ whose constants do not depend on the small parameter $\tau>0$ (Lemma~\ref{lem:ent-scale}), and the $L^2$ norm of $\ln(1+\tau\,n)$ is small. The following inequality of Adachi--Tanaka type suits this situation, because its right-hand side is proportional to $\int_\Om\varphi^2\dd x$.
\begin{lemma}\label{lem:AT}
There exist $\beta_\star=\beta_\star(\Om)\in(0,2]$ and $C=C(\Om)\ge1$ such that
\begin{equation}\label{eq:AT}
 \int_\Om\left(e^{\beta_\star\varphi^2}-1\right)\dd x
 \le C\int_\Om\varphi^2\dd x 
\end{equation}
for all  $\varphi\in W^{1,2}(\Om)$ satisfying
$
\int_\Om|\nabla\varphi|^2\dd x+\int_\Om\varphi^2\dd x\le1$.
\end{lemma}

\begin{proof}
The subcritical Adachi--Tanaka inequality \cite{AdachiTanaka} gives  
\[
 \int_{\R^2}(e^{2w^2}-1)\dd x\le C\int_{\R^2}w^2\dd x
\]
for $w\in W^{1,2}(\R^2)$ with $\|\nabla w\|_{L^2(\R^2)}=1$.
When this norm lies in $(0,1]$, the same estimate follows by normalizing $w$ and using $e^{a s}-1\le a(e^s-1)$ for $0\le a\le1$ and $s\ge0$.
The zero-gradient case is immediate, since an $L^2(\R^2)$ function with
zero gradient vanishes.

Choose a linear reflection extension $E$ that is bounded from $L^2(\Om)$
to $L^2(\R^2)$ and from $W^{1,2}(\Om)$ to $W^{1,2}(\R^2)$, and agrees
with each function on $\Om$. Fix $\beta_\star\in(0,2]$ so small that
the function $w=\sqrt{\beta_\star/2}\,E\varphi$ has
$\|\nabla w\|_{L^2(\R^2)}\le1$ whenever $\varphi$ satisfies the hypothesis.
Consequently,
\[
 \int_\Om(e^{\beta_\star\varphi^2}-1)\dd x
\le\int_{\R^2}(e^{2w^2}-1)\dd x\\
 \le C\int_{\R^2}w^2\dd x
 \le C\int_\Om\varphi^2\dd x.
\]
All choices depend only on $\Om$, which proves \eqref{eq:AT}.
\end{proof}

Finally, the point at which $n$ reaches a large value may lie on or near $\partial\Om$, so the balls used in Section~\ref{sec:scale} may meet the boundary. We note the geometric properties used in this case. Parts~(i) and~(ii) of the next lemma are used in Lemma~\ref{lem:bump}, and the cutoffs in part~(iii) have zero normal derivative, as required in Lemma~\ref{lem:weight} and Proposition~\ref{lem:dual}.

\begin{lemma}\label{lem:geom}
Let $\Om\subset\R^2$ be a bounded domain with smooth boundary.
\begin{itemize}
\item[(i)]
Any two points $x,x'\in\overline\Om$ can be connected by a rectifiable path in
$\overline\Om$ whose length does not exceed $C|x-x'|$.
\item[(ii)]
For all $x_0\in\overline\Om$ and $\rho\in(0,\rho_\Om]$ we have
$|\Om\cap B_\rho(x_0)|\ge\rho^2/C$.
\item[(iii)]
For all $x_0\in\overline\Om$ and $\rho\in(0,\rho_\Om]$, there exists $\eta\in C^\infty(\overline\Om)$ with $0\le\eta\le1$ such that
\begin{equation*}
 \eta=1,\quad\text{in }\overline\Om\cap B_\rho(x_0),\quad
 \eta=0,\quad\text{in }\overline\Om\setminus B_{16\rho}(x_0),\quad
 \partial_\nu\eta=0,\quad\text{on }\partial\Om.
\end{equation*}
Its derivatives satisfy
\begin{equation}\label{eq:eta-der}
 \|\nabla\eta\|_{L^\infty(\Om)}\le\frac C\rho
 \quad\text{and}\quad
 \|\Delta\eta\|_{L^\infty(\Om)}\le\frac C{\rho^2}.
\end{equation}

\end{itemize}
Here $\rho_\Om\in(0,1]$ and $C\ge1$ depend only on $\Om$.
\end{lemma}

\begin{proof}
Parts~(i) and~(ii) follow from the smoothness and compactness of $\partial\Om$.
For~(iii), let $d=\operatorname{dist}(\cdot,\partial\Om)$ and choose $\rho_\Om\in(0,1]$ so small that $d$ is smooth on $\{x\in\overline\Om:d(x)<16\rho_\Om\}$ and each point $x$ of this set has a unique nearest point $\Pi(x)\in\partial\Om$. There, $\Pi$ is smooth and constant along normal segments, and the first and second derivatives of $d$ and $\Pi$ are bounded on $\{d\le8\rho_\Om\}$ by constants depending only on $\Om$. Fix $\zeta\in C^\infty(\R)$ with $0\le\zeta\le1$, $\zeta=1$ on $(-\infty,1]$ and $\zeta=0$ on $[2,\infty)$, so that $z\mapsto\zeta(|z|)$ is smooth on $\R^2$ with bounded derivatives. Let $x_0\in\overline\Om$ and $\rho\in(0,\rho_\Om]$.

If $d(x_0)\ge2\rho$, let $\eta(x)=\zeta(|x-x_0|/\rho)$. It equals one on $B_\rho(x_0)$ and vanishes with all its derivatives outside $B_{2\rho}(x_0)$, in particular on $\partial\Om$.

If $d(x_0)<2\rho$, let
\[
 \eta(x)=\zeta\Bigl(\frac{|\Pi(x)-x_0|}{4\rho}\Bigr)\,\zeta\Bigl(\frac{d(x)}{4\rho}\Bigr)
 \quad\text{if }d(x)<16\rho_\Om,
 \qquad\eta(x)=0\quad\text{otherwise}.
\]
This is smooth, because the second factor vanishes for $d\ge8\rho$ and $8\rho<16\rho_\Om$. If $|x-x_0|<\rho$, then $d(x)\le d(x_0)+|x-x_0|<3\rho$ and $|\Pi(x)-x_0|\le d(x)+|x-x_0|<4\rho$, so $\eta(x)=1$. If $\eta(x)\ne0$, then $d(x)<8\rho$ and $|\Pi(x)-x_0|<8\rho$, so $|x-x_0|\le d(x)+|\Pi(x)-x_0|<16\rho$. For $y\in\partial\Om$ and small $h>0$, we have $\Pi(y-h\nu(y))=y$ and $d(y-h\nu(y))=h<4\rho$, so $\eta(y-h\nu(y))=\eta(y)$ and $\partial_\nu\eta(y)=0$.

In both cases, the chain and product rules give $|\nabla\eta|\le C/\rho$ and $|\Delta\eta|\le C(\rho^{-2}+\rho^{-1})\le2C/\rho^2$, since $\rho\le1$. As $\zeta$ is fixed, $C$ depends only on $\Om$.
\end{proof}

\section{A priori estimates}\label{sec:energy}

This section contains two groups of a priori estimates. Lemmas~\ref{lem:level}--\ref{lem:energy} hold on the whole existence interval without any assumption on the size of $n$. They control the level sets of $c$, the dissipation of $\ln(1+n)$ together with $|\nabla c|^2/f^2(c)$, and the kinetic energy of $u$. Lemmas~\ref{lem:csup}--\ref{lem:split} hold as long as $n$ stays below a level $j$. They bound $c$, $\nabla c$ and $u$ in terms of $j$, reduce Theorem~\ref{thm:main} to a uniform bound for $n$ (Lemma~\ref{lem:ext}), and prepare the analysis of Section~\ref{sec:scale} on time intervals of length of order $j^{-1}$.

We begin with a function $\Psi$ adapted to the sensitivity. Let $\delta>0$ be the lower bound for $c$ from Lemma~\ref{lem:basic}.
We choose $\Psi$ so that testing the signal equation with $\Psi'(c)$ gives a diffusion term that controls $|\nabla c|^2/f(c)^2$.
In Lemma~\ref{lem:split} below, we decompose $c=H+Z$ with $H,Z\ge0$ on short time intervals, so that $c\ge\max\{Z,\delta\}$ there.
To obtain $1/f(c)^2\le\Psi''(Z)$ without assuming that $f$ is monotone, we therefore take the supremum over $\xi$ in the definition
\begin{equation}\label{eq:omega}
 \Psi(s):=\int_0^s(s-r)\left[ \sup_{\xi\ge\max\{r,\delta\}}\frac1{f(\xi)^2} \right]\dd r,
 \quad s\ge0.
\end{equation}
By \eqref{f1} and \eqref{f2}, the supremum is positive, continuous and nonincreasing in $r$, and tends to zero as $r\to\infty$. Hence $\Psi\in C^2([0,\infty))$, $\Psi(0)=\Psi'(0)=0$, and
\begin{equation}\label{eq:omega-prop}
\begin{gathered}
 \Psi''(s)=\sup_{\xi\ge\max\{s,\delta\}}\frac1{f(\xi)^2},\quad
 0\le\Psi'(s)\le\Psi''(0)s,\quad s\ge0,\\
 \lim_{s\to\infty}\Psi''(s)=0,\quad
 \lim_{s\to\infty}\frac{\Psi'(s)}s=0.
\end{gathered}
\end{equation}
The last limit follows by averaging $\Psi''$ over $[0,s]$. Since $c\ge\delta>0$, we have
\begin{equation}\label{eq:f-lower}
 \frac1{f(c)^2}\le\Psi''(c)\le\Psi''(0)
 =\sup_{\xi\ge\delta}\frac1{f(\xi)^2},
 \quad\text{in }\overline\Om\times[0,T_{\max}).
\end{equation}
Consequently, $1/f(c)\le\sqrt{\Psi''(0)}$. The function $\Psi$ and this bound depend only on $f$ and $\delta$.

Next we fix a time scale $\tau_0$ such that
\begin{equation}\label{eq:tau0}
 \tau_0\in\left(0,\tfrac12\right),\quad 6\tau_0<T_{\max}.
\end{equation}

Choose $6\tau_0$ within the time interval of the local construction in Lemma~\ref{lem:local} with $q=4$. Then $\tau_0$, the maxima of $n$ and $c$ on $\overline\Om\times[0,6\tau_0]$, and the local bounds for $c$ and $A^\alpha u$ depend only on $\Om,\alpha,\Phi,f,n_0,c_0,u_0$. We fix these quantities before choosing $j$.
The estimates below use parabolic smoothing over time intervals of length at most $2\tau_0$ that precede the time under consideration. The lower bounds $2\tau_0,3\tau_0,\ldots,6\tau_0$ for the times in Lemmas~\ref{lem:csup}--\ref{lem:split} and in Section~\ref{sec:scale} ensure that each estimate is applied only where the preceding ones are available. On the initial interval $[0,6\tau_0]$, we use the local bounds instead.

We first show that large values of $c$ occupy exponentially small sets, uniformly in time. The proof splits $c(\cdot,t)$ into the part produced by $n$ during a short interval before $t$, which has small mass, and the remainder, which the duality representation of Lemma~\ref{lem:basic} bounds pointwise. Apart from mass conservation, no information on $n$ or $u$ is used.
\begin{lemma}\label{lem:level}
Let $k=k(\Om)$ be the constant in Lemma~\ref{lem:drift} and set $\kappa=1/(k m_0)$, which depends only on $\Om$ and $m_0$. For every $L\ge0$, we have
\begin{equation}\label{eq:level}
 \left|\left\{x\in\Om\;\middle|\;c(x,t)>L\right\}\right|\le Ce^{-\kappa L},
 \quad 0\le t<T_{\max}.
\end{equation}
For each $\beta>0$ and $0\le t<T_{\max}$, we also have
\begin{equation}\label{eq:level-cons}
 \int_\Om\Psi\left(c(x,t)\right)\dd x\le C,\quad
 \fint_\Om e^{\beta\Psi'(c(x,t))}\dd x\le C_\beta.
\end{equation}
The constant $C\ge1$ depends only on $\Om,\alpha,\Phi,f,n_0,c_0,u_0$, and $C_\beta$ also depends on $\beta$. Both are independent of $L$ and $t$.
\end{lemma}

\begin{proof}
Choose a fixed threshold $L_0\ge1$ such that
\[
 L_0\ge\max_{\overline\Om\times[0,\tau_0]}c,
 \quad L_0\ge1+\frac{k}{\tau_0}
       \max\left\{\int_\Om c_0\dd x,m_0\right\}.
\]
For $t\in[0,\tau_0]$, the set in \eqref{eq:level} is empty when $L\ge L_0$.
Fix $t\in(\tau_0,T_{\max})$ and $L>L_0$, and choose
\[
 s_L=\tau_0e^{-\kappa(L-L_0)}\in(0,\tau_0).
\]
Since $n$ and $u$ are Lipschitz continuous on $\overline\Om\times[t-s_L,t]$, Schauder theory \cite[Theorem~IV.5.3]{LSU} gives a solution
$Z\in C^{2,1}(\overline\Om\times[t-s_L,t])$ of
\[
\begin{cases}
 Z_s+u\cdot\nabla Z=\Delta Z-Z+n, &\text{in }\Om\times(t-s_L,t],\\
 \partial_\nu Z=0, &\text{on }\partial\Om\times(t-s_L,t],\\
 Z(\cdot,t-s_L)=0.
\end{cases}
\]
Comparison gives $Z\ge0$. The transport term has zero integral, so mass
conservation yields
\[
 \int_\Om Z(x,t)\dd x\le m_0s_L.
\]
On $[t-s_L,t]$, the difference $c-Z$ solves the homogeneous signal equation
with zero normal derivative and initial value $c(\cdot,t-s_L)$.
Take a nonnegative $\psi\in C_0^\infty(\Om)$ with $\int_\Om\psi=1$, and let
$z$ be the backward solution from Lemma~\ref{lem:basic}~(i) with $t_-=t-\tau_0$.
Using \eqref{eq:dual-eq}, we obtain
\[
 \frac{\dd}{\dd s}\int_\Om(c-Z)z\dd x=-\int_\Om(c-Z)z\dd x,
 \quad t-s_L<s<t.
\]
Using \eqref{eq:dual} at $s_1=t-s_L$, \eqref{eq:dual-z} and mass
conservation, we obtain
\[
\begin{aligned}
 \int_\Om(c-Z)(\cdot,t)\psi\dd x
 &=e^{-s_L}\int_\Om c(\cdot,t-s_L)z(\cdot,t-s_L)\dd x\\
 &\le\frac{k}{\tau_0}\max\left\{\int_\Om c_0\dd x,m_0\right\}
 +\int_{t-\tau_0}^{t-s_L}\frac{k m_0}{t-s}\dd s\\
 &\le L_0-1+\frac1\kappa\ln\frac{\tau_0}{s_L}=L-1.
\end{aligned}
\]
Since $\psi$ is arbitrary, $(c-Z)(\cdot,t)\le L-1$. Hence
\[
 \{c(\cdot,t)>L\}\subset\{Z(\cdot,t)>1\},\quad
 |\{c(\cdot,t)>L\}|\le m_0s_L
 =m_0\tau_0e^{\kappa L_0}e^{-\kappa L}.
\]
For $0\le L\le L_0$, use the bound $|\Om|$ for the level-set measure.
This proves \eqref{eq:level}, for example with
$C=1+(|\Om|+m_0\tau_0)e^{\kappa L_0}$. This constant is independent of $L$ and $t$.

For $0\le t<T_{\max}$, the layer-cake representation and \eqref{eq:level} give
\begin{align*}
 \int_\Om\Psi(c(x,t))\dd x
 &=\int_0^\infty\Psi'(L)\left|\{c(\cdot,t)>L\}\right|\dd L
 \le C\int_0^\infty\Psi'(L)e^{-\kappa L}\dd L\le C,\\
 \int_\Om e^{\beta\Psi'(c(x,t))}\dd x
 &=|\Om|+\beta\int_0^\infty\Psi''(L)e^{\beta\Psi'(L)}
       \left|\{c(\cdot,t)>L\}\right|\dd L\\
 &\le|\Om|+C_\beta\int_0^\infty\Psi''(L)
       e^{\beta\Psi'(L)-\kappa L}\dd L\le C_\beta.
\end{align*}
Indeed, \eqref{eq:omega-prop} gives $\Psi'(L)\le\Psi''(0)L$ and, for each
$\beta>0$,
\[
 \beta\Psi'(L)\le\frac{\kappa L}{2}+C_\beta,\quad L\ge0.
\]
Together with $\Psi''(L)\le\Psi''(0)$, these bounds show that the integrals
on the right are finite. This proves \eqref{eq:level-cons}.
\end{proof}

\begin{remark}\label{rem:f2}
Hypothesis~\eqref{f2} is used only to ensure that $\Psi''(0)$ is finite and that $\Psi'(s)/s\to0$ as $s\to\infty$. The second property gives $\beta\Psi'(L)\le\kappa L/2+C_\beta$ for every $\beta>0$, so that the exponential integrals in \eqref{eq:level-cons}, and later in \eqref{eq:pot-int}, are finite for every $\beta>0$. These integrals absorb the production terms $\int_\Om n\Psi'(c)\dd x$ in Lemma~\ref{lem:logdiss} and $\int_\Om n\Psi'(Z)\dd x$ in Lemma~\ref{lem:budget}, where $\beta$ is a large constant determined by $\Om$ and $m_0$. For the logarithmic sensitivity $f(\xi)=b\xi$, the function $\Psi'$ is even bounded. If instead $f$ were a positive constant $f_0$, which \eqref{f2} excludes, then $\Psi'(s)=s/f_0^2$, and the proof of Lemma~\ref{lem:level} would bound the second integral in \eqref{eq:level-cons} only for $\beta<\kappa f_0^2$. In Lemma~\ref{lem:logdiss}, this would impose a smallness condition involving $m_0$ and the sensitivity $1/f_0$, in line with the possibility of blow-up for constant sensitivity and large mass.
\end{remark}

Testing the signal equation with $\Psi'(c)$ yields the dissipation term $\int_\Om\Psi''(c)|\nabla c|^2\dd x$, but also the production term $\int_\Om n\Psi'(c)\dd x$. To control the latter, we use the dissipation $\int_\Om|\nabla\ln(1+n)|^2\dd x$, which arises when the density equation is tested with $1/(1+n)$. The next lemma bounds the entropy of $n$ by this dissipation. More generally, it bounds $\int_\Om(1+n)\varphi\dd x$ by the dissipation and an exponential integral of $\varphi$. It also provides the estimate of the buoyancy term in Lemma~\ref{lem:energy}.

\begin{lemma}\label{lem:entropy}
There exists $C_{\rm E}=C_{\rm E}(\Om,m_0)\ge1$ such that for each $\varphi\in C^0(\overline\Om)$ and $0<t<T_{\max}$, we have
\begin{gather}
 \int_\Om n(x,t)\ln(1+n(x,t))\dd x
 \le C_{\rm E}\int_\Om|\nabla\ln(1+n(x,t))|^2\dd x+C_{\rm E},
 \label{eq:entropy-n}\\
 \begin{aligned}
 \int_\Om(1+n(x,t))\varphi(x)\dd x
 &\le C_{\rm E}\int_\Om|\nabla\ln(1+n(x,t))|^2\dd x+C_{\rm E}\\
 &\quad+(|\Om|+m_0)\ln\left(\fint_\Om e^{\varphi(x)}\dd x\right).
 \end{aligned}
 \label{eq:ent-ineq}
\end{gather}
\end{lemma}

\begin{proof}
Fix $t\in(0,T_{\max})$ and write $n=n(\cdot,t)$. Let $C_1$ be the constant in Lemma~\ref{lem:functional}, and apply \eqref{eq:TM} with $\theta=n$, $g=\ln(1+n)$ and $a=2$. Since $n\ln n\le n\ln(1+n)$ and $0\le\ln(1+n)\le n$, \eqref{eq:mass} gives
\[
\begin{aligned}
 \int_\Om n\ln(1+n)\dd x
 &\le\frac12\int_\Om n\ln(1+n)\dd x
 +\frac{m_0}2\left|\ln\frac{|\Om|}{m_0}\right|\\
 &\quad+2C_1m_0\int_\Om|\nabla\ln(1+n)|^2\dd x
 +2C_1m_0^3+\frac{C_1m_0}2.
\end{aligned}
\]
Hence \eqref{eq:entropy-n} holds with
\[
 C_{\rm E}=1+m_0+4C_1m_0+4C_1m_0^3+C_1m_0+m_0\left|\ln\frac{|\Om|}{m_0}\right|,
\]
which depends only on $\Om$ and $m_0$. By mass conservation,
$\int_\Om (1+n)/(|\Om|+m_0)\dd x=1$.
Since $\ln$ is concave, Jensen's inequality with this weight gives
\[
\begin{aligned}
 \int_\Om\frac{1+n}{|\Om|+m_0}
    \ln\left(\frac{(|\Om|+m_0)e^\varphi}{|\Om|(1+n)}\right)\dd x
 &\le \ln\left(\int_\Om\frac{1+n}{|\Om|+m_0}
    \frac{(|\Om|+m_0)e^\varphi}{|\Om|(1+n)}\dd x\right)\\
 &=\ln\left(\fint_\Om e^\varphi\dd x\right).
\end{aligned}
\]
Expanding the logarithm on the left and using $\ln\frac{|\Om|(1+n)}{|\Om|+m_0}\le\ln(1+n)$, we obtain
\[
 \int_\Om(1+n)\varphi\dd x
 \le\int_\Om(1+n)\ln(1+n)\dd x
       +(|\Om|+m_0)\ln\left(\fint_\Om e^\varphi\dd x\right).
\]
Since $\int_\Om\ln(1+n)\dd x\le m_0$, \eqref{eq:entropy-n} and the choice of $C_{\rm E}$ give \eqref{eq:ent-ineq}.
\end{proof}

We now combine Lemmas~\ref{lem:level} and~\ref{lem:entropy} to bound the time integrals of $|\nabla\ln(1+n)|^2$ and $|\nabla c|^2/f^2(c)$. The two quantities control each other. The chemotactic term in the equation for $\ln(1+n)$ is controlled by $|\nabla c|^2/f^2(c)$. The $\Psi$-estimate for $c$ bounds the latter by the production term $\int_\Om n\Psi'(c)\dd x$, and Lemma~\ref{lem:entropy} bounds this term by half of the dissipation of $\ln(1+n)$, up to a constant. This closes the estimate on every time interval of length at most one.

\begin{lemma}\label{lem:logdiss}
For $0\le t<t'<T_{\max}$ with $t'-t\le1$, we have
\begin{equation*}
 \int_t^{t'}\int_\Om\frac{|\nabla c|^2}{f^2(c)}\dd x\dd s\le C,\quad
 \int_t^{t'}\int_\Om|\nabla\ln(1+n)|^2\dd x\dd s\le C.
\end{equation*}
Here, $C=C(\Om,\alpha,\Phi,f,n_0,c_0,u_0)\ge1$ is independent of $t$ and $t'$.
\end{lemma}

\begin{proof}
The transport terms integrate to zero because $\nabla\cdot u=0$ and $u=0$ on $\partial\Om$.
For $0<s<T_{\max}$, we use \eqref{eq:omega-prop} and integrate by parts in the signal and density equations of \eqref{sys} to obtain
\begin{gather*}
 \frac{\dd}{\dd s}\int_\Om\Psi(c)\dd x
 =-\int_\Om\Psi''(c)|\nabla c|^2\dd x
   +\int_\Om\Psi'(c)(n-c)\dd x,\\
\begin{aligned}
 \frac{\dd}{\dd s}\int_\Om\ln(1+n)\dd x
 &=\int_\Om|\nabla\ln(1+n)|^2\dd x
   -\int_\Om\frac n{1+n}\frac{\nabla c}{f(c)}\cdot\nabla\ln(1+n)\dd x\\
 &\ge\frac12\int_\Om|\nabla\ln(1+n)|^2\dd x
       -\frac12\int_\Om\frac{|\nabla c|^2}{f^2(c)}\dd x.
\end{aligned}
\end{gather*}
Fix $0<t<t'<T_{\max}$ with $t'-t\le1$. Since $\Psi,\Psi'\ge0$, the first relation, \eqref{eq:f-lower}, and \eqref{eq:level-cons} give
\begin{equation}\label{eq:logdiss1}
\begin{aligned}
 \int_t^{t'}\int_\Om\frac{|\nabla c|^2}{f^2(c)}\dd x\dd s
 &\le\int_t^{t'}\int_\Om\Psi''(c)|\nabla c|^2\dd x\dd s\\
 &\le C+\int_t^{t'}\int_\Om n\Psi'(c)\dd x\dd s.
\end{aligned}
\end{equation}
Since $0\le\ln(1+n)\le n$, the second relation gives
\begin{equation}\label{eq:logdiss2}
 \int_t^{t'}\int_\Om|\nabla\ln(1+n)|^2\dd x\dd s
 \le2m_0+\int_t^{t'}\int_\Om\frac{|\nabla c|^2}{f^2(c)}\dd x\dd s.
\end{equation}
Apply \eqref{eq:ent-ineq} with the test function
$2C_{\rm E}\Psi'(c(\cdot,s))$ and use
\eqref{eq:level-cons}. Then
\[
\begin{aligned}
 \int_\Om n\Psi'(c)\dd x
 &\le\frac12+\frac{|\Om|+m_0}{2C_{\rm E}}
       \ln\left(\fint_\Om e^{2C_{\rm E}\Psi'(c)}\dd x\right)
       +\frac12\int_\Om|\nabla\ln(1+n)|^2\dd x\\
 &\le C+\frac12\int_\Om|\nabla\ln(1+n)|^2\dd x,
 \quad t<s<t'.
\end{aligned}
\]
The additive constant depends only on the fixed data and is independent of $t,t'$. Substituting this estimate into \eqref{eq:logdiss1} and \eqref{eq:logdiss2} yields
\[
 \int_t^{t'}\int_\Om|\nabla\ln(1+n)|^2\dd x\dd s
 \le C
       +\frac12\int_t^{t'}\int_\Om|\nabla\ln(1+n)|^2\dd x\dd s.
\]
The integral is finite because $t>0$ and the solution is classical on $[t,t']$. Absorbing the integral on the right into the left-hand side gives
\begin{gather*}
 \int_t^{t'}\int_\Om|\nabla\ln(1+n)|^2\dd x\dd s
 \le C,\\
 \int_t^{t'}\int_\Om\frac{|\nabla c|^2}{f^2(c)}\dd x\dd s
 \le C.
\end{gather*}
Letting $t\searrow0$ gives the same bounds for intervals starting at zero.
\end{proof}

The dissipation bound of Lemma~\ref{lem:logdiss} also controls the buoyancy force. Using Lemmas~\ref{lem:functional} and~\ref{lem:entropy} to estimate $n\nabla\Phi$ in the energy identity for the fluid, we obtain uniform energy bounds for $u$. This completes the estimates that do not depend on any bound for $n$.

\begin{lemma}\label{lem:energy}
For $0\le t<t'<T_{\max}$ with $t'-t\le1$, we have
\begin{equation}\label{eq:energy}
 \|u(\cdot,t)\|_{L^2(\Om)}^2\le C,\quad
 \int_t^{t'}\|\nabla u(\cdot,s)\|_{L^2(\Om)}^2\dd s\le C.
\end{equation}
Here $C=C(\Om,\alpha,\Phi,f,n_0,c_0,u_0)\ge1$ is independent of $t$ and $t'$.
\end{lemma}

\begin{proof}
Choose a fixed $\lambda>0$, depending only on $\Om$, such that Poincar\'e's
inequality gives
\[
 2\lambda\|\varphi\|_{L^2(\Om)}^2\le\|\nabla\varphi\|_{L^2(\Om)}^2,
 \quad\varphi\in W_0^{1,2}(\Om;\R^2).
\]
Let $C_1$ be the constant in Lemma~\ref{lem:functional}, and fix
\[
 a=\frac1{2C_1m_0\left(1+\frac{|\Om|}{2\lambda}\right)\left(1+\|\nabla\Phi\|_{L^\infty(\Om)}\right)}.
\]
Apply \eqref{eq:TM} with $\theta=n(\cdot,t)$ and $g=|u(\cdot,t)|\in W_0^{1,2}(\Om)$. Since $|\nabla|u||\le|\nabla u|$ almost everywhere and
$\left(\int_\Om|u|\dd x\right)^2\le|\Om|\|u\|_{L^2(\Om)}^2\le\frac{|\Om|}{2\lambda}\|\nabla u\|_{L^2(\Om)}^2$, we obtain
\[
 \|\nabla\Phi\|_{L^\infty(\Om)}\int_\Om n|u|\dd x
 \le\frac12\|\nabla u(\cdot,t)\|_{L^2(\Om)}^2
 +\frac{\|\nabla\Phi\|_{L^\infty(\Om)}}a\left\{\int_\Om n\ln\frac{|\Om|n}{m_0}\dd x+C_1m_0\right\}.
\]
Since $n\ln\frac{|\Om|n}{m_0}\le n\ln(1+n)+n\left|\ln\frac{|\Om|}{m_0}\right|$, \eqref{eq:entropy-n} shows that the forcing satisfies
\[
 \left|\int_\Om n\nabla\Phi\cdot u\dd x\right|
 \le\frac12\|\nabla u(\cdot,t)\|_{L^2(\Om)}^2
       +C\left(1+\int_\Om|\nabla\ln(1+n)|^2\dd x\right).
\]
Here and below, $C$ depends only on the fixed data specified at the beginning of
this section. Testing the fluid equation by $u$ gives
\[
 \frac{\dd}{\dd t}\|u(\cdot,t)\|_{L^2(\Om)}^2
 +\|\nabla u(\cdot,t)\|_{L^2(\Om)}^2
 \le C\left(1+\int_\Om|\nabla\ln(1+n)|^2\dd x\right).
\]
It follows that
\[
 \frac{\dd}{\dd t}\|u(\cdot,t)\|_{L^2(\Om)}^2
 +\lambda\|u(\cdot,t)\|_{L^2(\Om)}^2
 +\frac12\|\nabla u(\cdot,t)\|_{L^2(\Om)}^2
 \le C\left(1+\int_\Om|\nabla\ln(1+n)|^2\dd x\right).
\]
Integrate with an integrating factor, split $(0,t)$ into intervals of length at
most one, and apply Lemma~\ref{lem:logdiss}. We obtain
\[
\begin{aligned}
 \|u(\cdot,t)\|_{L^2(\Om)}^2
 &\le\|u_0\|_{L^2(\Om)}^2
       +C\int_0^te^{-\lambda(t-s)}
       \left(1+\int_\Om|\nabla\ln(1+n(x,s))|^2\dd x\right)\dd s\\
 &\le\|u_0\|_{L^2(\Om)}^2+C\sum_{i=0}^\infty e^{-\lambda i}\le C,
 \quad 0\le t<T_{\max}.
\end{aligned}
\]
Integrating the preceding differential inequality over an interval with
$0\le t<t'<T_{\max}$ and $t'-t\le1$, and using Lemma~\ref{lem:logdiss} again,
gives
\[
 \int_t^{t'}\|\nabla u(\cdot,s)\|_{L^2(\Om)}^2\dd s\le C.
\]
This proves \eqref{eq:energy}.
\end{proof}

The estimates so far do not involve the size of $n$. We now assume, in addition, that $n$ stays below a level $j$ up to a time $t<T_{\max}$,
\begin{equation}\label{eq:Hj}
 \|n(\cdot,s)\|_{L^\infty(\Om)}\le j,\quad 0\le s\le t,\quad j\ge1.
\end{equation}

Under this assumption, we estimate $c$, $u$ and $\nabla c$ at time $t$ in terms of $j$ (Lemmas~\ref{lem:csup}, \ref{lem:fluid} and~\ref{lem:grad}). Only the bound up to time $t$ is used. The estimates therefore remain valid up to the first time at which $\|n(\cdot,t)\|_{L^\infty(\Om)}$ reaches $j$, which is how they are used in Section~\ref{sec:scale}.
We begin with the signal. In the duality representation of Lemma~\ref{lem:basic}, the backward solution is bounded by $k/(t-s)$, while $n\le j$. Splitting the time integral at $t-s=1/j$ gives a logarithmic bound.

\begin{lemma}\label{lem:csup}
If $2\tau_0\le t<T_{\max}$ and $\|n(\cdot,s)\|_{L^\infty(\Om)}\le j$ for $0\le s\le t$ with $j\ge1$, then
\begin{equation}\label{eq:csup}
 \|c(\cdot,t)\|_{L^\infty(\Om)}\le C(1+\ln j).
\end{equation}
Here $C=C(\Om,\alpha,\Phi,f,n_0,c_0,u_0)\ge1$ is independent of $j$ and $t$.
\end{lemma}

\begin{proof}
For nonnegative $\psi\in C_0^\infty(\Om)$ with $\int_\Om\psi\dd x=1$, take $z$ from Lemma~\ref{lem:basic}~(i) with $t_-=t-\tau_0$. Combining \eqref{eq:dual} at $s_1=t$ with \eqref{eq:dual-z}, \eqref{eq:mass}, and \eqref{eq:Hj}, we obtain
\[
\begin{aligned}
 \int_\Om c(\cdot,t)\psi\dd x
 &\le\frac{k}{\tau_0}\max\left\{\int_\Om c_0\dd x,m_0\right\}
      +\int_0^1\min\left\{j,\frac{k m_0}s\right\}\dd s\\
 &\le\frac{k}{\tau_0}\max\left\{\int_\Om c_0\dd x,m_0\right\}
      +1+k m_0\ln j.
\end{aligned}
\]
We split the time integral at $s=1/j$. Since $\psi$ is arbitrary, this proves \eqref{eq:csup}.
\end{proof}

Next we control the fluid. Under \eqref{eq:Hj}, the buoyancy force $n\nabla\Phi$ is bounded in $L^2(\Om)$ by $(m_0j)^{1/2}\|\nabla\Phi\|_{L^\infty(\Om)}$. We split $u$ into the Stokes response to this force and a remainder, which we estimate by means of the energy bounds of Lemma~\ref{lem:energy}. The resulting bounds for $u$ are used to treat the transport terms in the estimates below.

\begin{lemma}\label{lem:fluid}
If $3\tau_0\le t<T_{\max}$ and $\|n(\cdot,s)\|_{L^\infty(\Om)}\le j$ for $0\le s\le t$ with $j\ge1$, then
\begin{equation}\label{eq:fluid}
 \|u(\cdot,t)\|_{L^4(\Om)}\le Cj^\frac18,\qquad
 \|\nabla u(\cdot,t)\|_{L^2(\Om)}\le Cj^\frac14.
\end{equation}
Here $C=C(\Om,\alpha,\Phi,f,n_0,c_0,u_0)\ge1$ is independent of $j$ and $t$.
\end{lemma}

\begin{proof}
Set $a=t-2\tau_0$ and split $u=\widetilde u+\widehat u$ on $\overline\Om\times[a,t]$, where
\[
 \widetilde u(\cdot,s)=\int_a^se^{-(s-s')A}\PP[n(\cdot,s')\nabla\Phi]\dd s',
 \quad a\le s\le t,
\]
is the Stokes response to $n\nabla\Phi$. By mass conservation and \eqref{eq:Hj},
for $a\le s\le t$ we have
\[
 \|n(\cdot,s)\nabla\Phi\|_{L^1(\Om)}\le m_0\|\nabla\Phi\|_{L^\infty(\Om)},\quad
 \|n(\cdot,s)\nabla\Phi\|_{L^2(\Om)}\le(m_0j)^{1/2}\|\nabla\Phi\|_{L^\infty(\Om)}.
\]
For $a\le s\le t$, \eqref{eq:st2} and \eqref{eq:st3} give
\begin{gather*}
 \|\nabla\widetilde u(\cdot,s)\|_{L^2(\Om)}
 \le C\|\nabla\Phi\|_{L^\infty(\Om)}\int_0^2
       \min\left\{r^{-1/2}(m_0j)^{1/2},r^{-1}m_0\right\}\dd r,\\
\begin{aligned}
 \|\nabla\widetilde u(\cdot,s)\|_{L^4(\Om)}
 &\le C\|\nabla\Phi\|_{L^\infty(\Om)}\int_0^\infty
       \min\left\{r^{-3/4}(m_0j)^{1/2},r^{-5/4}m_0\right\}\dd r\\
 &=8C\|\nabla\Phi\|_{L^\infty(\Om)}m_0^{3/4}j^{1/4}.
\end{aligned}
\end{gather*}
Splitting the first integral at $\min\{2,m_0/j\}$ gives
\[
 \int_0^2\min\left\{r^{-1/2}(m_0j)^{1/2},r^{-1}m_0\right\}\dd r
 \le2m_0+m_0\ln\left(1+\frac{2j}{m_0}\right).
\]
For $a\le s\le t$, we obtain
\begin{equation}\label{eq:w-bounds}
 \|\nabla\widetilde u\|_{L^2(\Om)}\le C(1+\ln j),\quad
 \|\nabla\widetilde u\|_{L^4(\Om)}\le Cj^{1/4}.
\end{equation}
Here $C\ge1$ is independent of $j$, $a$ and $t$.
Since $a>0$, the regularity of $u$ and $n\nabla\Phi$ on $\overline\Om\times[a,t]$ gives
\[
 \widetilde u,\widehat u\in W^{1,2}((a,t);L^2_\sigma(\Om))\cap L^2((a,t);D(A)).
\]
Subtracting the equation for $\widetilde u$ from the projected fluid equation gives
\[
 \widehat u_s+A\widehat u=-\PP[(u\cdot\nabla)u],\quad\text{for almost every }s\in(a,t).
\]
Split the nonlinear term as
\[
 (u\cdot\nabla)u=(u\cdot\nabla)\widehat u+(u\cdot\nabla)\widetilde u.
\]
Testing the equation for $\widehat u$ with $A\widehat u$ and using
\eqref{eq:GN-stokes} and \eqref{eq:w-bounds}, we obtain
\begin{align*}
 \frac12\frac{\dd}{\dd s}\|\nabla\widehat u\|_{L^2(\Om)}^2
 +\|A\widehat u\|_{L^2(\Om)}^2
 &\le\|u\|_{L^4(\Om)}\left\{\|\nabla\widehat u\|_{L^4(\Om)}
 +\|\nabla\widetilde u\|_{L^4(\Om)}\right\}\|A\widehat u\|_{L^2(\Om)}\\
 &\le C\|u\|_{L^4(\Om)}\|\nabla\widehat u\|_{L^2(\Om)}^\frac12
 \|A\widehat u\|_{L^2(\Om)}^\frac32
 +Cj^\frac14\|u\|_{L^4(\Om)}\|A\widehat u\|_{L^2(\Om)}.
\end{align*}
We apply Young's inequality and increase $C$ if necessary. For almost every $s\in(a,t)$, this gives
\begin{equation}\label{eq:enstrophy}
 \frac{\dd}{\dd s}\|\nabla\widehat u\|_{L^2(\Om)}^2
 \le C\|u\|_{L^4(\Om)}^4\|\nabla\widehat u\|_{L^2(\Om)}^2
 +Cj^\frac12\|u\|_{L^4(\Om)}^2.
\end{equation}
Since $t-a=2\tau_0\le1$, \eqref{eq:lady}, Lemma~\ref{lem:energy} and the Cauchy--Schwarz inequality give
\begin{equation}\label{eq:u-L4-int}
 \int_a^t\|u(\cdot,s)\|_{L^4(\Om)}^4\dd s\le C,\quad
 \int_a^t\|u(\cdot,s)\|_{L^4(\Om)}^2\dd s\le C.
\end{equation}
Fix the coefficient $C$ in
\eqref{eq:enstrophy} before integrating. By \eqref{eq:u-L4-int}, Gr\"{o}nwall's
inequality on $(s_1,t)$ gives, for $s_1\in[a,a+\tau_0]$,
\[
 \|\nabla\widehat u(\cdot,t)\|_{L^2(\Om)}^2
 \le C\left(\|\nabla\widehat u(\cdot,s_1)\|_{L^2(\Om)}^2+j^{1/2}\right).
\]
We average over $s_1\in(a,a+\tau_0)$. Lemma~\ref{lem:energy} and \eqref{eq:w-bounds} give
\begin{align*}
 \int_a^{a+\tau_0}\|\nabla\widehat u\|_{L^2(\Om)}^2\dd s
 &\le2\int_a^{a+\tau_0}\|\nabla u\|_{L^2(\Om)}^2\dd s
       +2\int_a^{a+\tau_0}\|\nabla\widetilde u\|_{L^2(\Om)}^2\dd s\\
 &\le C\left(1+(1+\ln j)^2\right).
\end{align*}
Since $\tau_0$ is fixed and $1+\ln j\le4j^{1/4}$, the average gives $\|\nabla\widehat u(\cdot,t)\|_{L^2(\Om)}\le Cj^{1/4}$. Adding the gradient bound for $\widetilde u$ in \eqref{eq:w-bounds} yields $\|\nabla u(\cdot,t)\|_{L^2(\Om)}\le Cj^{1/4}$. Apply \eqref{eq:lady} directly to $u$ and use \eqref{eq:energy} to obtain
\[
 \|u(\cdot,t)\|_{L^4(\Om)}
 \le C\|u(\cdot,t)\|_{L^2(\Om)}^{1/2}\|\nabla u(\cdot,t)\|_{L^2(\Om)}^{1/2}
 \le Cj^{1/8}.
\]
Here $C$ depends only on the data.
\end{proof}

We now turn to $\nabla c$. In the variation-of-constants formula for $c$, the transport term $u\cdot\nabla c$ is treated as a perturbation and absorbed on a time interval of length proportional to $j^{-1/2}$. Here and in Lemma~\ref{lem:split}, we use the following elementary integral. The change of variables $s'=sy$ gives a universal constant $C>0$ such that
\begin{equation}\label{eq:Beta}
 \int_0^s(s-s')^{-3/4}(s')^{-1/2}\dd s'
 =s^{-1/4}\int_0^1(1-y)^{-3/4}y^{-1/2}\dd y
 \le Cs^{-1/4},\quad s>0.
\end{equation}

\begin{lemma}\label{lem:grad}
If $4\tau_0\le t<T_{\max}$ and $\|n(\cdot,s)\|_{L^\infty(\Om)}\le j$ for $0\le s\le t$ with $j\ge1$, then
\begin{equation}\label{eq:grad}
 \|\nabla c(\cdot,t)\|_{L^\infty(\Om)}\le Cj^\frac12.
\end{equation}
Here $C=C(\Om,\alpha,\Phi,f,n_0,c_0,u_0)\ge1$ is independent of $j$ and $t$.
\end{lemma}

\begin{proof}
Fix $C\ge1$, depending only on the fixed data, large enough for the
semigroup, fluid and kernel estimates used below. Choose
$\varepsilon\in(0,\tau_0]$ so that $C\varepsilon^{1/4}\le1/2$.
The coefficient $C$ is fixed until the absorption below and includes the
transport coefficient after applying \eqref{eq:Beta}.
Set
\[
 a=t-\varepsilon j^{-1/2}\ge3\tau_0.
\]
Using the variation-of-constants formula for $c$ together with \eqref{eq:sg1}, \eqref{eq:mass},
\eqref{eq:Hj} and \eqref{eq:fluid}, for $0<s\le\varepsilon j^{-1/2}$ we have
\begin{align*}
 \|\nabla c(\cdot,a+s)\|_{L^\infty(\Om)}
 &\le\|\nabla e^{-s}e^{s\Delta}c(\cdot,a)\|_{L^\infty(\Om)}\\
 &\quad+\int_0^s\left\|\nabla e^{-(s-r)}e^{(s-r)\Delta}
        \left[n-u\cdot\nabla c\right](\cdot,a+r)\right\|_{L^\infty(\Om)}\dd r\\
 &\le Cs^{-1/2}\|c(\cdot,a)\|_{L^\infty(\Om)}
 +C\int_0^\infty\min\{r^{-1/2}j,r^{-3/2}m_0\}\dd r\\
 &\quad+Cj^{1/8}\int_0^s(s-r)^{-3/4}
        \|\nabla c(\cdot,a+r)\|_{L^\infty(\Om)}\dd r.
\end{align*}
The source integral equals $4(m_0j)^{1/2}$.
The weighted supremum below is finite by classical regularity on
$\overline\Om\times[a,t]$. Using \eqref{eq:Beta} and
$j^{1/8}s^{1/4}\le\varepsilon^{1/4}$ on this interval, we obtain
\[
\begin{aligned}
 &(1-C\varepsilon^{1/4})
 \sup_{0<s\le\varepsilon j^{-1/2}}s^{1/2}\|\nabla c(\cdot,a+s)\|_{L^\infty(\Om)}\\
 &\qquad\le C\|c(\cdot,a)\|_{L^\infty(\Om)}+4C(m_0\varepsilon)^{1/2}j^{1/4}.
\end{aligned}
\]
The coefficient on the left is at least $1/2$. Absorbing the transport term
and evaluating at $s=\varepsilon j^{-1/2}$ therefore give
\begin{align*}
 \|\nabla c(\cdot,t)\|_{L^\infty(\Om)}
 &\le C\varepsilon^{-1/2}j^{1/4}\|c(\cdot,a)\|_{L^\infty(\Om)}+C(m_0j)^{1/2}\\
 &\le C\varepsilon^{-1/2}j^{1/4}(1+\ln j)+Cj^{1/2}
 \le Cj^{1/2}.
\end{align*}
Here we used Lemma~\ref{lem:csup} and $1+\ln j\le4j^{1/4}$.
Since $\varepsilon$ was fixed by the data, the coefficient in \eqref{eq:grad} is independent of $j$ and $t$.
\end{proof}

If \eqref{eq:Hj} holds for every $t<T_{\max}$, then Lemmas~\ref{lem:csup}--\ref{lem:grad} apply at all times $t\ge4\tau_0$, and the Stokes estimates of Lemma~\ref{lem:stokes} bound $A^\alpha u$ as well. Together with the continuation criterion of Lemma~\ref{lem:local}, this reduces Theorem~\ref{thm:main} to a uniform bound for $n$.

\begin{lemma}\label{lem:ext}
 Suppose $\|n(\cdot,t)\|_{L^\infty(\Om)}\le j$ for $0\le t<T_{\max}$, with $j\ge1$. Then
\[
 \sup_{0<t<T_{\max}}\left\{\|c(\cdot,t)\|_{W^{1,\infty}(\Om)}
 +\|A^\alpha u(\cdot,t)\|_{L^2(\Om)}\right\}\le C\sqrt j.
\]
Here $C$ depends only on $\Om,\alpha,\Phi,f,n_0,c_0,u_0$ and is independent of $j$, $t$ and $T_{\max}$. In particular, if $T_{\max}<\infty$, then
\begin{equation}\label{eq:ext}
 \limsup_{t\nearrow T_{\max}}\|n(\cdot,t)\|_{L^\infty(\Om)}=\infty.
\end{equation}
\end{lemma}

\begin{proof}
For $4\tau_0\le t<T_{\max}$, \eqref{eq:csup}, \eqref{eq:grad} and \eqref{eq:fluid} yield
\[
 \|c(\cdot,t)\|_{W^{1,\infty}(\Om)}
 \le C(1+\ln j+\sqrt j)\le C\sqrt j,\quad
 \|\nabla u(\cdot,t)\|_{L^2(\Om)}\le Cj^{1/4}.
\]
Here we used $1+\ln j\le2\sqrt j$ for $j\ge1$. Mass conservation gives $\int_\Om n^2\dd x\le j m_0$. For the convection term, use H\"older's inequality and the two-dimensional Sobolev bound in \eqref{eq:lady}. Thus
\begin{gather*}
 \|n(\cdot,t)\nabla\Phi\|_{L^2(\Om)}
 \le\|\nabla\Phi\|_{L^\infty(\Om)}\sqrt{m_0j},\\
 \|(u\cdot\nabla)u(\cdot,t)\|_{L^{\frac{2}{2-\alpha}}(\Om)}
 \le\|u(\cdot,t)\|_{L^{\frac{2}{1-\alpha}}(\Om)}\|\nabla u(\cdot,t)\|_{L^2(\Om)}
 \le C\|\nabla u(\cdot,t)\|_{L^2(\Om)}^2\le C\sqrt j.
\end{gather*}

 For $5\tau_0\le t<T_{\max}$, the entire interval $[t-\tau_0,t]$ lies in $[4\tau_0,T_{\max})$. Apply the Stokes formula there. The initial term is bounded by \eqref{eq:energy}, and \eqref{eq:st4} applies to the two forcing terms above. Hence
\[
\begin{aligned}
 \|A^\alpha u(\cdot,t)\|_{L^2(\Om)}
 &\le C\tau_0^{-\alpha}\|u(\cdot,t-\tau_0)\|_{L^2(\Om)}
  +C\sqrt j\int_0^{\tau_0}\left(s^{-\alpha}+s^{-(1+\alpha)/2}\right)\dd s\\
 &\le C\tau_0^{-\alpha}
  +C\sqrt j\,\frac{\tau_0^{1-\alpha}+2\tau_0^{(1-\alpha)/2}}{1-\alpha}
 \le C\sqrt j .
\end{aligned}
\]
Both kernels are integrable since $\alpha<1$, and $\tau_0$ is fixed by the data. For $0<t\le5\tau_0$, Lemma~\ref{lem:local} bounds both $\|c(\cdot,t)\|_{W^{1,\infty}(\Om)}$ and $\|A^\alpha u(\cdot,t)\|_{L^2(\Om)}$ on the fixed initial interval. This bound is independent of $j$. Since $j\ge1$, the stated estimate holds for all $0<t<T_{\max}$.

If $T_{\max}<\infty$ and the limsup in \eqref{eq:ext} were finite, continuity would bound $\|n(\cdot,t)\|_{L^\infty(\Om)}$ on $[0,T_{\max})$. The estimate just proved would then bound the other two norms in \eqref{eq:ext0}, since $W^{1,\infty}(\Om)\hookrightarrow W^{1,q}(\Om)$ for finite $q>2$. This contradicts \eqref{eq:ext0}.
\end{proof}

Lemma~\ref{lem:ext} reduces the proof of Theorem~\ref{thm:main} to a uniform bound for $n$. In Section~\ref{sec:scale}, we obtain this bound by examining the solution on time intervals of length of order $j^{-1}$ before $n$ first reaches the level $j$. On such intervals, the bound $\|\nabla c\|_{L^\infty(\Om)}\le Cj^{1/2}$ of Lemma~\ref{lem:grad} is too crude. Integrated over a time interval of length $T/j$, it bounds $|\nabla c|^2/f^2(c)$ only by a multiple of $T$. The argument of Section~\ref{sec:scale}, however, needs bounds that are independent of both $T$ and $j$. We therefore split $c$ into the signal inherited from the beginning of the interval and the signal produced by $n$ during the interval.

We first fix the threshold $j_T$ that appears in Lemmas~\ref{lem:old}, \ref{lem:split}, \ref{lem:budget}, \ref{lem:conc} and~\ref{lem:tT} and in Proposition~\ref{lem:dual}. Let $C_{\rm sp}\ge1$ be one fixed constant, which depends only on the data $\Om,\alpha,\Phi,f,n_0,c_0,u_0$. More precisely, we choose $C_{\rm sp}$ at least as large as the product of the constants in \eqref{eq:sg1} for $p=4$, \eqref{eq:fluid} and \eqref{eq:Beta}. We also choose it so large that the first inequality in the estimate of the other two contributions in the proof of Lemma~\ref{lem:old} holds with coefficient $C_{\rm sp}$ for all $T\ge1$, all $j$ satisfying the first line of \eqref{eq:jT} and all $0<s\le2T/j$. This is possible by Lemmas~\ref{lem:semigroup}, \ref{lem:csup} and \ref{lem:fluid}, and the choice involves neither $T$ nor $j$.

For $T\ge1$, choose the least positive integer $j_T$ for which every $j\ge j_T$ satisfies
\begin{equation}\label{eq:jT}
\begin{gathered}
 j^{-1/2}\le\tau_0,\quad \frac{2T}j+j^{-1/2}\le1,\\
 C_{\rm sp}\left\{(2T)^{1/2}j^{-1/4}+(2T)^{1/4}j^{-1/8}\right\}(1+\ln j)\le1,\\
 C_{\rm sp}(2T)^{1/4}j^{-1/8}\le\frac12.
\end{gathered}
\end{equation}
The integer $j_T$ exists because $j^{-1/8}(1+\ln j)\to0$.

The next lemma concerns the free evolution of the inherited signal $c(\cdot,t_-)$. The bound $\|c(\cdot,t_-)\|_{L^\infty(\Om)}\le C(1+\ln j)$ of Lemma~\ref{lem:csup} would only give the gradient bound $C(1+\ln j)s^{-1/2}$ after a time lag $s$. For time lags of order $j^{-1}$, the logarithmic factor can be removed, and the constant then depends only on $\Om$ and $m_0$.

\begin{lemma}\label{lem:old}
Let $T\ge1$, $j\ge j_T$ and $5\tau_0\le t_-<T_{\max}$.
If $\|n(\cdot,t)\|_{L^\infty(\Om)}\le j$ for $0\le t\le t_-$, then
\begin{equation}\label{eq:old1}
 s^{1/2}\|\nabla e^{-s}e^{s\Delta}c(\cdot,t_-)\|_{L^\infty(\Om)}\le C,
 \quad 0<s\le\frac{2T}j.
\end{equation}
Here $C=C(\Om,m_0)\ge1$ is independent of $T$, $j$ and $t_-$.
The integer $j_T\ge1$ is chosen in \eqref{eq:jT} and depends only on $T$ and the data $\Om,\alpha,\Phi,f,n_0,c_0,u_0$.
\end{lemma}

\begin{proof}
Let $C_{\rm sp}$ be the constant in \eqref{eq:jT}.
Fix $0<s\le2T/j$.
For $0\le r\le j^{-1/2}$, we have
\[
 t_--r\ge4\tau_0,\quad s+r\le1.
\]
Using $u\cdot\nabla c=\nabla\cdot(uc)$, apply the variation-of-constants formula for $c$
between $t_--j^{-1/2}$ and $t_-$ and use the semigroup property to obtain
\begin{equation*}
\begin{aligned}
 e^{-s}e^{s\Delta}c(\cdot,t_-)
 &=e^{-(s+j^{-1/2})}e^{(s+j^{-1/2})\Delta}c(\cdot,t_--j^{-1/2})
       +\int_0^{j^{-1/2}}e^{-(s+r)}e^{(s+r)\Delta}n(\cdot,t_--r)\dd r\\
 &\qquad-\int_0^{j^{-1/2}}e^{-(s+r)}e^{(s+r)\Delta}
       \nabla\cdot(uc)(\cdot,t_--r)\dd r.
\end{aligned}
\end{equation*}
The source contribution satisfies
\[
 s^{1/2}\left\|\int_0^{j^{-1/2}}
       \nabla e^{-(s+r)}e^{(s+r)\Delta}n(\cdot,t_--r)\dd r
       \right\|_{L^\infty(\Om)}
 \le Cm_0s^{1/2}\int_0^{j^{-1/2}}(s+r)^{-3/2}\dd r
 \le Cm_0,
\]
where this $C$ depends only on $\Om$.
For the other two contributions, \eqref{eq:sg1}, \eqref{eq:sg2},
\eqref{eq:csup} and \eqref{eq:fluid} give
\[
\begin{aligned}
 &s^{1/2}\|\nabla e^{-(s+j^{-1/2})}e^{(s+j^{-1/2})\Delta}
       c(\cdot,t_--j^{-1/2})\|_{L^\infty(\Om)}\\
 &\quad+s^{1/2}\int_0^{j^{-1/2}}
       \|\nabla e^{-(s+r)}e^{(s+r)\Delta}
       \nabla\cdot(uc)(\cdot,t_--r)\|_{L^\infty(\Om)}\dd r\\
 &\qquad\le C_{\rm sp}\left\{s^{1/2}j^{1/4}
                 +s^{1/4}j^{1/8}\right\}(1+\ln j)\\
 &\qquad\le C_{\rm sp}\left\{(2T)^{1/2}j^{-1/4}
                 +(2T)^{1/4}j^{-1/8}\right\}(1+\ln j)\le1.
\end{aligned}
\]
The last inequality follows from the choice of $j_T$ in \eqref{eq:jT}. Adding the source bound gives \eqref{eq:old1} with a constant depending only on $\Om$ and $m_0$.
\end{proof}

We now carry out the splitting. On an interval $[t_-,t_+]$ of length at most $2T/j$, let $Z$ be the signal produced by $n$ after $t_-$, and let $H=c-Z$, which evolves from $c(\cdot,t_-)$ by transport, diffusion and decay. By Lemma~\ref{lem:old}, $\nabla H$ satisfies the gradient bound of the heat semigroup with a constant independent of $T$ and $j$. The definition \eqref{eq:omega} of $\Psi$ bounds $1/f^2(c)$ by $\Psi''(Z)$, which depends on $Z$ alone.

\begin{lemma}\label{lem:split}
Let $T\ge1$, $j\ge j_T$ and $5\tau_0\le t_-<t_+<T_{\max}$.
Assume that $t_+-t_-\le2T/j$ and $\|n(\cdot,s)\|_{L^\infty(\Om)}\le j$ for $0\le s\le t_+$.
There are functions $H,Z\in C^{2,1}(\overline\Om\times[t_-,t_+])$ such that
\[
 c=H+Z,\quad H>0,\quad Z\ge0,
 \quad\text{on }\overline\Om\times[t_-,t_+].
\]
The function $Z$ solves
\begin{equation}\label{eq:Z-eq}
\begin{cases}
 Z_t+u\cdot\nabla Z=\Delta Z-Z+n, &\text{in }\Om\times(t_-,t_+],\\
 \partial_\nu Z=0, &\text{on }\partial\Om\times(t_-,t_+],\\
 Z(\cdot,t_-)=0.
\end{cases}
\end{equation}
The signal component $H$ and the sensitivity satisfy
\begin{gather}
 \|\nabla H(\cdot,t)\|_{L^\infty(\Om)}\le C(t-t_-)^{-1/2},
 \quad t_-<t\le t_+,
 \label{eq:H-grad}\\
 \frac1{f^2(c)}\le\Psi''(Z),
 \quad\text{in }\overline\Om\times[t_-,t_+],
 \label{eq:f-Z}\\
 \left\|\frac{\nabla H(\cdot,t)}{f(c(\cdot,t))}\right\|_{L^\infty(\Om)}
 \le C\left(\sup_{\xi\ge\delta}\frac1{f(\xi)}\right)(t-t_-)^{-1/2},
 \quad t_-<t\le t_+.
 \label{eq:V1}
\end{gather}
Here $C=C(\Om,m_0)\ge1$ is independent of $T$, $j$, $u$ and the time endpoints. The integer $j_T$ in \eqref{eq:jT} depends only on $T$ and the data $\Om,\alpha,\Phi,f,n_0,c_0,u_0$.
\end{lemma}

\begin{proof}
Since $n$ and $u$ are Lipschitz continuous on
$\overline\Om\times[t_-,t_+]$, classical Schauder theory
\cite[Theorem~IV.5.3]{LSU} provides a solution $Z$ of \eqref{eq:Z-eq}.
As $t_->0$, the function $H=c-Z$ belongs to
$C^{2,1}(\overline\Om\times[t_-,t_+])$ and satisfies
\begin{equation*}
\begin{cases}
 H_t+u\cdot\nabla H=\Delta H-H, &\text{in }\Om\times(t_-,t_+],\\
 \partial_\nu H=0, &\text{on }\partial\Om\times(t_-,t_+],\\
 H(\cdot,t_-)=c(\cdot,t_-).
\end{cases}
\end{equation*}
Comparison gives $Z\ge0$ and $H>0$.
For $t\in[t_-,t_+]$, the variation-of-constants formula gives
\[
 H(\cdot,t)=e^{-(t-t_-)}e^{(t-t_-)\Delta}c(\cdot,t_-)
 -\int_{t_-}^te^{-(t-s)}e^{(t-s)\Delta}[u\cdot\nabla H](\cdot,s)\dd s.
\]
The weighted supremum below is finite by classical regularity.
The time integral in \eqref{eq:Beta} gives
\[
 (t-t_-)^{1/2}\int_{t_-}^t
 (t-s)^{-3/4}(s-t_-)^{-1/2}\dd s\le C(t-t_-)^{1/4}.
\]
Since $t-t_-\le 2T/j$, we have $j^{1/8}(t-t_-)^{1/4}\le(2T)^{1/4}j^{-1/8}$.
Using \eqref{eq:sg1} with $p=4$, the bound for $\|u(\cdot,s)\|_{L^4(\Om)}$ in \eqref{eq:fluid} and the choice of $C_{\rm sp}$ in \eqref{eq:jT}, we obtain
\[
\begin{aligned}
 &\left(1-C_{\rm sp}(2T)^{1/4}j^{-1/8}\right)
 \sup_{t_-<t\le t_+}(t-t_-)^{1/2}
       \|\nabla H(\cdot,t)\|_{L^\infty(\Om)}\\
 &\qquad\le\sup_{0<s\le2T/j}
       s^{1/2}\|\nabla e^{-s}e^{s\Delta}
       c(\cdot,t_-)\|_{L^\infty(\Om)}.
\end{aligned}
\]
Since $j\ge j_T$, the last condition in \eqref{eq:jT} gives $C_{\rm sp}(2T)^{1/4}j^{-1/8}\le1/2$.
Thus the transport term can be absorbed, leaving at least half the weighted supremum on the left.
Lemma~\ref{lem:old} bounds the right-hand side of this inequality by a constant depending only on $\Om$ and $m_0$, which proves \eqref{eq:H-grad}. The fluid data enter through $j_T$.

Finally, $c\ge Z$ and $c\ge\delta$. The definition of $\Psi$ in \eqref{eq:omega} gives
\[
 \frac1{f^2(c)}\le\sup_{\xi\ge\max\{Z,\delta\}}\frac1{f^2(\xi)}
 =\Psi''(Z).
\]
This proves \eqref{eq:f-Z} without a monotonicity assumption on $f$.
Combining \eqref{eq:H-grad} with
$1/f(c)\le\sup_{\xi\ge\delta}1/f(\xi)$ gives \eqref{eq:V1}.
\end{proof}

\section{Global boundedness}\label{sec:scale}

By Lemma~\ref{lem:ext}, it remains to show that $\|n(\cdot,t)\|_{L^\infty(\Om)}$ stays below a level determined by the data. We argue by contradiction at the first time at which the density reaches a large level.
If $\|n(\cdot,t)\|_{L^\infty(\Om)}$ first reaches a positive integer $j$ at time $t_j$, choose $x_j\in\overline\Om$ such that $n(x_j,t_j)=j$. We define
\[
 B_j:=B_{1/\sqrt j}(x_j),\quad rB_j:=B_{r/\sqrt j}(x_j),\quad r>0.
\]
The center stays fixed as $r$ varies. We integrate $n(\cdot,t_j)$ over $\Om\cap rB_j$ to obtain the mass in this ball. Conditions on $j$ are imposed in \eqref{eq:j-hitting}, Lemma~\ref{lem:bump} and Proposition~\ref{lem:dual}.

\begin{remark}\label{rem:scaling}
The radius $j^{-1/2}$ of $B_j$ and the time widths of order $j^{-1}$ used below are those of the natural scaling of \eqref{sys} at the density level $j$. Indeed, for $y\in\sqrt j\,(\Om-x_j)$ and $\sigma\le0$, the functions
\begin{gather*}
 \tilde n(y,\sigma)=\frac1j\,n\Bigl(x_j+\frac{y}{\sqrt j},\,t_j+\frac{\sigma}{j}\Bigr),\qquad
 \tilde c(y,\sigma)=c\Bigl(x_j+\frac{y}{\sqrt j},\,t_j+\frac{\sigma}{j}\Bigr),\\
 \tilde u(y,\sigma)=\frac1{\sqrt j}\,u\Bigl(x_j+\frac{y}{\sqrt j},\,t_j+\frac{\sigma}{j}\Bigr)
\end{gather*}
satisfy the first two equations in \eqref{sys} in the variables $(y,\sigma)$, except that the decay term $-c$ becomes $-j^{-1}\tilde c$. Moreover, $\tilde n\le1$, $\tilde n(0,0)=1$, and the total mass of $\tilde n$ equals $m_0$. This invariance of the mass is what makes the planar problem critical. If $t_j+\sigma/j\ge4\tau_0$, then Lemmas~\ref{lem:fluid} and~\ref{lem:grad} give
\[
 \|\tilde u(\cdot,\sigma)\|_{L^4}\le Cj^{-1/8},\qquad
 \|\nabla_y\tilde c(\cdot,\sigma)\|_{L^\infty}\le C,
\]
with norms taken over $\sqrt j\,(\Om-x_j)$. Hence, on rescaled time intervals of bounded length, the fluid and the decay term become negligible as $j\to\infty$. The chemotactic drift $\nabla_y\tilde c/f(\tilde c)$ remains bounded, but it need not be small. Its effect is controlled through the decay of $1/f$, in the form of the dissipation bounds of Lemma~\ref{lem:budget}. Rescaled time intervals of length $T$ correspond to the widths $T/j$ used below, and rescaled balls of radius $r$ correspond to the balls $rB_j$.
\end{remark}

The section proceeds as follows. We first work on time windows of width $2\tau$, where $0<\tau\le T/j$ for a parameter $T\ge1$. In the variables of Remark~\ref{rem:scaling}, such a window has length at most $2T$. Lemma~\ref{lem:pot} shows that the signal $Z$ produced by $n$ during a window is small, with bounds proportional to the width of the window. Lemma~\ref{lem:ent-scale} is an entropy inequality for $\ln(1+\tau\,n)$ whose constants do not depend on $\tau$. Lemma~\ref{lem:budget} combines these two lemmas with the splitting of Lemma~\ref{lem:split} and bounds the logarithmic dissipation and the chemotactic drift cost. Lemma~\ref{lem:conc} deduces that, on average over a window, little mass lies where $n$ exceeds $\Lambda/\tau$. The width $\tau$ varies, while $\tau_0$ in \eqref{eq:tau0} stays fixed. The bounds in Lemmas~\ref{lem:pot}--\ref{lem:conc} are uniform in $\tau$, $j$ and the time endpoints.
We then turn to the first hitting time. Lemma~\ref{lem:bump} shows that $B_j$ carries a mass bounded below independently of $j$. Proposition~\ref{lem:dual}, which is proved by means of Lemmas~\ref{lem:tT}--\ref{lem:logweight}, shows that this mass grows by a fixed factor from each ball of a suitable concentric sequence to the next. A fixed number of such steps contradicts the conservation of mass.

We begin with the signal produced during a window. The next lemma is the counterpart of Lemma~\ref{lem:level} for $Z$. Since $Z$ vanishes at the beginning of the window, all its bounds carry the factor $t_+-t_-$.

\begin{lemma}\label{lem:pot}
Let
$0<t_-<t_+<T_{\max}$ satisfy $t_+-t_-\le1$, and let $Z\in C^{2,1}(\overline\Om\times[t_-,t_+])$ denote the
solution of \eqref{eq:Z-eq}. Then $Z\ge0$, and for all $t\in[t_-,t_+]$ we have
\begin{gather}
 \int_\Om Z(x,t)\dd x\le m_0(t-t_-)\le m_0(t_+-t_-),\label{eq:pot-mass}\\
 \left|\left\{x\in\Om\;\middle|\;Z(x,t)>L\right\}\right|\le C(t_+-t_-)e^{-\kappa L},
 \quad L\ge1.\label{eq:pot-level}
\end{gather}
For each $\beta>0$, we also have
\begin{equation}\label{eq:pot-int}
\begin{gathered}
 \int_\Om\Psi(Z(x,t))\dd x\le C(t_+-t_-),\\
 \int_\Om\left[e^{\beta\Psi'(Z(x,t))}-1-\beta\Psi'(Z(x,t))\right]\dd x
 \le C_\beta(t_+-t_-).
\end{gathered}
\end{equation}
For $t_-\le t<t'\le t_+$, the dissipation satisfies
\begin{equation}\label{eq:pot-energy}
 \int_t^{t'}\int_\Om\Psi''(Z)|\nabla Z|^2\dd x\dd s
 \le C(t_+-t_-)+\int_t^{t'}\int_\Om n\Psi'(Z)\dd x\dd s.
\end{equation}
Here $\kappa=\kappa(\Om,m_0)>0$ is the exponent in Lemma~\ref{lem:level}. The constant $C=C(\Om,f,n_0,c_0)$ is at least one, and $C_\beta$ also depends on $\beta$. All three constants are independent of the fluid data, $u$, $L$ and the time endpoints.
\end{lemma}

\begin{proof}
Linear parabolic theory, as in the proof of Lemma~\ref{lem:split}, gives a
solution $Z$, and the comparison principle gives $Z\ge0$. Since $\nabla\cdot u=0$
and $u=0$ on $\partial\Om$, integration of \eqref{eq:Z-eq} gives
\[
 \frac{\dd}{\dd t}\int_\Om Z\dd x
 =-\int_\Om Z\dd x+m_0\le m_0,
 \quad t_-<t\le t_+.
\]
The zero initial value of $Z$ therefore yields \eqref{eq:pot-mass}.

To prove \eqref{eq:pot-level}, fix $t\in(t_-,t_+]$ and $L\ge1$, and set
\[
 s_L=(t_+-t_-)e^{-\kappa(L-1)}\in(0,t_+-t_-].
\]
If $t-t_-\le s_L$, then \eqref{eq:pot-mass} and Chebyshev's inequality give
\[
 |\{Z(\cdot,t)>L\}|\le|\{Z(\cdot,t)>1\}|\le m_0s_L.
\]
If $t-t_->s_L$, let $Z_1\in C^{2,1}(\overline\Om\times[t-s_L,t])$ solve
\[
 \begin{cases}
 \partial_sZ_1+u\cdot\nabla Z_1=\Delta Z_1-Z_1+n,
     &\text{in }\Om\times(t-s_L,t],\\
 \partial_\nu Z_1=0,&\text{on }\partial\Om\times(t-s_L,t],\\
 Z_1(\cdot,t-s_L)=0.
 \end{cases}
\]
Comparison gives $Z_1\ge0$, and spatial integration gives $\int_\Om Z_1(x,t)\dd x\le m_0s_L$.
On $[t-s_L,t]$, the difference $Z-Z_1$ solves the homogeneous signal equation
with zero normal derivative and initial value $Z(\cdot,t-s_L)$.
For nonnegative $\psi\in C_0^\infty(\Om)$ with $\int_\Om\psi\dd x=1$, take $z$
from Lemma~\ref{lem:basic}~(i) on $[t_-,t]$. Equations~\eqref{eq:dual-eq} and
\eqref{eq:Z-eq} give
\begin{gather*}
 \frac{\dd}{\dd s}\int_\Om Zz\dd x
 =-\int_\Om Zz\dd x+\int_\Om nz\dd x,
 \quad t_-<s<t,\\
 \frac{\dd}{\dd s}\int_\Om(Z-Z_1)z\dd x
 =-\int_\Om(Z-Z_1)z\dd x,
 \quad t-s_L<s<t.
\end{gather*}
Since $Z(\cdot,t_-)=0$ and $t-t_-\le t_+-t_-\le1$, \eqref{eq:dual-z} and
\eqref{eq:mass} give
\begin{align*}
 \int_\Om(Z-Z_1)(\cdot,t)\psi\dd x
 &=e^{-s_L}\int_\Om Z(\cdot,t-s_L)z(\cdot,t-s_L)\dd x \\
 &=\int_{t_-}^{t-s_L}e^{-(t-s)}\int_\Om nz\dd x\dd s\\
 &\le\int_{t_-}^{t-s_L}\frac{k m_0}{t-s}\dd s
 \le\frac1\kappa\ln\frac{t_+-t_-}{s_L}=L-1.
\end{align*}
Since $\psi$ was arbitrary, $(Z-Z_1)(\cdot,t)\le L-1$ in $\Om$. Hence
$\{Z(\cdot,t)>L\}\subset\{Z_1(\cdot,t)>1\}$. Both cases give
\[
 |\{Z(\cdot,t)>L\}|\le m_0s_L
 =m_0e^\kappa(t_+-t_-)e^{-\kappa L}.
\]
The factor $t_+-t_-$ comes from the zero initial value of $Z$ in \eqref{eq:pot-mass}.

For $t\in[t_-,t_+]$, the layer-cake representation, \eqref{eq:pot-mass}
and \eqref{eq:pot-level} give
\begin{align*}
 \int_\Om\Psi(Z(x,t))\dd x
 &=\int_0^\infty\Psi'(L)\left|\{Z(\cdot,t)>L\}\right|\dd L\\
 &\le C(t_+-t_-)\left(1+\int_1^\infty\Psi'(L)e^{-\kappa L}\dd L\right)
 \le C(t_+-t_-),
 \end{align*}
 and
 \begin{align*}
 &\int_\Om\left(e^{\beta\Psi'(Z(x,t))}-1-\beta\Psi'(Z(x,t))\right)\dd x\\
 &\qquad=\beta\int_0^\infty\Psi''(L)\left(e^{\beta\Psi'(L)}-1\right)
       \left|\{Z(\cdot,t)>L\}\right|\dd L\\
 &\qquad\le C_\beta(t_+-t_-)\left(1+\int_1^\infty
       e^{\beta\Psi'(L)-\kappa L}\dd L\right)
 \le C_\beta(t_+-t_-).
\end{align*}
For $0\le L\le1$, the derivatives $\Psi'(L)$ and
$\beta\Psi''(L)(e^{\beta\Psi'(L)}-1)$ are bounded by $C$ and $C_\beta$,
respectively, so their contributions are bounded using \eqref{eq:pot-mass}.
For $L\ge1$, we use \eqref{eq:pot-level}, $\Psi''(L)\le\Psi''(0)$ and,
by \eqref{eq:omega-prop},
\[
 \Psi'(L)\le\Psi''(0)L,\quad
 \beta\Psi'(L)\le\frac{\kappa L}{2}+C_\beta,\quad L\ge0.
\]
These bounds make both integrals on the right finite, with constants depending
only on the data stated in the lemma. This proves \eqref{eq:pot-int}.

Finally, for $t_-<s\le t_+$, \eqref{eq:Z-eq} and \eqref{eq:omega-prop} give
\[
 \frac{\dd}{\dd s}\int_\Om\Psi(Z)\dd x
 =-\int_\Om\Psi''(Z)|\nabla Z|^2\dd x
 -\int_\Om\Psi'(Z)Z\dd x+\int_\Om n\Psi'(Z)\dd x.
\]
Here we again used $\nabla\cdot u=0$ in $\Om$ and $u=0$ on $\partial\Om$.
Integrating this over $(t,t')$, dropping two nonnegative quantities and using
\eqref{eq:pot-int} at the time $t$, we obtain \eqref{eq:pot-energy}.
\end{proof}

To exploit these bounds, we shall test the density equation with $\tau/(1+\tau\,n)$, which produces the dissipation of $\ln(1+\tau\,n)$. We therefore need a counterpart of \eqref{eq:entropy-n} for $\ln(1+\tau\,n)$ whose constants do not depend on $\tau$. Since $\int_\Om\ln^2(1+\tau\,n)\dd x\le m_0\tau$ is small, such an inequality follows from Lemma~\ref{lem:AT}.

\begin{lemma}\label{lem:ent-scale}
For $0<\tau\le1$ and $0<t<T_{\max}$, we have
\begin{equation}\label{eq:ent-scale}
 \int_\Om n(x,t)\ln\left(1+\tau\,n(x,t)\right)\dd x
 \le\frac{2m_0}{\beta_\star}\int_\Om
       |\nabla\ln(1+\tau\,n(x,t))|^2\dd x+C.
\end{equation}
Here $C=C(\Om,m_0)>0$ is independent of $\tau$ and $t$, and $\beta_\star=\beta_\star(\Om)>0$ is the exponent in Lemma~\ref{lem:AT}.
\end{lemma}

\begin{proof}
We fix $\tau\in(0,1]$ and $t\in(0,T_{\max})$, and write
$v=\ln(1+\tau\,n(\cdot,t))$. Since $\ln^2(1+\xi)\le\xi$ for all $\xi\ge0$,
\eqref{eq:mass} gives
\begin{equation}\label{eq:v-L2}
 \int_\Om\ln^2\left(1+\tau\,n(x,t)\right)\dd x
 \le\tau\int_\Om n(x,t)\dd x=m_0\tau\le m_0.
\end{equation}
Define
\[
 a=\max\left\{1,\int_\Om|\nabla v|^2\dd x+\int_\Om v^2\dd x\right\}.
\]
By mass conservation, $n(\cdot,t)/m_0$ integrates to one. Since
\[
 n(1+\tau\,n)=\tau^{-1}(e^v-1)e^v
 \le\tau^{-1}(e^{2v}-1),
\]
Jensen's inequality gives
\begin{equation}\label{eq:ent-scale1}
 \frac1{m_0}\int_\Om nv\dd x
 \le\ln\left\{\frac1{m_0}\int_\Om ne^v\dd x\right\}
 \le\ln\left\{\frac1{m_0\tau}\int_\Om\left(e^{2v}-1\right)\dd x\right\}.
\end{equation}
The function $a^{-1/2}v$ is admissible in \eqref{eq:AT}. On
$\{v\ge2a/\beta_\star\}$, we have $2v\le\beta_\star v^2/a$.
Thus \eqref{eq:AT} and \eqref{eq:v-L2} yield
\[
 \int_{\{v\ge2a/\beta_\star\}}\left(e^{2v}-1\right)\dd x
 \le\int_\Om\left(e^{\beta_\star v^2/a}-1\right)\dd x
 \le\frac Ca\int_\Om v^2\dd x\le Cm_0\tau.
\]
On $\{v<2a/\beta_\star\}$, it follows that
\[
 e^{2v}-1=(e^v-1)(e^v+1)\le\tau\,n(e^{2a/\beta_\star}+1),\quad
 \int_{\{v<2a/\beta_\star\}}(e^{2v}-1)\dd x
 \le(e^{2a/\beta_\star}+1)m_0\tau.
\]
Substitution into \eqref{eq:ent-scale1} gives
\[
 \frac1{m_0}\int_\Om nv\dd x
 \le\ln(C+1+e^{2a/\beta_\star})\le\frac{2a}{\beta_\star}+C.
\]
Here the constants depend only on $\Om$. Since
$a\le1+\int_\Om|\nabla v|^2\dd x+m_0$ by \eqref{eq:v-L2}, we obtain
\eqref{eq:ent-scale} with additive term $C m_0(1+m_0)$, where $C$ depends only on $\Om$.
\end{proof}

We now combine Lemmas~\ref{lem:split}, \ref{lem:pot} and~\ref{lem:ent-scale}. On the second half of a window of width $2\tau$, the splitting $c=H+Z$ bounds $|\nabla c|^2/f^2(c)$ pointwise by $C/\tau$ plus a multiple of $\Psi''(Z)|\nabla Z|^2$. The latter is controlled by testing the equation for $Z$ with $\Psi'(Z)$. The resulting production term $\int_\Om n\Psi'(Z)\dd x$ is absorbed by means of Lemmas~\ref{lem:pot} and~\ref{lem:ent-scale}. In this way, we bound the logarithmic dissipation and the chemotactic drift cost by a constant times $\tau$. The constant does not depend on $j\tau$. In the variables of Remark~\ref{rem:scaling}, both quantities are therefore bounded per unit time, uniformly in $j$ and $T$.

\begin{lemma}\label{lem:budget}
Let $T\ge1$, $j\ge j_T$,
$0<\tau\le T/j$ and $5\tau_0+2\tau\le t_+<T_{\max}$ satisfy
\[
 \|n(\cdot,s)\|_{L^\infty(\Om)}\le j,\quad 0\le s\le t_+.
\]
Let $Z$ be the signal produced after $t_+-2\tau$, defined by
\[
\begin{cases}
 Z_t+u\cdot\nabla Z=\Delta Z-Z+n,
     &\text{in }\Om\times(t_+-2\tau,t_+],\\
 \partial_\nu Z=0,
     &\text{on }\partial\Om\times(t_+-2\tau,t_+],\\
 Z(\cdot,t_+-2\tau)=0.
\end{cases}
\]
Then
\begin{equation}\label{eq:budget-V}
 \frac{|\nabla c|^2}{f^2(c)}
 \le\frac C\tau
 +2\left(\sup_{\xi\ge\max\{Z,\delta\}}\frac1{f(\xi)^2}\right)|\nabla Z|^2,
 \quad\text{in }\overline\Om\times[t_+-\tau,t_+],
\end{equation}
and we have
\begin{equation}\label{eq:budget}
\begin{gathered}
 \frac1\tau\int_{t_+-\tau}^{t_+}\int_\Om
 |\nabla\ln(1+\tau\,n(x,t))|^2\dd x\dd t\le C,\\
 \frac1\tau\int_{t_+-\tau}^{t_+}\int_\Om
 \Psi''(Z)|\nabla Z|^2\dd x\dd t\le C.
\end{gathered}
\end{equation}
Here $C=C(\Om,f,n_0,c_0)\ge1$ is independent of the fluid data, $u$, $T$, $j$, $\tau$ and $t_+$.
The integer $j_T$ in \eqref{eq:jT} depends only on $T$ and the data $\Om,\alpha,\Phi,f,n_0,c_0,u_0$.
\end{lemma}

\begin{proof}
Write $t_-=t_+-2\tau$. The hypotheses and \eqref{eq:jT} give $t_-\ge5\tau_0$ and
$2\tau\le2T/j\le1$.
Lemma~\ref{lem:split} therefore gives \eqref{eq:H-grad} and \eqref{eq:f-Z}
for $H=c-Z$. Since $t-t_-\ge\tau$ for $t\in[t_+-\tau,t_+]$,
\eqref{eq:V1} yields
\[
 \frac{|\nabla c|^2}{f^2(c)}
 \le\frac{2|\nabla H|^2}{f^2(c)}+\frac{2|\nabla Z|^2}{f^2(c)}
 \le\frac C\tau+2\Psi''(Z)|\nabla Z|^2.
\]
Here $C$ depends only on $\Om$, $m_0$, $\delta$ and the values of $f$ on
$[\delta,\infty)$. Since $\Psi''(s)=\sup_{\xi\ge\max\{s,\delta\}}1/f(\xi)^2$,
this is \eqref{eq:budget-V}. The zero initial value of $Z$ gives
$\int_\Om Z(x,t)\dd x\le2m_0\tau$ by Lemma~\ref{lem:pot}. For the logarithmic test, we use
\begin{equation}\label{eq:vT-bounds}
 0\le\ln(1+\tau\,n)\le\tau\,n,\quad
 0\le\frac{\tau\,n}{1+\tau\,n}\le1,\quad
 \left(\frac{\tau\,n}{1+\tau\,n}\right)^2\le\tau\,n.
\end{equation}
Test the first equation in \eqref{sys} with $\tau/(1+\tau\,n)$. Integration by parts gives
\[
 \frac{\dd}{\dd t}\int_\Om\ln(1+\tau\,n)\dd x
 =\int_\Om|\nabla\ln(1+\tau\,n)|^2\dd x
 -\int_\Om\frac{\tau\,n}{1+\tau\,n}\frac{\nabla c}{f(c)}
                    \cdot\nabla\ln(1+\tau\,n)\dd x .
\]
Here $\partial_\nu n=\partial_\nu c=0$, and the transport term vanishes by incompressibility and $u=0$ on $\partial\Om$.
Integrating in time and applying Young's inequality, \eqref{eq:vT-bounds} and \eqref{eq:mass}, we obtain
\begin{equation}\label{eq:log1}
\begin{aligned}
 \frac12\int_{t_+-\tau}^{t_+}\int_\Om
   |\nabla\ln(1+\tau\,n)|^2\dd x\dd t
 &\le\int_\Om\ln(1+\tau\,n(x,t_+))\dd x\\
 &\quad+\frac12\int_{t_+-\tau}^{t_+}\int_\Om
   \left(\frac{\tau\,n}{1+\tau\,n}\right)^2
   \frac{|\nabla c|^2}{f^2(c)}\dd x\dd t\\
 &\le m_0\tau+\frac12\int_{t_+-\tau}^{t_+}\int_\Om
   \left(\frac{\tau\,n}{1+\tau\,n}\right)^2
   \frac{|\nabla c|^2}{f^2(c)}\dd x\dd t.
\end{aligned}
\end{equation}
In \eqref{eq:budget-V}, multiply the first term on the right by
$(\tau\,n/(1+\tau\,n))^2\le\tau\,n$ and the second by
$(\tau\,n/(1+\tau\,n))^2\le1$. This gives
\begin{gather}
 \int_{t_+-\tau}^{t_+}\int_\Om
 \left(\frac{\tau\,n}{1+\tau\,n}\right)^2
 \frac{|\nabla c|^2}{f^2(c)}\dd x\dd t
 \le C\tau +2\int_{t_+-\tau}^{t_+}\int_\Om
       \Psi''(Z)|\nabla Z|^2\dd x\dd t,
\label{eq:cost1}\\
 \int_{t_+-\tau}^{t_+}\int_\Om\Psi''(Z)|\nabla Z|^2\dd x\dd t
 \le C\tau+\int_{t_+-\tau}^{t_+}\int_\Om n\Psi'(Z)\dd x\dd t.\label{eq:cost2}
\end{gather}
The second inequality is \eqref{eq:pot-energy}.
Young's inequality in the form
\[
 y\xi\le(1+y)\ln(1+y)-y+e^\xi-1-\xi,\quad y,\xi\ge0,
\]
applied to $y=\tau\,n$ and $\xi=\frac{8m_0}{\beta_\star}\Psi'(Z)$, gives
\begin{align*}
 \frac{8m_0\tau}{\beta_\star}\int_\Om n\Psi'(Z)\dd x
 &\le\tau\int_\Om n\ln(1+\tau\,n)\dd x
       +\int_\Om\left(e^{\frac{8m_0}{\beta_\star}\Psi'(Z)}
       -1-\frac{8m_0}{\beta_\star}\Psi'(Z)\right)\dd x\\
 &\le\frac{2m_0\tau}{\beta_\star}\int_\Om
       |\nabla\ln(1+\tau\,n)|^2\dd x+C\tau,
 \quad t_+-\tau<t<t_+.
\end{align*}
Here we used $(1+\tau\,n)\ln(1+\tau\,n)-\tau\,n
\le\tau\,n\ln(1+\tau\,n)$, the second inequality in \eqref{eq:pot-int}
at the exponent $8m_0/\beta_\star$, and Lemma~\ref{lem:ent-scale}.
Since $t_+-t_-=2\tau$, the exponential integral is at most $2C_\beta\tau$ with $\beta=8m_0/\beta_\star$. Dividing by $8m_0\tau/\beta_\star$ gives
\begin{equation}\label{eq:self}
 \int_\Om n\Psi'(Z)\dd x
 \le\frac14\int_\Om|\nabla\ln(1+\tau\,n)|^2\dd x+C,
 \quad t_+-\tau<t<t_+.
\end{equation}
The additive constant depends only on $\Om$, $m_0$, $\delta$ and the values of
$f$ on $[\delta,\infty)$, because $\beta_\star$ depends only on $\Om$.
It is independent of $T$, $j$, $\tau$ and the time endpoints.
Combining \eqref{eq:log1}, \eqref{eq:cost1},
\eqref{eq:cost2} and \eqref{eq:self}, we obtain
\[
 \frac12\int_{t_+-\tau}^{t_+}\int_\Om
 |\nabla\ln(1+\tau\,n)|^2\dd x\dd t
 \le C\tau+\frac14\int_{t_+-\tau}^{t_+}\int_\Om
 |\nabla\ln(1+\tau\,n)|^2\dd x\dd t.
\]
The integral is finite on this classical time interval. Absorption therefore gives
\[
 \int_{t_+-\tau}^{t_+}\int_\Om
 |\nabla\ln(1+\tau\,n)|^2\dd x\dd t\le C\tau.
\]
Equations~\eqref{eq:cost2} and \eqref{eq:self} then imply
\[
 \int_{t_+-\tau}^{t_+}\int_\Om\Psi''(Z)|\nabla Z|^2\dd x\dd t
 \le C\tau+\frac14\int_{t_+-\tau}^{t_+}\int_\Om
          |\nabla\ln(1+\tau\,n)|^2\dd x\dd t
 \le C\tau.
\]
Both bounds in \eqref{eq:budget} follow after division by $\tau$, with the stated dependence of $C$.
\end{proof}

Since $\ln(1+\tau\,n)\ge\ln(1+\Lambda)$ where $n>\Lambda/\tau$, Lemma~\ref{lem:ent-scale} and the first bound in \eqref{eq:budget} control the time average of the mass on $\{n>\Lambda/\tau\}$. On average over a window, at most a fraction of order $1/\ln(1+\Lambda)$ of the mass lies above the density $\Lambda/\tau$. In Lemma~\ref{lem:tT}, we use this to find a time at which truncating $n$ at the height $\Lambda/\tau$ removes little mass.

\begin{lemma}\label{lem:conc}
Let $T\ge1$,
$j\ge j_T$, $t\in(0,T_{\max})$ and $\tau\in(0,T/j]$ satisfy
$t-3\tau\ge5\tau_0$ and
\[
 \|n(\cdot,s)\|_{L^\infty(\Om)}\le j,
 \quad 0\le s\le t.
\]
Then for every $\Lambda\ge2$ we have
\begin{equation}\label{eq:conc}
 \frac1\tau\int_{t-2\tau}^{t-\tau}
 \int_{\{n(\cdot,s)>\Lambda/\tau\}}n(x,s)\dd x\dd s
 \le\frac{Cm_0}{\ln(1+\Lambda)}.
\end{equation}
Here $C=C(\Om,f,n_0,c_0)\ge1$ is independent of the fluid data, $u$, $T$, $j$, $\tau$, $t$ and $\Lambda$.
The integer $j_T$ in \eqref{eq:jT} depends only on $T$ and the data $\Om,\alpha,\Phi,f,n_0,c_0,u_0$.
\end{lemma}

\begin{proof}
On $\{n(\cdot,s)>\Lambda/\tau\}$ we have $\ln(1+\tau\,n)\ge\ln(1+\Lambda)$.
By \eqref{eq:jT}, $\tau\le1$. Lemma~\ref{lem:ent-scale} and the first bound in \eqref{eq:budget} with $t_+=t-\tau$ give
\[
\begin{aligned}
 &\frac{\ln(1+\Lambda)}{\tau}\int_{t-2\tau}^{t-\tau}
        \int_{\{n(\cdot,s)>\Lambda/\tau\}}n(x,s)\dd x\dd s\\
 &\qquad\le \frac1\tau\int_{t-2\tau}^{t-\tau}\int_\Om n\ln(1+\tau\,n)\dd x\dd s\\
 &\qquad\le \frac{2m_0}{\beta_\star\tau}\int_{t-2\tau}^{t-\tau}
          \int_\Om|\nabla\ln(1+\tau\,n)|^2\dd x\dd s+C m_0(1+m_0)\\
 &\qquad\le C m_0.
\end{aligned}
\]
The time hypothesis for \eqref{eq:budget} is $t-3\tau\ge5\tau_0$.
The coefficient of $m_0(1+m_0)$ comes from the proof of Lemma~\ref{lem:ent-scale} and depends only on $\Om$. The last coefficient depends only on $\Om,f,n_0,c_0$. Division by $\ln(1+\Lambda)$ gives \eqref{eq:conc}.
\end{proof}

We now turn to the first hitting time and fix the notation used in the rest of this section. Choose an integer $j$ above the maximum density on the initial interval, so that
\begin{equation}\label{eq:j-hitting}
 j>\max_{0\le t\le6\tau_0}\|n(\cdot,t)\|_{L^\infty(\Om)}.
\end{equation}
If $\|n(\cdot,t)\|_{L^\infty(\Om)}$ reaches $j$, its first hitting time
\begin{equation*}
 t_j:=\min\left\{t\in[0,T_{\max})\;\middle|\;\|n(\cdot,t)\|_{L^\infty(\Om)}=j\right\}
\end{equation*}
is well-defined and satisfies
\begin{equation}\label{eq:tj-prop}
 t_j>6\tau_0,\quad
 \|n(\cdot,t)\|_{L^\infty(\Om)}\le j,
 \quad 0\le t\le t_j,
\end{equation}
so \eqref{eq:Hj} holds up to $t_j$.
Choose $x_j\in\overline\Om$ with $n(x_j,t_j)=j$. For the concentric balls $rB_j$ defined at the start of this section, \eqref{eq:mass} gives
\begin{equation*}
 0\le \int_{\Om\cap rB_j}n(x,t_j)\dd x\le m_0.
\end{equation*}
The mass is nondecreasing in $r$. The next lemma bounds it from below for $r\ge1$, independently of $j$. On the time interval $[t_j-j^{-1},t_j]$, the bounds of Lemmas~\ref{lem:fluid} and~\ref{lem:grad} control the chemotactic and fluid fluxes. The variation-of-constants formula for $n$ then shows that $n(\cdot,t_j)$ cannot drop from its value $j$ at $x_j$ below $j/2$ within a distance comparable to $j^{-1/2}$. In the variables of Remark~\ref{rem:scaling}, this is a H\"older estimate for $\tilde n(\cdot,0)$ at unit scale.

\begin{lemma}\label{lem:bump}
There exist constants $r_0\in(0,1]$ and $m_\star>0$ depending only on $\Om,\alpha,\Phi,f,n_0,c_0,u_0$.
Let $t_j$ be the first hitting time of an integer level $j$ satisfying \eqref{eq:j-hitting},
and choose $x_j\in\overline\Om$ with $n(x_j,t_j)=j$. If $j^{-1}\le\tau_0$ and $r_0j^{-1/2}\le\rho_\Om$, then
\begin{equation}\label{eq:bump}
\begin{gathered}
 n(x,t_j)\ge\frac j2,\quad x\in\overline\Om\cap r_0 B_j,\\
 \int_{\Om\cap rB_j}n(x,t_j)\dd x
 \ge m_\star,\quad r\ge1.
\end{gathered}
\end{equation}
The constants $r_0$ and $m_\star$ are independent of $j$, $r$ and the choice of $x_j$.
\end{lemma}

\begin{proof}
First take $0<r\le1$, and let $j$ be an integer satisfying \eqref{eq:j-hitting} and
\[
 j^{-1}\le \tau_0,\quad rj^{-1/2}\le\rho_\Om.
\]
Since $t_j>6\tau_0$, we have $t_j-j^{-1}\ge5\tau_0$. The flux
$\frac{n}{f(c)}\nabla c+nu$ has zero normal component on $\partial\Om$.
The variation-of-constants formula for $n$ gives
\begin{equation}\label{eq:mild-n}
 n(\cdot,t_j)=e^{\frac1j\Delta}n(\cdot,t_j-j^{-1})
 -\int_0^{\frac1j}e^{s\Delta}\nabla\cdot \left[\frac{n}{f(c)}\nabla c+nu\right](\cdot,t_j-s)\dd s.
\end{equation}
Using \eqref{eq:tj-prop} and \eqref{eq:mass}, we obtain
\[
 \|n(\cdot,t)\|_{L^4(\Om)}^4
 \le\|n(\cdot,t)\|_{L^\infty(\Om)}^3\|n(\cdot,t)\|_{L^1(\Om)}
 \le j^3m_0,\quad t_j-j^{-1}\le t\le t_j.
\]
Equations~\eqref{eq:f-lower}, \eqref{eq:grad} and \eqref{eq:fluid} therefore give
\begin{equation}\label{eq:g-L4}
 \left\|\left[\frac{n}{f(c)}\nabla c+nu\right](\cdot,t)\right\|_{L^4(\Om)}
 \le(j^3m_0)^{1/4}Cj^{1/2}+Cj^{9/8}
 \le Cj^{5/4},\quad t_j-j^{-1}\le t\le t_j.
\end{equation}
Here and below, $C$ depends only on the data $\Om,\alpha,\Phi,f,n_0,c_0,u_0$ and is independent of $r$ and $j$.
Let $x\in\overline\Om\cap rB_j$.
The path from Lemma~\ref{lem:geom}~(i) and \eqref{eq:sg1} with $p=4$ yield
\[
 \left|e^{\frac1j\Delta}n(\cdot,t_j-j^{-1})(x)-e^{\frac1j\Delta}n(\cdot,t_j-j^{-1})(x_j)\right|
 \le C|x-x_j|j^{3/4}(j^3m_0)^{1/4}\le Crj.
\]
Also, \eqref{eq:sg1} and \eqref{eq:sg2} imply that for
$s\in(0,1/j]$ and $\phi\in C^0(\overline\Om;\R^2)$,
\begin{align*}
 \left|\left(e^{s\Delta}\nabla\cdot\phi\right)(x)
 -\left(e^{s\Delta}\nabla\cdot\phi\right)(x_j)\right|
 &\le C\min\left\{s^{-3/4},|x-x_j|s^{-5/4}\right\}
       \|\phi\|_{L^4(\Om)}\\
 &\le C|x-x_j|^{1/4}s^{-7/8}\|\phi\|_{L^4(\Om)}.
\end{align*}
The second inequality follows by taking the weighted geometric mean of the two bounds with weights $3/4$ and $1/4$.
Since
\[
 \int_0^{1/j}s^{-7/8}\dd s=8j^{-1/8},\quad
 |x-x_j|^{1/4}\le r^{1/4}j^{-1/8},
\]
\eqref{eq:mild-n} and \eqref{eq:g-L4} give
\[
 |n(x,t_j)-n(x_j,t_j)|
 \le Crj+Cr^{1/4}j^{-1/8}j^{-1/8}j^{5/4}
 \le C(r+r^{1/4})j.
\]
Fix the coefficient $C$ in this last inequality, and choose $r_0\in(0,1]$ such that
\begin{equation*}
 C(r_0+r_0^{1/4})\le\frac12.
\end{equation*}
For every integer $j$ satisfying the assumptions of the lemma, the preceding
estimate with $r=r_0$ gives
$n(x,t_j)\ge j/2$ whenever $|x-x_j|\le r_0j^{-1/2}$, because $n(x_j,t_j)=j$.
This proves the first assertion in \eqref{eq:bump}.
Now let $r\ge1$. Since $r_0\le1$, Lemma~\ref{lem:geom}~(ii) gives
\[
 \int_{\Om\cap rB_j}n(x,t_j)\dd x\ge\frac j2\left|\Om\cap r_0 B_j\right|
 \ge\frac{r_0^2}{2C},\quad r\ge1.
\]
Here $C\ge1$ depends only on $\Om$. Taking $m_\star=r_0^2/(2C)$ gives the second bound in \eqref{eq:bump}, and $m_\star$ depends only on the data.
\end{proof}

\begin{remark}[Idea of the proof of Proposition~\ref{lem:dual}]\label{rem:idea}
By Lemma~\ref{lem:bump}, the ball $B_j$ contains at least $m_\star$ at time $t_j$, while the total mass is $m_0$. Hence, in a sufficiently long chain of concentric balls, some annulus contains at most a prescribed fraction of the mass of the ball inside it. We take this fraction to be $M^{-1/4}$. Proposition~\ref{lem:dual} shows that this is impossible for the radii $r$ and $R=Mr^2$ if $M$ is large. In the units of Remark~\ref{rem:scaling}, its proof uses a time window of length of order $T=\sqrt M\,r^2$ before $t_j$, that is, of order $\tau=T/j$ in the original variables. The relevant scales are
\[
 r\ll\sqrt T\ll T\ll R=\sqrt M\,T,
\]
and consecutive scales differ at least by the factor $M^{1/4}$. During the window, diffusion spreads mass over distances of order $\sqrt T$, far beyond the inner radius $r$. The outer radius $R$ is much larger than the distance, of order $T$, that the chemotactic drift can cover during the window, since this drift is bounded in these units. The argument has three steps.

First, we solve the adjoint problem \eqref{eq:adjoint} backward from $t_j$ with terminal weight $M^{(1-\eta_{\mathrm{in}})/4}$, which equals one on $rB_j$ and $M^{1/4}$ outside $(16r)B_j$. The weighted mass $\int_\Om nh\dd x$ is then conserved, and localizing it with the outer cutoff $\eta_{\mathrm{out}}$ costs little because $R\gg T$ (Lemma~\ref{lem:weight}). Suppose that the annulus $RB_j\setminus rB_j$ carries at most the fraction $M^{-1/4}$ of the mass in $rB_j$. Then, at an earlier time $t_T$, the average of $h$ against a comparison density $\mu_0\le n(\cdot,t_T)$, which carries a quarter of the mass in $rB_j$, is at most $9$. By Jensen's inequality, the average of $\ln h(\cdot,t_T)$ against $\mu_0$ is at most $\ln 9$.

Second, let $\mu$ evolve from $\mu_0$ by diffusion and transport by $u$ alone. By Lemma~\ref{lem:tT}, the time $t_T$ can be chosen so that $\mu_0\le\sqrt{\ln M}/\tau$, and then $\mu$ obeys the same bound. Since the area of $(16r)B_j$ is small compared with $\tau/\sqrt{\ln M}$, at least half of the mass of $\mu(\cdot,t_j)$ lies outside this ball, where $\ln h(\cdot,t_j)=(\ln M)/4$. Thus the average of $\ln h(\cdot,t_j)$ against $\mu(\cdot,t_j)$ is at least $(\ln M)/8$.

Third, between $t_T$ and $t_j$, this average can increase only through the chemotactic drift (Lemma~\ref{lem:logweight}). Since $\mu\le\sqrt{\ln M}/\tau$, Lemma~\ref{lem:tT} limits the increase to a data-dependent multiple of $\sqrt{\ln M}$, independently of $T$ and $j$.

Since $\sqrt{\ln M}$ is small compared with $\ln M$ for large $M$, these three bounds are incompatible, as shown in \eqref{eq:dual-main}.
\end{remark}

Recall that $\tau_0$ is the time fixed in \eqref{eq:tau0}, $\rho_\Om$ is the upper bound for the cutoff radii in Lemma~\ref{lem:geom}, and $j_T$ is the integer chosen in \eqref{eq:jT} for each $T\ge1$.

For every level $j$ satisfying \eqref{eq:j-hitting} that the solution reaches,
\eqref{eq:f-lower}, \eqref{eq:fluid}, \eqref{eq:grad} and \eqref{eq:tj-prop} give
\begin{equation}\label{eq:VU}
\begin{gathered}
 \left\|\frac{\nabla c(\cdot,t)}{f(c(\cdot,t))}\right\|_{L^\infty(\Om)}
 \le K j^{1/2},\\
 \int_\Om n(x,t)|u(x,t)|\dd x
 \le\|n(\cdot,t)\|_{L^{4/3}(\Om)}\|u(\cdot,t)\|_{L^4(\Om)}
 \le K j^{3/8},\quad 5\tau_0\le t\le t_j .
\end{gathered}
\end{equation}
In the second bound we used $\|n(\cdot,t)\|_{L^{4/3}(\Om)}\le m_0^{3/4}j^{1/4}$.
We fix $K\ge1$ large enough for both bounds in \eqref{eq:VU} and at least $16^2$ times the constant in \eqref{eq:eta-der}.
This choice depends only on $\Om,\alpha,\Phi,f,n_0,c_0,u_0$.

The main step of the argument is the following proposition. We prove it at the end of this section by means of three auxiliary lemmas. Lemma~\ref{lem:tT} chooses the earlier time $t_T$ and bounds the chemotactic drift cost. Lemma~\ref{lem:weight} constructs the backward weight $h$ and shows that the localized weighted mass is almost conserved. Lemma~\ref{lem:logweight} shows that the average of $\ln h$ against a comparison density increases only through the chemotactic drift.

\begin{proposition}\label{lem:dual}
There exists $M>1$ such that, if $r\ge1$ and the solution reaches an integer level $j$ satisfying \eqref{eq:j-hitting} and
\begin{equation}\label{eq:mass-growth-level}
 j\ge\max\left\{j_{2T},\,\frac{4T}{\tau_0},\,
          \left(\frac{R}{\rho_\Om}\right)^2\right\},\quad T=\sqrt M\,r^2,\quad R=\sqrt M\,T,
\end{equation}
then at the first hitting time $t_j$ every $x_j\in\overline\Om$ with $n(x_j,t_j)=j$ satisfies
\begin{equation}\label{eq:mass-growth}
 \int_{\Om\cap RB_j}n(x,t_j)\dd x
 >\left(1+M^{-1/4}\right)
 \int_{\Om\cap rB_j}n(x,t_j)\dd x.
\end{equation}
Here $M=M(\Om,\alpha,\Phi,f,n_0,c_0,u_0)$.
\end{proposition}

\begin{lemma}\label{lem:tT}
There exists $C_0=C_0(\Om,f,n_0,c_0)\ge1$ with the following property. Let $T\ge1$ and $\Lambda\ge2$. Let $t_j$ be the first hitting time of an integer level $j$ satisfying \eqref{eq:j-hitting}, $j\ge j_{2T}$ and $4T/j\le\tau_0$, and set $\tau=T/j$. Then there exists $t_T\in[t_j-2\tau,t_j-\tau]$ such that
\begin{equation}\label{eq:tT}
 \int_{\{n(\cdot,t_T)>\Lambda/\tau\}}n(x,t_T)\dd x\le\frac{C_0m_0}{\ln(1+\Lambda)}.
\end{equation}
Moreover, every $\mu\in C^0(\overline\Om\times[t_T,t_j])$ with $0\le\mu\le\Lambda/\tau$ and $\int_\Om\mu(x,t)\dd x\le m_0$ for $t_T\le t\le t_j$ satisfies
\begin{equation}\label{eq:rho-cost}
 \int_{t_T}^{t_j}\int_\Om\mu\frac{|\nabla c|^2}{f^2(c)}\dd x\dd t\le C_0\Lambda.
\end{equation}
\end{lemma}

\begin{proof}
Take $C_0$ to be $(m_0+4)$ times the largest of the constants in
\eqref{eq:budget-V}, \eqref{eq:budget} and \eqref{eq:conc}. It depends only on $\Om,f,n_0,c_0$.
By \eqref{eq:tj-prop} and $4\tau\le\tau_0$, we have $t_j-3\tau>5\tau_0$. Apply Lemma~\ref{lem:conc}
with scale parameter $2T$, time width $\tau$ and endpoint $t_j$.
The time average in \eqref{eq:conc} gives a time $t_T\in[t_j-2\tau,t_j-\tau]$ satisfying \eqref{eq:tT}.
The choice of $t_T$ gives
\begin{equation*}
 \tau\le t_j-t_T\le2\tau,\quad 2t_T-t_j\ge t_j-4\tau>5\tau_0.
\end{equation*}
Hence Lemma~\ref{lem:budget} applies with scale parameter $2T$, width $t_j-t_T$ and endpoint $t_j$.
Let $Z$ solve \eqref{eq:Z-eq} on $[2t_T-t_j,t_j]$. For $\mu$ as in the statement, we obtain
\[
\begin{aligned}
 \int_{t_T}^{t_j}\int_\Om\mu\frac{|\nabla c|^2}{f^2(c)}\dd x\dd t
 &\le \frac{C_0m_0}{m_0+4}
 +\frac{2\Lambda}{\tau}\int_{t_T}^{t_j}\int_\Om
            \Psi''(Z)|\nabla Z|^2\dd x\dd t\\
 &\le\frac{C_0}{m_0+4}\left(m_0+2\Lambda\,\frac{t_j-t_T}{\tau}\right)
 \le C_0\Lambda.
\end{aligned}
\]
Here we used \eqref{eq:omega-prop}, \eqref{eq:budget-V} and \eqref{eq:budget}, followed by $t_j-t_T\le2\tau$ and $\Lambda\ge1$.
\end{proof}

\begin{lemma}\label{lem:weight}
Let $T\ge1$ and $R\ge1$. Let $t_j$ be the first hitting time of an integer level $j$ satisfying \eqref{eq:j-hitting} and $R/\sqrt j\le\rho_\Om$, and choose $x_j\in\overline\Om$ with $n(x_j,t_j)=j$. Let $\underline{t}\in[t_j-2T/j,t_j)$ satisfy $\underline{t}\ge5\tau_0$, and let $\eta_{\mathrm{out}}$ be a cutoff given by Lemma~\ref{lem:geom}~(iii) at $x_j$ with radius $R/(16\sqrt j)$. Let $\omega\in C^\infty(\overline\Om)$ satisfy $\omega\ge1$ and $\partial_\nu\omega=0$ on $\partial\Om$. Then the problem
\begin{equation}\label{eq:adjoint}
 \begin{cases}
 h_t+\Delta h+\left(u+\frac{\nabla c}{f(c)}\right)\cdot\nabla h=0,
 & x\in\Om,\ t\in[\underline{t},t_j),\\
 \partial_\nu h=0,
 & x\in\partial\Om,\ t\in[\underline{t},t_j),\\
 h(x,t_j)=\omega(x),
 & x\in\Om.
 \end{cases}
\end{equation}
has a unique solution $h\in C^{2,1}(\overline\Om\times[\underline{t},t_j])$. It satisfies $1\le h\le\|\omega\|_{L^\infty(\Om)}$ in $\overline\Om\times[\underline{t},t_j]$ and
\begin{equation}\label{eq:dual-err}
 \left|\int_\Om n(\cdot,t_j)\eta_{\mathrm{out}}\omega\dd x
 -\int_\Om n(\cdot,\underline{t})\eta_{\mathrm{out}}h(\cdot,\underline{t})\dd x\right|
 \le\frac{6K^2(m_0+1)\|\omega\|_{L^\infty(\Om)}T}{R},
\end{equation}
where $K$ is the constant fixed after \eqref{eq:VU}.
\end{lemma}

\begin{proof}
Substituting $\rho=R/(16\sqrt j)$ in \eqref{eq:eta-der} gives factors $16$ and $16^2$ in the gradient and Laplacian bounds, respectively. The choice of $K$ gives
\begin{equation}\label{eq:psi-der}
 \|\nabla\eta_{\mathrm{out}}\|_{L^\infty(\Om)}
 \le\frac{K\sqrt j}{R},\quad
 \|\Delta\eta_{\mathrm{out}}\|_{L^\infty(\Om)}
 \le\frac{Kj}{R^2}.
\end{equation}
The regularity of $c$, $u$ and $f$, together with $c\ge\delta$, implies that the drift $u+\nabla c/f(c)$ is H\"older continuous on $\overline\Om\times[\underline{t},t_j]$ \cite[Lemma~II.3.1]{LSU}.
The terminal value $\omega$ is smooth and satisfies the Neumann condition.
Reversing time and applying classical Schauder theory \cite[Theorem~IV.5.3]{LSU}, we obtain a solution $h\in C^{2,1}(\overline\Om\times[\underline{t},t_j])$ of \eqref{eq:adjoint}. The maximum principle gives its uniqueness and $1\le h\le\|\omega\|_{L^\infty(\Om)}$.
Testing the first equation in \eqref{sys} with $h^2$, integrating by parts
and using \eqref{eq:adjoint}, we obtain
\begin{equation}\label{eq:test-n}
\begin{aligned}
 \frac{\dd}{\dd t}\int_\Om nh^2\dd x
 &=2\int_\Om nh\left(h_t+\Delta h+
       \left(u+\frac{\nabla c}{f(c)}\right)\cdot\nabla h\right)\dd x
       +2\int_\Om n|\nabla h|^2\dd x\\
 &=2\int_\Om n|\nabla h|^2\dd x,
 \quad \underline{t}\le t\le t_j.
\end{aligned}
\end{equation}
The boundary terms vanish because $\partial_\nu n=\partial_\nu c=\partial_\nu h=0$ and $u=0$ on $\partial\Om$.
For the transport term we also used $\nabla\cdot u=0$. Integrating \eqref{eq:test-n} and using $h\le\|\omega\|_{L^\infty(\Om)}$ and \eqref{eq:mass}, we obtain
\begin{equation}\label{eq:h-energy}
\begin{aligned}
 \int_{\underline{t}}^{t_j}\int_\Om n|\nabla h|^2\dd x\dd t
 &=\frac12\int_\Om n(x,t_j)\omega^2(x)\dd x\\
 &\quad-\frac12\int_\Om n(x,\underline{t})h^2(x,\underline{t})\dd x
 \le\frac{m_0}2\|\omega\|_{L^\infty(\Om)}^2.
\end{aligned}
\end{equation}

Testing the first equation in \eqref{sys} with $\eta_{\mathrm{out}}h$,
integrating by parts and again using \eqref{eq:adjoint}, we obtain
\begin{equation}\label{eq:test-n-cutoff}
\begin{aligned}
 \frac{\dd}{\dd t}\int_\Om n\eta_{\mathrm{out}}h\dd x
 &=\int_\Om nh\Delta\eta_{\mathrm{out}}\dd x
       +2\int_\Om n\nabla\eta_{\mathrm{out}}\cdot\nabla h\dd x\\
 &\quad+\int_\Om nh\left(u+\frac{\nabla c}{f(c)}\right)
       \cdot\nabla\eta_{\mathrm{out}}\dd x,
 \quad \underline{t}\le t\le t_j.
\end{aligned}
\end{equation}
Integrate \eqref{eq:test-n-cutoff} and use $h\le\|\omega\|_{L^\infty(\Om)}$,
\eqref{eq:psi-der}, \eqref{eq:VU}, \eqref{eq:mass} and
\eqref{eq:h-energy}. Cauchy--Schwarz and $t_j-\underline{t}\le2T/j$ show that the left-hand side of \eqref{eq:dual-err} is at most
\[
 2\|\omega\|_{L^\infty(\Om)}\left(\frac{Km_0 T}{R^2}
       +\frac{K^2 T}{R}(m_0+j^{-1/8})
       +\frac{Km_0\sqrt T}{R}\right)
 \le\frac{6K^2(m_0+1)\|\omega\|_{L^\infty(\Om)}T}{R}.
\]
The three terms come from $\Delta\eta_{\mathrm{out}}$, the drift and $\nabla h$, respectively. The last inequality uses $R,T,j,K\ge1$.
\end{proof}

\begin{lemma}\label{lem:logweight}
Let $h$ be the solution given by Lemma~\ref{lem:weight}, with terminal value $\omega$, and let $\mu_0\in C_0^\infty(\Om)$ be nonnegative. Then the problem
\begin{equation}\label{eq:rho-eq}
 \begin{cases}
 \mu_t+u\cdot\nabla\mu=\Delta\mu,
     &\text{in }\Om\times(\underline{t},t_j],\\
 \partial_\nu\mu=0,&\text{on }\partial\Om\times(\underline{t},t_j],\\
 \mu(\cdot,\underline{t})=\mu_0,&\text{in }\Om,
 \end{cases}
\end{equation}
has a solution $\mu\in C^{2,1}(\overline\Om\times[\underline{t},t_j])$ with $0\le\mu\le\max_{\overline\Om}\mu_0$ and $\int_\Om\mu(x,t)\dd x=\int_\Om\mu_0\dd x$ for $\underline{t}\le t\le t_j$. Moreover,
\begin{equation}\label{eq:dual-rho}
 \int_\Om\mu(x,t_j)\ln\omega(x)\dd x
 -\int_\Om\mu_0(x)\ln h(x,\underline{t})\dd x
 \le\frac14\int_{\underline{t}}^{t_j}\int_\Om
      \mu\frac{|\nabla c|^2}{f^2(c)}\dd x\dd t.
\end{equation}
\end{lemma}

\begin{proof}
Since $u$ is of class $C^1$ on $\overline\Om\times[\underline{t},t_j]$, divergence free and zero on $\partial\Om$, Lemma~\ref{lem:drift} gives $\mu$ and its properties.
Since $h\ge1$, the function $\ln h$ belongs to
$C^{2,1}(\overline\Om\times[\underline{t},t_j])$ and satisfies
$\partial_\nu\ln h=0$ on $\partial\Om$. By \eqref{eq:adjoint},
\begin{align*}
 (\ln h)_t+\Delta\ln h+u\cdot\nabla\ln h
 &=-\frac{\nabla c}{f(c)}\cdot\nabla\ln h-|\nabla\ln h|^2\\
 &=\frac{|\nabla c|^2}{4f^2(c)}
   -\left|\nabla\ln h+\frac{\nabla c}{2f(c)}\right|^2.
\end{align*}
Using $\mu\ge0$, $\nabla\cdot u=0$ and the boundary conditions, we therefore obtain
\[
 \frac{\dd}{\dd t}\int_\Om\mu\ln h\dd x
 =\int_\Om\mu\left((\ln h)_t+\Delta\ln h+u\cdot\nabla\ln h\right)\dd x
 \le\frac14\int_\Om\mu\frac{|\nabla c|^2}{f^2(c)}\dd x.
\]
Integration over $(\underline{t},t_j)$ and $h(\cdot,t_j)=\omega$ give \eqref{eq:dual-rho}.
\end{proof}

With Lemmas~\ref{lem:tT}--\ref{lem:logweight} at hand, we can prove Proposition~\ref{lem:dual}.

\begin{proof}[Proof of Proposition~\ref{lem:dual}]
\emph{Step~1: choice of $M$.}
Let $m_\star$ be the constant from Lemma~\ref{lem:bump}, $C_0$ the constant from Lemma~\ref{lem:tT}, and $K$ the constant fixed after \eqref{eq:VU}.
We will truncate the density at height $\sqrt{\ln M}/\tau$.
With $K$, $C_0$ and $m_\star$ fixed, choose $M\ge e^4$ with $\sqrt M>16$ so large that
\begin{gather}
 \frac{C_0m_0}{\ln(1+\sqrt{\ln M})}\le\frac{m_\star}{4},
 \quad 256\pi\sqrt{\frac{\ln M}{M}}\le\frac{m_\star}{8},
 \label{eq:mass-cutoff-choice}\\
 \frac{\ln M}{8}>\ln 9+\frac{C_0\sqrt{\ln M}}{m_\star},
 \quad
 \frac{6K^2(m_0+1)}{M^{1/4}}\le\frac{m_\star}{4}.
 \label{eq:choose-C}
\end{gather}
Both left-hand sides in \eqref{eq:mass-cutoff-choice} tend to zero as $M\to\infty$. In \eqref{eq:choose-C}, $\sqrt{\ln M}/\ln M\to0$ and $M^{-1/4}\to0$. We can therefore fix $M$ using only the data, before choosing $r$ and $j$.

\emph{Step~2: scales and the earlier time.}
Fix $r$ and a first hitting time $t_j$ as in the statement. Set $\tau=T/j$. Then \eqref{eq:mass-growth-level} gives
\begin{equation}\label{eq:dual-assumptions}
 j\ge j_{2T},\quad 4\tau\le\tau_0,\quad R/\sqrt j\le\rho_\Om .
\end{equation}
With this time scale, \eqref{eq:mass-cutoff-choice} gives
\begin{equation}\label{eq:scale-prop}
 \frac{r^2}{T}=\frac{T}{R}=\frac1{\sqrt M},\quad
 \frac{\pi(16r)^2\sqrt{\ln M}}{T}
 =256\pi\sqrt{\frac{\ln M}{M}}\le\frac{m_\star}{8}.
\end{equation}
As $T\ge1$ and $r_0\le1\le R$, \eqref{eq:dual-assumptions} also gives
$j^{-1}\le\tau_0$ and $r_0j^{-1/2}\le\rho_\Om$. Thus Lemma~\ref{lem:bump} gives
\begin{equation}\label{eq:inner-mass}
 \int_{\Om\cap rB_j}n(x,t_j)\dd x\ge m_\star.
\end{equation}
Apply Lemma~\ref{lem:tT} with $\Lambda=\sqrt{\ln M}\ge2$, which is admissible by \eqref{eq:dual-assumptions}. By \eqref{eq:tT} and \eqref{eq:mass-cutoff-choice}, the resulting time $t_T\in[t_j-2\tau,t_j-\tau]$ satisfies
\begin{equation}\label{eq:tT-M}
 \int_{\{n(\cdot,t_T)>\sqrt{\ln M}/\tau\}}n(x,t_T)\dd x\le\frac{m_\star}{4}.
\end{equation}
Moreover, $t_T\ge t_j-2\tau>5\tau_0$ by \eqref{eq:tj-prop} and \eqref{eq:dual-assumptions}.

\emph{Step~3: the backward weight.}
Apply Lemma~\ref{lem:geom}~(iii) at $x_j$ with radii $r/\sqrt j$ and $R/(16\sqrt j)$.
Since $R=\sqrt M\,T$, $T\ge r$ and $\sqrt M>16$, we have $r\le R/16$. Both radii are at most $\rho_\Om$ by \eqref{eq:dual-assumptions}.
The resulting functions $\eta_{\mathrm{in}},\eta_{\mathrm{out}}\in
C^\infty(\overline\Om)$ take values in $[0,1]$, have zero normal
derivative on $\partial\Om$, and satisfy
\begin{equation*}
 \begin{gathered}
 \eta_{\mathrm{in}}=1,
 \quad\text{in }\overline\Om\cap rB_j,\quad
 \eta_{\mathrm{in}}=0,
 \quad\text{in }\overline\Om\setminus (16r)B_j,\\
 \eta_{\mathrm{out}}=1,
 \quad\text{in }\overline\Om\cap (R/16)B_j,\quad
 \eta_{\mathrm{out}}=0,
 \quad\text{in }\overline\Om\setminus RB_j.
 \end{gathered}
\end{equation*}
Since $r\le R/16$, we have $rB_j\subseteq (R/16)B_j$, so the outer cutoff $\eta_{\mathrm{out}}$ equals one throughout $\overline\Om\cap rB_j$.
We take $\omega=M^{(1-\eta_{\mathrm{in}})/4}$ as the terminal weight. It equals one on the inner ball and $M^{1/4}$ outside the support of $\eta_{\mathrm{in}}$.
Let $h$ be the solution given by Lemma~\ref{lem:weight} with $\underline{t}=t_T$ and this $\omega$. Since $\|\omega\|_{L^\infty(\Om)}\le M^{1/4}$ and $M^{1/4}T/R=M^{-1/4}$, \eqref{eq:dual-err} and \eqref{eq:choose-C} give
\begin{equation}\label{eq:dual-err-M}
 \left|\int_\Om n(\cdot,t_j)\eta_{\mathrm{out}}M^{(1-\eta_{\mathrm{in}})/4}\dd x
 -\int_\Om n(\cdot,t_T)\eta_{\mathrm{out}}h(\cdot,t_T)\dd x\right|
 \le\frac{m_\star}{4}.
\end{equation}
For $\omega\equiv1$, the solution of \eqref{eq:adjoint} is $h\equiv1$. Since $T/R\le M^{-1/4}$, Lemma~\ref{lem:weight} with $\underline{t}=t_T$ and $\omega\equiv1$, together with \eqref{eq:choose-C}, gives
\begin{equation}\label{eq:mass-err}
 \left|\int_\Om n(\cdot,t_j)\eta_{\mathrm{out}}\dd x
 -\int_\Om n(\cdot,t_T)\eta_{\mathrm{out}}\dd x\right|
 \le\frac{m_\star}{4}.
\end{equation}
At $t_j$ the weight equals one on $\overline\Om\cap rB_j$ and is at most $M^{1/4}$ elsewhere.
Since $\eta_{\mathrm{out}}$ vanishes outside $RB_j$, \eqref{eq:dual-err-M} gives
\begin{equation}\label{eq:dual-N}
\begin{aligned}
 &\int_\Om n(x,t_T)\eta_{\mathrm{out}}(x)h(x,t_T)\dd x\\
 &\le \int_{\Om\cap rB_j}n(x,t_j)\dd x
 +M^{1/4}\int_{\Om\cap(RB_j\setminus rB_j)}n(x,t_j)\dd x
 +\frac{m_\star}{4}.
\end{aligned}
\end{equation}

\emph{Step~4: the comparison density.}
Combining \eqref{eq:mass-err}, \eqref{eq:tT-M} and \eqref{eq:inner-mass} gives
\begin{equation}\label{eq:available-mass}
\begin{aligned}
 \int_\Om\min\left\{n(\cdot,t_T)\eta_{\mathrm{out}},
                         \frac{\sqrt{\ln M}}{\tau}\right\}\dd x
 &\ge\int_{\Om\cap rB_j}n(x,t_j)\dd x
       -\frac{m_\star}{4}
       -\int_{\{n(\cdot,t_T)>\sqrt{\ln M}/\tau\}}n(x,t_T)\dd x\\
 &\ge\int_{\Om\cap rB_j}n(x,t_j)\dd x
       -\frac{m_\star}{2}\\
 &\ge\frac12\int_{\Om\cap rB_j}n(x,t_j)\dd x.
\end{aligned}
\end{equation}
We therefore choose $\mu_0\in C_0^\infty(\Om)$ with
\begin{equation}\label{eq:mu}
\begin{gathered}
 0\le\mu_0\le\min\left\{n(\cdot,t_T)\eta_{\mathrm{out}},
                              \frac{\sqrt{\ln M}}{\tau}\right\},\quad\text{in }\Om,\\
  \int_\Om\mu_0\dd x
 =\frac14\int_{\Om\cap rB_j}n(x,t_j)\dd x
 \ge\frac{m_\star}{4}.
\end{gathered}
\end{equation}
To see this, multiply the continuous upper bound by a cutoff supported in $\Om$. By \eqref{eq:available-mass} we can choose the cutoff so that the product $g$ still has more than the required mass. Extend $g$ by zero and choose $\varepsilon>0$ small enough that $(g-\varepsilon)_+$ retains this surplus. Mollify inside $\Om$ at a radius on which $g$ varies by at most $\varepsilon$. The mollification is bounded by $g$ and preserves the integral. Scaling it down gives the mass in \eqref{eq:mu}.
Let $\mu$ be the solution of \eqref{eq:rho-eq} given by Lemma~\ref{lem:logweight}. Then $0\le\mu\le\sqrt{\ln M}/\tau$, and $\int_\Om\mu(x,t)\dd x=\int_\Om\mu_0\dd x\le m_0$ for $t_T\le t\le t_j$, since $\mu_0\le n(\cdot,t_T)$. Hence \eqref{eq:rho-cost} with $\Lambda=\sqrt{\ln M}$ applies to $\mu$. Together with \eqref{eq:dual-rho} and $\ln\omega=(\ln M)(1-\eta_{\mathrm{in}})/4$, it gives
\begin{equation}\label{eq:dual-rho-M}
 \frac{\ln M}{4}\int_\Om\mu(x,t_j)(1-\eta_{\mathrm{in}}(x))\dd x
 -\int_\Om\mu_0(x)\ln h(x,t_T)\dd x
 \le\frac{C_0\sqrt{\ln M}}{4}.
\end{equation}

\emph{Step~5: conclusion.}
Suppose that the annular mass satisfies
\begin{equation}\label{eq:small-annulus}
 M^{1/4}\int_{\Om\cap(RB_j\setminus rB_j)}
 n(x,t_j)\dd x
 \le\int_{\Om\cap rB_j}n(x,t_j)\dd x.
\end{equation}
Since $\mu_0\le n(\cdot,t_T)\eta_{\mathrm{out}}$, equations
\eqref{eq:dual-N}, \eqref{eq:inner-mass} and
\eqref{eq:mu} give
\begin{equation*}
\begin{aligned}
 \int_\Om\mu_0(x)h(x,t_T)\dd x
 &\le2\int_{\Om\cap rB_j}n(x,t_j)\dd x
       +\frac{m_\star}{4}\\
 &\le\frac94\int_{\Om\cap rB_j}n(x,t_j)\dd x
 =9\int_\Om\mu_0\dd x.
\end{aligned}
\end{equation*}
Applying Jensen's inequality with the normalized weight
$\mu_0/\left(\int_\Om\mu_0\dd x\right)$, we obtain
\[
\begin{aligned}
 \int_\Om\mu_0(x)\ln h(x,t_T)\dd x
 &\le\left(\int_\Om\mu_0\dd x\right)
     \ln\frac{\int_\Om\mu_0(x)h(x,t_T)\dd x}{\int_\Om\mu_0\dd x}\\
 &\le(\ln 9)\int_\Om\mu_0\dd x.
\end{aligned}
\]
On the other hand, $\eta_{\mathrm{in}}$ vanishes outside
$(16r)B_j$. Since $\mu\le\sqrt{\ln M}/\tau$, equations \eqref{eq:scale-prop} and \eqref{eq:mu} give
\[
 \int_\Om\mu(x,t_j)(1-\eta_{\mathrm{in}}(x))\dd x
 \ge\int_\Om\mu_0\dd x-
                    \frac{\pi(16r)^2\sqrt{\ln M}}{T}
 \ge\frac12\int_\Om\mu_0\dd x.
\]
Insert these bounds into \eqref{eq:dual-rho-M},
and divide by $\int_\Om\mu_0\dd x\ge m_\star/4$. This yields
 \begin{equation}\label{eq:dual-main}
 \frac{\ln M}{8}\le\ln 9+\frac{C_0\sqrt{\ln M}}{4\int_\Om\mu_0\dd x}
 \le\ln 9+\frac{C_0\sqrt{\ln M}}{m_\star},
\end{equation}
contrary to the choice of $M$ in \eqref{eq:choose-C}. Thus the annulus in \eqref{eq:small-annulus}
contains more than $M^{-1/4}$ times the mass of the inner ball.
Adding the inner mass gives
\[
 \int_{\Om\cap RB_j}n(x,t_j)\dd x
 >(1+M^{-1/4})\int_{\Om\cap rB_j}n(x,t_j)\dd x.
\]
\end{proof}

We can now complete the proof of Theorem~\ref{thm:main}. Lemma~\ref{lem:bump} provides the mass $m_\star$ in $B_j$. Proposition~\ref{lem:dual}, applied along the radii $r_1=1$ and $r_{i+1}=Mr_i^2$, increases it by more than the factor $1+M^{-1/4}$ at each step. It remains to choose a single level $j$, depending only on the data, for which all these steps are admissible.

\begin{proof}[Proof of Theorem~\ref{thm:main}]
Let $(n,c,u,P)$ be the local solution from Lemma~\ref{lem:local}.
 First fix $m_\star$ from Lemma~\ref{lem:bump} and then $M$ from Proposition~\ref{lem:dual}. Both depend only on the data. We use the same $M$ at every step of the iteration.
Choose $I\ge1$ to be the first integer with $(1+M^{-1/4})^I m_\star>m_0$, and set
\[
 r_1=1,\quad T_i=\sqrt M\,r_i^2,\quad r_{i+1}=\sqrt M\,T_i,\quad 1\le i\le I.
\]
Since $n$ is continuous on $\overline\Om\times[0,6\tau_0]$, the maximum in \eqref{eq:j-hitting} is finite, and it depends only on the data. With $I$ and all the scales fixed, choose the least integer $j$ that exceeds this maximum and satisfies, for every $i=1,\ldots,I$,
\begin{equation}\label{eq:final-level}
 j\ge\max\left\{j_{2T_i},\,\frac{4T_i}{\tau_0},\,
          \left(\frac{r_{i+1}}{\rho_\Om}\right)^2\right\},\quad T_i=\sqrt M\,r_i^2.
\end{equation}
By \eqref{eq:tau0} and \eqref{eq:jT}, the $I$ lower bounds in \eqref{eq:final-level} depend only on the data. Thus a single data-dependent $j$ works at every scale and also satisfies \eqref{eq:j-hitting}.

Suppose $n$ reaches $j$ for the first time at $t_j<T_{\max}$, and choose $x_j\in\overline\Om$ with $n(x_j,t_j)=j$. By \eqref{eq:tj-prop}, $n\le j$ on $\overline\Om\times[0,t_j]$, as required for the estimates up to $t_j$. Lemma~\ref{lem:bump} gives mass at least $m_\star$ in $\Om\cap B_j$.
With this same $t_j$ and $x_j$, \eqref{eq:mass-growth} gives
\[
 \int_{\Om\cap r_{i+1}B_j}n(x,t_j)\dd x
 >\left(1+M^{-1/4}\right)\int_{\Om\cap r_i B_j}n(x,t_j)\dd x,
 \quad 1\le i\le I.
\]
After $I$ applications, using $r_1=1$, we obtain
\[
 \int_{\Om\cap r_{I+1}B_j}n(x,t_j)\dd x
 >\left(1+M^{-1/4}\right)^I\int_{\Om\cap B_j}n(x,t_j)\dd x
 \ge\left(1+M^{-1/4}\right)^Im_\star>m_0.
\]
This contradicts the conserved total mass in \eqref{eq:mass}.
Therefore this data-dependent level $j$ is never reached, and
\[
 \sup_{0\le t<T_{\max}}\|n(\cdot,t)\|_{L^\infty(\Om)}\le j.
\]
This bound on the full interval $[0,T_{\max})$ gives $T_{\max}=\infty$ by \eqref{eq:ext}. Lemma~\ref{lem:ext} now yields
\[
  \sup_{t>0}\left\{\|c(\cdot,t)\|_{W^{1,\infty}(\Om)}
 +\|A^\alpha u(\cdot,t)\|_{L^2(\Om)}\right\}\le C.
\]
Here $C$ depends only on the data since $j$ does. As $\alpha>1/2$ and $\Om\subset\R^2$, the embedding $D(A^\alpha)\hookrightarrow L^\infty(\Om;\R^2)$ gives the bound for $u$ in \eqref{bounded}. Uniqueness follows from Lemma~\ref{lem:local}.
\end{proof}

\subsection*{AI Statement}
During the course of this research, the authors used Claude (Anthropic) to assist in checking intermediate computations
and in developing certain key estimates, such as the uniform-in-time positive lower bound for $c$ (Lem~\ref{lem:basic}), the logarithmic
dissipation estimate (Lem~\ref{lem:budget}) and the mass-growth estimate on concentric
balls (Prop~\ref{lem:dual}).
All suggestions were critically
examined, and the final mathematical arguments were independently
verified by the authors, who take full responsibility for the results
and the content of this manuscript.

\subsection*{Acknowledgements}
J.~Ahn is partially supported by the National Research Foundation of Korea (NRF) grants RS-2024-00336346 and RS-2025-24523482.
S.~Hwang is partially supported by the National Research Foundation of Korea (NRF) grants RS-2025-23324098 and RS-2025-25433258.
The authors declare that they have no conflict of interest.

\subsection*{Data availability}
No new data were created or analysed in this study.


{\small
\begin{thebibliography}{99}
\raggedright

\bibitem{AdachiTanaka}
 {\sc Adachi, S., Tanaka, K.:}
 {\it Trudinger type inequalities in $\R^N$ and their best exponents.}
 Proc.~Amer.~Math.~Soc. {\bf 128}, 2051-2057 (2000).
 \href{https://doi.org/10.1090/S0002-9939-99-05180-1}{doi:10.1090/S0002-9939-99-05180-1}

\bibitem{AhnHwang}
 {\sc Ahn, J., Hwang, S.:}
 {\it Keller-Segel-Navier-Stokes systems involving general sensitivities with
 signal-dependent power-law decay.}
 J.~Differential Equations {\bf 481}, Art.~114657 (2026).
 \href{https://doi.org/10.1016/j.jde.2026.114657}{doi:10.1016/j.jde.2026.114657}

\bibitem{AhnKangLee2019}
{\sc Ahn, J., Kang, K., Lee, J.:}
 {\it Eventual smoothness and stabilization of global weak solutions in parabolic--elliptic chemotaxis systems with logarithmic sensitivity.}
 Nonlinear Anal.~Real World Appl. {\bf 49}, 312-330 (2019).
 \href{https://doi.org/10.1016/j.nonrwa.2019.03.012}{doi:10.1016/j.nonrwa.2019.03.012}

\bibitem{BedrossianHe2017}
{\sc Bedrossian, J., He, S.:}
 {\it Suppression of blow-up in Patlak--Keller--Segel via shear flows.}
 SIAM J.~Math.~Anal. {\bf 49}, 4722-4766 (2017).
 \href{https://doi.org/10.1137/16M1093380}{doi:10.1137/16M1093380}

\bibitem{BellomoEtAl2015}
{\sc Bellomo, N., Bellouquid, A., Tao, Y., Winkler, M.:}
 {\it Toward a mathematical theory of Keller--Segel models of pattern formation in biological tissues.}
 Math.~Models Methods Appl.~Sci. {\bf 25}, 1663-1763 (2015).
 \href{https://doi.org/10.1142/S021820251550044X}{doi:10.1142/S021820251550044X}

\bibitem{Biler1999}
{\sc Biler, P.:}
 {\it Global solutions to some parabolic-elliptic systems of chemotaxis.}
 Adv.~Math.~Sci.~Appl. {\bf 9}, 347-359 (1999)

\bibitem{Black2020}
{\sc Black, T.:}
 {\it Global generalized solutions to a parabolic-elliptic Keller--Segel system with singular sensitivity.}
 Discrete Contin.~Dyn.~Syst.~Ser.~S {\bf 13}, 119-137 (2020).
 \href{https://doi.org/10.3934/dcdss.2020007}{doi:10.3934/dcdss.2020007}

\bibitem{BLM}
 {\sc Black, T., Lankeit, J., Mizukami, M.:}
 {\it Singular sensitivity in a Keller-Segel-fluid system.}
 J.~Evol.~Equ. {\bf 18}, 561-581 (2018).
 \href{https://doi.org/10.1007/s00028-017-0411-5}{doi:10.1007/s00028-017-0411-5}

\bibitem{BlackLankeitMizukami2019}
{\sc Black, T., Lankeit, J., Mizukami, M.:}
 {\it A Keller--Segel-fluid system with singular sensitivity: Generalized solutions.}
 Math.~Methods Appl.~Sci. {\bf 42}, 3002-3020 (2019).
 \href{https://doi.org/10.1002/mma.5561}{doi:10.1002/mma.5561}

\bibitem{CaoLankeit}
 {\sc Cao, X., Lankeit, J.:}
 {\it Global classical small-data solutions for a three-dimensional chemotaxis
 Navier-Stokes system involving matrix-valued sensitivities.}
 Calc.~Var.~Partial Differential Equations {\bf 55}, Art.~107 (2016).
 \href{https://doi.org/10.1007/s00526-016-1027-2}{doi:10.1007/s00526-016-1027-2}

\bibitem{Fujie2015}
 {\sc Fujie, K.:}
 {\it Boundedness in a fully parabolic chemotaxis system with singular sensitivity.}
 J.~Math.~Anal.~Appl. {\bf 424}, 675-684 (2015).
 \href{https://doi.org/10.1016/j.jmaa.2014.11.045}{doi:10.1016/j.jmaa.2014.11.045}

\bibitem{FujieSenba}
 {\sc Fujie, K., Senba, T.:}
 {\it Global existence and boundedness in a parabolic-elliptic Keller-Segel system
 with general sensitivity.}
 Discrete Contin.~Dyn.~Syst.~Ser.~B {\bf 21}, 81-102 (2016).
 \href{https://doi.org/10.3934/dcdsb.2016.21.81}{doi:10.3934/dcdsb.2016.21.81}

\bibitem{FujieSenbaRadial}
 {\sc Fujie, K., Senba, T.:}
 {\it Global existence and boundedness of radial solutions to a two dimensional
 fully parabolic chemotaxis system with general sensitivity.}
 Nonlinearity {\bf 29}, 2417-2450 (2016).
 \href{https://doi.org/10.1088/0951-7715/29/8/2417}{doi:10.1088/0951-7715/29/8/2417}

\bibitem{FujieSenbaSuff}
 {\sc Fujie, K., Senba, T.:}
 {\it A sufficient condition of sensitivity functions for boundedness of solutions
 to a parabolic-parabolic chemotaxis system.}
 Nonlinearity {\bf 31}, 1639-1672 (2018).
 \href{https://doi.org/10.1088/1361-6544/aaa2df}{doi:10.1088/1361-6544/aaa2df}

\bibitem{FujieWinklerYokota2015}
{\sc Fujie, K., Winkler, M., Yokota, T.:}
 {\it Boundedness of solutions to parabolic-elliptic Keller-Segel systems with signal-dependent sensitivity.}
 Math.~Methods Appl.~Sci. {\bf 38}, 1212-1224 (2015).
 \href{https://doi.org/10.1002/mma.3149}{doi:10.1002/mma.3149}

\bibitem{GigaStokes}
 {\sc Giga, Y.:}
 {\it Analyticity of the semigroup generated by the Stokes operator in $L_r$
 spaces.}
 Math.~Z. {\bf 178}, 297-329 (1981).
 \href{https://doi.org/10.1007/BF01214869}{doi:10.1007/BF01214869}

\bibitem{GongHe2021}
{\sc Gong, Y., He, S.:}
 {\it On the $8\pi$-critical-mass threshold of a Patlak--Keller--Segel--Navier--Stokes system.}
 SIAM J.~Math.~Anal. {\bf 53}, 2925-2956 (2021).
 \href{https://doi.org/10.1137/20M1340629}{doi:10.1137/20M1340629}

\bibitem{He2023}
{\sc He, S.:}
 {\it Enhanced dissipation and blow-up suppression in a chemotaxis-fluid system.}
 SIAM J.~Math.~Anal. {\bf 55}, 2615-2643 (2023).
 \href{https://doi.org/10.1137/22M1517159}{doi:10.1137/22M1517159}

\bibitem{HerreroMedinaVelazquez1997}
{\sc Herrero, M.A., Medina, E., Vel\'azquez, J.J.L.:}
 {\it Finite-time aggregation into a single point in a reaction-diffusion system.}
 Nonlinearity {\bf 10}, 1739-1754 (1997).
 \href{https://doi.org/10.1088/0951-7715/10/6/016}{doi:10.1088/0951-7715/10/6/016}

\bibitem{HerreroVelazquez1997}
{\sc Herrero, M.A., Vel\'azquez, J.J.L.:}
 {\it A blow-up mechanism for a chemotaxis model.}
 Ann.~Scuola Norm.~Sup.~Pisa Cl.~Sci.~(4) {\bf 24}, 633-683 (1997)

\bibitem{HorstmannWang2001}
{\sc Horstmann, D., Wang, G.:}
 {\it Blow-up in a chemotaxis model without symmetry assumptions.}
 European J.~Appl.~Math. {\bf 12}, 159-177 (2001).
 \href{https://doi.org/10.1017/S0956792501004363}{doi:10.1017/S0956792501004363}

\bibitem{HorstmannWinkler2005}
{\sc Horstmann, D., Winkler, M.:}
 {\it Boundedness vs.\ blow-up in a chemotaxis system.}
 J.~Differential Equations {\bf 215}, 52-107 (2005).
 \href{https://doi.org/10.1016/j.jde.2004.10.022}{doi:10.1016/j.jde.2004.10.022}

\bibitem{HuKiselevYao2025}
{\sc Hu, Z., Kiselev, A., Yao, Y.:}
 {\it Suppression of chemotactic singularity by buoyancy.}
 Geom.~Funct.~Anal. {\bf 35}, 812-841 (2025).
 \href{https://doi.org/10.1007/s00039-025-00706-0}{doi:10.1007/s00039-025-00706-0}

\bibitem{JagerLuckhaus1992}
{\sc J\"ager, W., Luckhaus, S.:}
 {\it On explosions of solutions to a system of partial differential equations modelling chemotaxis.}
 Trans.~Amer.~Math.~Soc. {\bf 329}, 819-824 (1992).
 \href{https://doi.org/10.1090/S0002-9947-1992-1046835-6}{doi:10.1090/S0002-9947-1992-1046835-6}

\bibitem{KeZheng2019}
{\sc Ke, Y., Zheng, J.:}
 {\it An optimal result for global existence in a three-dimensional Keller--Segel--Navier--Stokes system involving tensor-valued sensitivity with saturation.}
 Calc.~Var.~Partial Differential Equations {\bf 58}, Art.~109 (2019).
 \href{https://doi.org/10.1007/s00526-019-1568-2}{doi:10.1007/s00526-019-1568-2}

\bibitem{KellerSegel1970}
{\sc Keller, E.F., Segel, L.A.:}
 {\it Initiation of slime mold aggregation viewed as an instability.}
 J.~Theoret.~Biol. {\bf 26}, 399-415 (1970).
 \href{https://doi.org/10.1016/0022-5193(70)90092-5}{doi:10.1016/0022-5193(70)90092-5}

\bibitem{KiselevXu2016}
{\sc Kiselev, A., Xu, X.:}
 {\it Suppression of chemotactic explosion by mixing.}
 Arch.~Ration.~Mech.~Anal. {\bf 222}, 1077-1112 (2016).
 \href{https://doi.org/10.1007/s00205-016-1017-8}{doi:10.1007/s00205-016-1017-8}

\bibitem{LSU}
 {\sc Lady\v{z}enskaja, O.A., Solonnikov, V.A., Ural'ceva, N.N.:}
 {\it Linear and Quasi-linear Equations of Parabolic Type.}
 Amer.~Math.~Soc., Providence, RI (1968).
 \href{https://doi.org/10.1090/mmono/023}{doi:10.1090/mmono/023}

\bibitem{Lankeit2016}
 {\sc Lankeit, J.:}
 {\it A new approach toward boundedness in a two-dimensional parabolic chemotaxis
 system with singular sensitivity.}
 Math.~Methods Appl.~Sci. {\bf 39}, 394-404 (2016).
 \href{https://doi.org/10.1002/mma.3489}{doi:10.1002/mma.3489}

\bibitem{LankeitWinkler}
 {\sc Lankeit, J., Winkler, M.:}
 {\it A generalized solution concept for the Keller-Segel system with logarithmic
 sensitivity: global solvability for large nonradial data.}
 NoDEA Nonlinear Differential Equations Appl. {\bf 24}, Art.~49 (2017).
 \href{https://doi.org/10.1007/s00030-017-0472-8}{doi:10.1007/s00030-017-0472-8}

\bibitem{Le2025}
{\sc Le, M.:}
 {\it An improvement toward global boundedness in a fully parabolic chemotaxis with singular sensitivity in any dimension.}
 Nonlinear Anal. {\bf 268}, Art.~114082 (2026).
 \href{https://doi.org/10.1016/j.na.2026.114082}{doi:10.1016/j.na.2026.114082}

\bibitem{Le2026}
{\sc Le, M.:}
 {\it A sharp global boundedness result for Keller--Segel--(Navier--)Stokes systems with rapid diffusion and saturated sensitivities.}
 J.~Math.~Fluid Mech. {\bf 28}, Art.~55 (2026).
 \href{https://doi.org/10.1007/s00021-026-01041-6}{doi:10.1007/s00021-026-01041-6}

\bibitem{LiXiangZhou}
{\sc Li, M., Xiang, Z., Zhou, G.:}
 {\it The stability analysis of a 2D Keller--Segel--Navier--Stokes system in fast signal diffusion.}
 European J.~Appl.~Math. {\bf 34}, 160-209 (2023).
 \href{https://doi.org/10.1017/S0956792522000067}{doi:10.1017/S0956792522000067}

\bibitem{LiZheng2022}
{\sc Li, K., Zheng, J.:}
 {\it An optimal result for global classical and bounded solutions in a two-dimensional Keller--Segel--Navier--Stokes system with saturated sensitivity.}
 Commun.~Pure Appl.~Anal. {\bf 21}, 4147-4172 (2022).
 \href{https://doi.org/10.3934/cpaa.2022139}{doi:10.3934/cpaa.2022139}

\bibitem{LiZhou2025}
{\sc Li, Z., Zhou, T.:}
 {\it Finite-time blowup for Keller--Segel--Navier--Stokes system in three dimensions.}
 Comm.~Math.~Phys. {\bf 406}, Art.~186 (2025).
 \href{https://doi.org/10.1007/s00220-025-05371-w}{doi:10.1007/s00220-025-05371-w}

\bibitem{Liu2023}
 {\sc Liu, J.:}
 {\it A two-dimensional Keller--Segel--Navier--Stokes system with logarithmic
 sensitivity: generalized solutions and classical solutions.}
 Calc.~Var.~Partial Differential Equations {\bf 62}, Art.~23 (2023).
 \href{https://doi.org/10.1007/s00526-022-02371-9}{doi:10.1007/s00526-022-02371-9}

\bibitem{LiuWang2017JMAA}
{\sc Liu, J., Wang, Y.:}
 {\it Global existence and boundedness in a Keller--Segel--(Navier--)Stokes system with signal-dependent sensitivity.}
 J.~Math.~Anal.~Appl. {\bf 447}, 499-528 (2017).
 \href{https://doi.org/10.1016/j.jmaa.2016.10.028}{doi:10.1016/j.jmaa.2016.10.028}

\bibitem{LiuWang2017JDE}
{\sc Liu, J., Wang, Y.:}
 {\it Global weak solutions in a three-dimensional Keller--Segel--Navier--Stokes system involving a tensor-valued sensitivity with saturation.}
 J.~Differential Equations {\bf 262}, 5271-5305 (2017).
 \href{https://doi.org/10.1016/j.jde.2017.01.024}{doi:10.1016/j.jde.2017.01.024}

\bibitem{MizukamiYokota2017}
{\sc Mizukami, M., Yokota, T.:}
 {\it A unified method for boundedness in fully parabolic chemotaxis systems with signal-dependent sensitivity.}
 Math.~Nachr. {\bf 290}, 2648-2660 (2017).
 \href{https://doi.org/10.1002/mana.201600399}{doi:10.1002/mana.201600399}

\bibitem{Nagai1995}
{\sc Nagai, T.:}
 {\it Blow-up of radially symmetric solutions to a chemotaxis system.}
 Adv.~Math.~Sci.~Appl. {\bf 5}, 581-601 (1995)

\bibitem{Nagai2000}
{\sc Nagai, T.:}
 {\it Behavior of solutions to a parabolic-elliptic system modelling chemotaxis.}
 J.~Korean Math.~Soc. {\bf 37}, 721-732 (2000)

\bibitem{Nagai2001}
{\sc Nagai, T.:}
 {\it Blowup of nonradial solutions to parabolic-elliptic systems modeling chemotaxis in two-dimensional domains.}
 J.~Inequal.~Appl. {\bf 6}, 37-55 (2001).
 \href{https://doi.org/10.1155/S1025583401000042}{doi:10.1155/S1025583401000042}

\bibitem{NagaiSenba1998}
{\sc Nagai, T., Senba, T.:}
 {\it Global existence and blow-up of radial solutions to a parabolic-elliptic system of chemotaxis.}
 Adv.~Math.~Sci.~Appl. {\bf 8}, 145-156 (1998)

\bibitem{NagaiSenbaYoshida1997}
{\sc Nagai, T., Senba, T., Yoshida, K.:}
 {\it Application of the Trudinger--Moser inequality to a parabolic system of chemotaxis.}
 Funkcial.~Ekvac. {\bf 40}, 411-433 (1997)

\bibitem{SekiShibataSugiyama2026}
{\sc Seki, Y., Shibata, K., Sugiyama, Y.:}
 {\it Existence of axis-symmetric blow-up solution with multiple peak aggregations for the 2-D Keller-Segel systems coupled bipolar source and sink flow.}
 J.~Differential Equations {\bf 450}, Art.~113745 (2026).
 \href{https://doi.org/10.1016/j.jde.2025.113745}{doi:10.1016/j.jde.2025.113745}

\bibitem{SenbaFujieEquadiff}
 {\sc Senba, T., Fujie, K.:}
 {\it On behavior of solutions to a chemotaxis system with a nonlinear sensitivity function.}
 In: K.~Mikula (ed.), Proceedings of Equadiff 14,
 \href{https://dml.cz/dmlcz/703026}{pp.~45--52}.
 Slovak University of Technology in Bratislava (2017)

\bibitem{SenbaSuzuki2001}
{\sc Senba, T., Suzuki, T.:}
 {\it Chemotactic collapse in a parabolic-elliptic system of mathematical biology.}
 Adv.~Differential Equations {\bf 6}, 21-50 (2001).
 \href{https://doi.org/10.57262/ade/1357141500}{doi:10.57262/ade/1357141500}

\bibitem{StinnerWinkler2011}
{\sc Stinner, C., Winkler, M.:}
 {\it Global weak solutions in a chemotaxis system with large singular sensitivity.}
 Nonlinear Anal.~Real World Appl. {\bf 12}, 3727-3740 (2011).
 \href{https://doi.org/10.1016/j.nonrwa.2011.07.006}{doi:10.1016/j.nonrwa.2011.07.006}

\bibitem{TaoWinkler2016}
{\sc Tao, Y., Winkler, M.:}
 {\it Blow-up prevention by quadratic degradation in a two-dimensional Keller--Segel--Navier--Stokes system.}
 Z.~Angew.~Math.~Phys. {\bf 67}, Art.~138 (2016).
 \href{https://doi.org/10.1007/s00033-016-0732-1}{doi:10.1007/s00033-016-0732-1}

\bibitem{WangWinkler2024}
{\sc Wang, Y., Winkler, M.:}
 {\it An interpolation inequality involving $L\log L$ spaces and application to the characterization of blow-up behavior in a two-dimensional Keller--Segel--Navier--Stokes system.}
 J.~Lond.~Math.~Soc. {\bf 109}, Art.~e12885 (2024).
 \href{https://doi.org/10.1112/jlms.12885}{doi:10.1112/jlms.12885}

\bibitem{WangWinklerXiang2018}
{\sc Wang, Y., Winkler, M., Xiang, Z.:}
 {\it Global classical solutions in a two-dimensional chemotaxis-Navier--Stokes system with subcritical sensitivity.}
 Ann.~Sc.~Norm.~Super.~Pisa Cl.~Sci.~(5) {\bf 18}, 421-466 (2018).
 \href{https://doi.org/10.2422/2036-2145.201603_004}{doi:10.2422/2036-2145.201603\_004}

\bibitem{WangWinklerXiang2019}
{\sc Wang, Y., Winkler, M., Xiang, Z.:}
 {\it The fast signal diffusion limit in Keller--Segel(-fluid) systems.}
 Calc.~Var.~Partial Differential Equations {\bf 58}, Art.~196 (2019).
 \href{https://doi.org/10.1007/s00526-019-1656-3}{doi:10.1007/s00526-019-1656-3}

\bibitem{WangXiang2015}
{\sc Wang, Y., Xiang, Z.:}
 {\it Global existence and boundedness in a Keller--Segel--Stokes system involving a tensor-valued sensitivity with saturation.}
 J.~Differential Equations {\bf 259}, 7578-7609 (2015).
 \href{https://doi.org/10.1016/j.jde.2015.08.027}{doi:10.1016/j.jde.2015.08.027}

\bibitem{WangXiang2016}
{\sc Wang, Y., Xiang, Z.:}
 {\it Global existence and boundedness in a Keller--Segel--Stokes system involving a tensor-valued sensitivity with saturation: the 3D case.}
 J.~Differential Equations {\bf 261}, 4944-4973 (2016).
 \href{https://doi.org/10.1016/j.jde.2016.07.010}{doi:10.1016/j.jde.2016.07.010}

\bibitem{Winkler2010}
 {\sc Winkler, M.:}
 {\it Aggregation vs. global diffusive behavior in the higher-dimensional
 Keller-Segel model.}
 J.~Differential Equations {\bf 248}, 2889-2905 (2010).
 \href{https://doi.org/10.1016/j.jde.2010.02.008}{doi:10.1016/j.jde.2010.02.008}

\bibitem{Winkler2010MN}
{\sc Winkler, M.:}
 {\it Absence of collapse in a parabolic chemotaxis system with signal-dependent sensitivity.}
 Math.~Nachr. {\bf 283}, 1664-1673 (2010).
 \href{https://doi.org/10.1002/mana.200810838}{doi:10.1002/mana.200810838}

\bibitem{Winkler2010VF}
{\sc Winkler, M.:}
 {\it Does a `volume-filling effect' always prevent chemotactic collapse?}
 Math.~Methods Appl.~Sci. {\bf 33}, 12-24 (2010).
 \href{https://doi.org/10.1002/mma.1146}{doi:10.1002/mma.1146}

\bibitem{Winkler2011}
 {\sc Winkler, M.:}
 {\it Global solutions in a fully parabolic chemotaxis system with singular
 sensitivity.}
 Math.~Methods Appl.~Sci. {\bf 34}, 176-190 (2011).
 \href{https://doi.org/10.1002/mma.1346}{doi:10.1002/mma.1346}

\bibitem{Winkler2012}
 {\sc Winkler, M.:}
 {\it Global large-data solutions in a chemotaxis-(Navier-)Stokes system modeling
 cellular swimming in fluid drops.}
 Comm.~Partial Differential Equations {\bf 37}, 319-351 (2012).
 \href{https://doi.org/10.1080/03605302.2011.591865}{doi:10.1080/03605302.2011.591865}

\bibitem{Winkler2013}
{\sc Winkler, M.:}
 {\it Finite-time blow-up in the higher-dimensional parabolic-parabolic Keller--Segel system.}
 J.~Math.~Pures Appl. {\bf 100}, 748-767 (2013).
 \href{https://doi.org/10.1016/j.matpur.2013.01.020}{doi:10.1016/j.matpur.2013.01.020}

\bibitem{Winkler2015}
{\sc Winkler, M.:}
 {\it Large-data global generalized solutions in a chemotaxis system with tensor-valued sensitivities.}
 SIAM J.~Math.~Anal. {\bf 47}, 3092-3115 (2015).
 \href{https://doi.org/10.1137/140979708}{doi:10.1137/140979708}

\bibitem{Winkler2018}
{\sc Winkler, M.:}
 {\it Does fluid interaction affect regularity in the three-dimensional Keller--Segel system with saturated sensitivity?}
 J.~Math.~Fluid Mech. {\bf 20}, 1889-1909 (2018).
 \href{https://doi.org/10.1007/s00021-018-0395-0}{doi:10.1007/s00021-018-0395-0}

\bibitem{Winkler2020Acta}
{\sc Winkler, M.:}
 {\it Can fluid interaction influence the critical mass for taxis-driven blow-up in bounded planar domains?}
 Acta Appl.~Math. {\bf 169}, 577-591 (2020).
 \href{https://doi.org/10.1007/s10440-020-00312-2}{doi:10.1007/s10440-020-00312-2}

\bibitem{Winkler2020}
{\sc Winkler, M.:}
 {\it Small-mass solutions in the two-dimensional Keller--Segel system coupled to the Navier--Stokes equations.}
 SIAM J.~Math.~Anal. {\bf 52}, 2041-2080 (2020).
 \href{https://doi.org/10.1137/19M1264199}{doi:10.1137/19M1264199}

\bibitem{WinklerYokota2023}
{\sc Winkler, M., Yokota, T.:}
 {\it Avoiding critical mass phenomena by arbitrarily mild saturation of cross-diffusive fluxes in two-dimensional Keller--Segel--Navier--Stokes systems.}
 J.~Differential Equations {\bf 374}, 1-28 (2023).
 \href{https://doi.org/10.1016/j.jde.2023.07.029}{doi:10.1016/j.jde.2023.07.029}

\bibitem{XueOthmer2009}
{\sc Xue, C., Othmer, H.G.:}
 {\it Multiscale models of taxis-driven patterning in bacterial populations.}
 SIAM J.~Appl.~Math. {\bf 70}, 133-167 (2009).
 \href{https://doi.org/10.1137/070711505}{doi:10.1137/070711505}

\bibitem{ZengZhangZi2021}
{\sc Zeng, L., Zhang, Z., Zi, R.:}
 {\it Suppression of blow-up in Patlak--Keller--Segel--Navier--Stokes system via the Couette flow.}
 J.~Funct.~Anal. {\bf 280}, Art.~108967 (2021).
 \href{https://doi.org/10.1016/j.jfa.2021.108967}{doi:10.1016/j.jfa.2021.108967}

\bibitem{Zheng2021}
{\sc Zheng, J.:}
 {\it Global classical solutions and stabilization in a two-dimensional parabolic-elliptic Keller--Segel--Stokes system.}
 J.~Math.~Fluid Mech. {\bf 23}, Art.~75 (2021).
 \href{https://doi.org/10.1007/s00021-021-00600-3}{doi:10.1007/s00021-021-00600-3}

\bibitem{ZhengKe2025}
{\sc Zheng, J., Ke, Y.:}
 {\it Global existence and boundedness for a multidimensional parabolic--elliptic Keller--Segel--(Navier--)Stokes system.}
 J.~Evol.~Equ. {\bf 25}, Art.~94 (2025).
 \href{https://doi.org/10.1007/s00028-025-01124-3}{doi:10.1007/s00028-025-01124-3}

\end{thebibliography}
}
\end{document}